\documentclass[11pt,reqno]{amsart}

\usepackage[T1]{fontenc}
\usepackage{lmodern}
\usepackage{microtype}
\usepackage{amsmath,amssymb,mathtools,euscript}
\usepackage{enumitem,array}
\usepackage{needspace}
\usepackage{tikz-cd}
\tikzcdset{
  source loop/.style={loop,out=125,in=55,distance=2em},
  source loop left/.style={loop,out=145,in=215,distance=2em},
  twist loop above/.style={loop,out=125,in=55,distance=2em},
  twist loop below/.style={loop,out=235,in=305,distance=2em}
}

\usepackage{xcolor}
\usepackage{hyperref}
\usepackage{aliascnt}
\usepackage[nameinlink,capitalise,noabbrev]{cleveref}

\hypersetup{
  pdftitle={Spherical sources from derived quotients},
  pdfauthor={Hao Zhang},
  colorlinks=true,
  linkcolor=blue!55!black,
  citecolor=green!40!black,
  urlcolor=magenta!55!black
}

\numberwithin{equation}{section}

\newtheorem{theorem}{Theorem}[section]
\newaliascnt{proposition}{theorem}
\newtheorem{proposition}[proposition]{Proposition}
\aliascntresetthe{proposition}
\newaliascnt{lemma}{theorem}
\newtheorem{lemma}[lemma]{Lemma}
\aliascntresetthe{lemma}
\newaliascnt{corollary}{theorem}
\newtheorem{corollary}[corollary]{Corollary}
\aliascntresetthe{corollary}

\theoremstyle{definition}
\newaliascnt{definition}{theorem}
\newtheorem{definition}[definition]{Definition}
\aliascntresetthe{definition}
\newaliascnt{setup}{theorem}
\newtheorem{setup}[setup]{Setup}
\aliascntresetthe{setup}

\theoremstyle{remark}
\newaliascnt{remark}{theorem}
\newtheorem{remark}[remark]{Remark}
\aliascntresetthe{remark}

\crefname{theorem}{Theorem}{Theorems}
\Crefname{theorem}{Theorem}{Theorems}
\crefname{proposition}{Proposition}{Propositions}
\Crefname{proposition}{Proposition}{Propositions}
\crefname{lemma}{Lemma}{Lemmas}
\Crefname{lemma}{Lemma}{Lemmas}
\crefname{corollary}{Corollary}{Corollaries}
\Crefname{corollary}{Corollary}{Corollaries}
\crefname{definition}{Definition}{Definitions}
\Crefname{definition}{Definition}{Definitions}
\crefname{setup}{Setup}{Setups}
\Crefname{setup}{Setup}{Setups}
\crefname{remark}{Remark}{Remarks}
\Crefname{remark}{Remark}{Remarks}

\theoremstyle{plain}
\newtheorem{introtheorem}{Theorem}

\crefname{introtheorem}{Theorem}{Theorems}
\Crefname{introtheorem}{Theorem}{Theorems}

\newcommand{\D}{\mathrm{D}}
\newcommand{\per}{\operatorname{per}}
\newcommand{\Perf}{\operatorname{Perf}}
\newcommand{\Loc}{\operatorname{Loc}}
\newcommand{\thick}{\operatorname{thick}}
\DeclareMathOperator{\Res}{Res}
\newcommand{\Rf}{\mathbf{R}f}
\newcommand{\Lf}{\mathbf{L}f}

\newcommand{\RHom}{\mathbf{R}\!\operatorname{Hom}}
\newcommand{\REnd}{\mathbf{R}\!\operatorname{End}}
\newcommand{\RHomSheaf}{\mathbf{R}\mathcal{H}om}
\newcommand{\Lotimes}{\mathbin{\otimes^{\mathbf L}}}
\newcommand{\Lcot}{\mathbb L}
\newcommand{\fib}{\operatorname{fib}}
\newcommand{\Cone}{\operatorname{Cone}}
\newcommand{\Coker}{\operatorname{Coker}}
\newcommand{\End}{\operatorname{End}}
\newcommand{\Hom}{\operatorname{Hom}}
\newcommand{\Ext}{\operatorname{Ext}}
\newcommand{\Tor}{\operatorname{Tor}}
\newcommand{\Toramp}{\operatorname{Toramp}}
\newcommand{\Spec}{\operatorname{Spec}}
\newcommand{\id}{\operatorname{id}}
\newcommand{\op}{\mathrm{op}}
\newcommand{\e}{\mathrm e}

\newcommand{\Tw}{\operatorname{Tw}}
\newcommand{\Cotw}{\operatorname{Cotw}}

\newcommand{\cD}{\mathcal D}
\newcommand{\cU}{\mathcal U}
\newcommand{\scrX}{\EuScript{X}}
\newcommand{\scrY}{\EuScript{Y}}
\newcommand{\scrZ}{\EuScript{Z}}

\title[Spherical sources from derived quotients]{Spherical sources from derived quotients}

\author{Hao Zhang}
\address{Institute of Mathematics and Informatics,
Bulgarian Academy of Sciences, Sofia, Bulgaria}
\email{haozhang.research@gmail.com}
\subjclass[2020]{16E35, 18G80, 14B07}
\keywords{spherical functors, derived autoequivalences, dg algebras, derived quotients, recollements, contraction algebras}
\date{}

\begin{document}

\begin{abstract}
We study spherical restriction functors associated with derived
idempotent quotients.  Let \(A\) be a dg algebra with an idempotent
\(e\in Z^0(A)\), and put \(Q=A/^{\mathbf L}AeA\).
For a dg algebra map \(Q\to L\), we give criteria for sphericality
of restriction \(\D(L)\to\D(Q)\) to lift to
\(\D(L)\to\D(A)\), and describe the compatibility of the
twists with the quotient recollement.  When \(A\) is nonpositive,
a normal period of length \(n\) makes the canonical truncation
\(L_n=\tau_{\geq1-n}Q\) a spherical source for \(\D(Q)\),
with an explicitly determined cotwist.  Under these period
assumptions, if restriction \(\D(L_n)\to\D(A)\) is spherical,
then, for every \(\ell\geq1\), the truncation \(L_{\ell n}\)
provides a spherical source for the \(\ell\)th power of its twist.
Via dg Morita equivalences, we transport the lifting criteria and
twist comparisons to geometric recollements.
\end{abstract}

\maketitle
\enlargethispage{26pt}
\setcounter{tocdepth}{1}
\begingroup
\small
\tableofcontents
\endgroup

\section{Introduction}

Crepant contractions give rise to derived autoequivalences associated
to their exceptional loci.  For a flopping rational curve $C$ in a
smooth threefold with $(-1,-1)$ normal bundle, the sheaf
$\mathcal O_C(-1)$ is spherical and defines a Seidel--Thomas twist
\cite{SeidelThomas}.  For more general flopping curves, this sheaf
can have nontrivial infinitesimal deformations and need not be
spherical.  Toda constructs twists from its universal commutative
deformation for curves with $(0,-2)$ normal bundle
\cite{TodaSpherical}.  Donovan--Wemyss use noncommutative
deformations to treat more general flopping curves and extend the
construction to flops involving several exceptional curves
\cite{DonovanWemyssNCDef,DonovanWemyssTwists}.
When the chosen curves admit an algebraic flop, their noncommutative
twist is inverse to the flop--flop functor arising from the
equivalences of Bridgeland and Chen
\cite{BridgelandFlops,ChenFlops,DonovanWemyssTwists}.
Donovan--Wemyss also construct twists for contractions with
higher-dimensional exceptional loci \cite{DonovanWemyssEnhancements}.

Spherical functors provide a framework for these deformation
constructions and their twists \cite{AnnoLogvinenko}.
Bodzenta--Bondal construct spherical functors from null categories
of flopping contractions \cite{BodzentaBondal}, while Godinho
interprets noncommutative contraction twists as spherical
restriction-of-scalars functors along ordinary ring morphisms
\cite{GodinhoTwist}.  Segal shows that any autoequivalence admits
a presentation as a spherical twist \cite{SegalSpherical}.
For a contraction, we seek spherical sources obtained from its
derived deformation algebra, together with explicit cotwists and
sources for positive powers of the associated twists.

Derived deformation algebras retain negative cohomology and higher
multiplications not recorded by the ordinary contraction
algebra.  Hua--Toda study the $A_\infty$ enhancement of contraction
algebras \cite{HuaToda}, and Hua--Keller study derived deformation
algebras and cluster categories associated to rational curves
\cite{HuaKeller}.  The dg quotient formalism of Drinfeld
\cite{DrinfeldDGQuotients}, the derived idempotent quotient of
Braun--Chuang--Lazarev \cite{BraunChuangLazarev}, and the relative
singularity models of Kalck--Yang \cite{KalckYangI,KalckYangII}
provide the algebraic setting used here.  Booth compares the derived
quotient with dg singularity categories \cite{BoothSingularity}.

This paper studies spherical restriction functors whose sources
are the canonical truncations of a fixed derived quotient.
We work over a field $k$ of characteristic zero.  For a dg
$k$-algebra $C$, write $\D(C)$ for the unbounded derived category
of right dg $C$-modules.  Let $A$ be a nonpositive dg algebra and
$e\in Z^0(A)$ an idempotent, and put
\[
 Q\coloneqq A/^{\mathbf L}AeA,\qquad
 L_r\coloneqq\tau_{\geq1-r}Q\qquad(r\geq1),
\]
where $L_r$ is the canonical truncation of $Q$ in degrees
$[1-r,0]$.  The maps $A\to Q\to L_r$ define
restriction-of-scalars functors
\[
 G_r\colon\D(L_r)\longrightarrow\D(Q),\qquad
 F_r\colon\D(L_r)\longrightarrow\D(A).
\]
We ask when these restriction functors are spherical and when
longer truncations provide sources for powers of their twists.
The first source is $L_1=H^0(Q)$; higher truncations also retain
negative cohomology of $Q$ and carry the induced dg algebra
structure.  For the outer resolution of $uv=x^2y$, the classical
contraction algebra $L_1$, viewed as a right $A$-module, fails the
relative-sphericity condition of Donovan--Wemyss
\cite[Example~6.4]{DonovanWemyssEnhancements}, whereas $L_2$ gives
a spherical restriction to $\D(A)$
(\cref{subsec:example-outer}).

Our main results characterise sphericality of $G_r$ and give a
criterion for lifting it to $F_r$
(\cref{thm:spherical-restriction-criterion,thm:quotient-spherical-criterion}).
A product formula for the fibres $I_r=\fib(A\to L_r)$ identifies
sources for compositions and positive powers of twists under
one-sided Tor-amplitude bounds
(\cref{thm:truncation-kernel-products}).
A normal period of $Q$ of length $n$ makes $G_n$ spherical and
determines its cotwist explicitly.  If $F_n$ is spherical,
the truncations $L_{\ell n}$ provide spherical sources for all
positive powers of $\Tw_{F_n}$
(\cref{cor:normal-finite-sources,cor:normal-period-multiples}).
The geometric applications include Du Val surfaces and both isolated
and non-isolated compound Du Val threefold singularities
(\cref{sec:geometric-examples}).

\subsection{Spherical restrictions and the quotient recollement}

The dg algebras in this subsection are not assumed to be nonpositive.
Following Anno--Logvinenko, for a functor $F$ with enhanced left
and right adjoints we use the conventions
\[
 \Tw_F=\Cone(FF^R\to\id),\qquad
 \Cotw_F=\Cone(\id\to F^RF)[-1].
\]
Their criterion characterises sphericality by any two of four
conditions involving the twist, cotwist and adjoint comparisons
\cite{AnnoLogvinenko}.  If $F$ is also conservative, the twist
being an autoequivalence already implies sphericality
(\cref{cor:conservative-spherical-criterion}).
Restriction of scalars is conservative, so this gives the following
criterion.

\begin{introtheorem}[\cref{thm:spherical-restriction-criterion}]
For any dg algebra map $u\colon S\to L$, let
$F_u\coloneqq\Res_u\colon\D(L)\to\D(S)$.  Then
\[
 F_u\text{ is spherical}
 \quad\Longleftrightarrow\quad
 \Tw_{F_u}\text{ is an autoequivalence of }\D(S).
\]
\end{introtheorem}

Writing $K=\fib(S\xrightarrow{u}L)\in\D(S^{\e})$, we have
$\Tw_{F_u}\simeq\RHom_S(K,-)$; hence the conditions of the
theorem are also equivalent to invertibility of $K$ in
$\D(S^{\e})$.  This dg tensor--Hom calculation follows the
restriction formulas of Godinho \cite{GodinhoTwist};
\cref{prop:ring-morphism-formulas} retains the bimodule actions
and identifies the adjunction maps.

Now let $A$ be a dg algebra, let $e\in Z^0(A)$ be an idempotent,
and put $B=eAe$ and $Q=A/^{\mathbf L}AeA$.
The derived quotient gives a recollement of $\D(A)$ by $\D(Q)$
and $\D(B)$ \cite{KalckYangI,KalckYangII,BoothSingularity}.
Its functors are determined by
\[
 i_*=\Res_{A\to Q}\colon\D(Q)\to\D(A),\qquad
 j^*=-\Lotimes_A Ae\colon\D(A)\to\D(B)
\]
and the adjoint chains
$i^*\dashv i_*\dashv i^!$ and $j_!\dashv j^*\dashv j_*$.
For a factorisation $A\to Q\to L$, write
\[
 G\coloneqq\Res_{Q\to L}\colon\D(L)\to\D(Q),\qquad
 F\coloneqq i_*G\colon\D(L)\to\D(A).
\]
Since $i_*$ is fully faithful, the functors $F=i_*G$ and $G$
have a common cotwist $C\coloneqq\Cotw_F\simeq\Cotw_G$.
Moreover, $\Tw_Fi_*\simeq i_*\Tw_G$
(\cref{prop:homological-epimorphism-comparison}).
We prove
\[
 F\text{ is spherical}
 \quad\Longleftrightarrow\quad
 \left\{\begin{gathered}
 G\text{ is spherical},\\
 L_A\in\per(A),\qquad\RHom_A(L,eA)\simeq0.
 \end{gathered}\right.
\]
Equivalently, if $G$ is spherical, then
\[
 F\text{ is spherical}
 \quad\Longleftrightarrow\quad F^Rj_!=0
 \quad\Longleftrightarrow\quad F^Lj_*=0
\]
(\cref{thm:quotient-spherical-criterion,thm:quotient-twist-components}).
These conditions specialise the lifting result for homological
epimorphisms in \cref{prop:homological-epimorphism-lifting}, a
module-theoretic form of the spherical-codomain description of
Hochenegger--Meachan \cite{HocheneggerMeachan}.
Our proof uses an unbounded dg version of Meachan's
adjoint-comparison criterion \cite{Meachan}; see
\cref{cor:adjoint-comparison-criterion}.

When $F$ is spherical, the indicated autoequivalences intertwine
all six recollement functors
(\cref{thm:quotient-twist-components}(4)):
\[
\begin{tikzcd}[column sep=5em,row sep=4em]
 \D(L)\arrow[d,"G"',end anchor=north]
   \arrow[dr,"F",out=0,in=90,end anchor=north]
   \arrow[source loop,"{C[2]}"]&&\\
 \D(Q)\arrow[r,"i_*" description]
   \arrow[twist loop below,"\Tw_G"']
 &\D(A)\arrow[l,shift right=2.5ex,"i^*"']
   \arrow[l,shift left=2.5ex,"i^!"]
   \arrow[r,"j^*" description]
   \arrow[twist loop below,"\Tw_F"']
 &\D(B)\arrow[l,shift right=2.5ex,"j_!"']
   \arrow[l,shift left=2.5ex,"j_*"]
   \arrow[twist loop below,"\id"'].
\end{tikzcd}
\]
The source loop is $C[2]$: by \eqref{eq:twist-cotwist-image},
\[
 \Tw_FF\simeq FC[2],\qquad \Tw_GG\simeq GC[2].
\]

\subsection{Geometric meaning}

Let $f\colon\scrX\to\scrY$ satisfy
\cref{setup:geometric-recollement}; in particular,
$\mathcal O_{\scrY}\xrightarrow{\sim}\Rf_*\mathcal O_{\scrX}$.
Write $\D(\scrX)=\D_{\mathrm{qc}}(\scrX)$ for the unbounded derived
category of $\mathcal O_{\scrX}$-module complexes with quasi-coherent
cohomology, and $\Perf(\scrX)$ for its full subcategory of perfect
complexes.  We use the analogous notation for $\scrY$.
Choose perfect compact generators $\mathcal T_{\scrX}$ and
$\mathcal T_{\scrY}$ with
\[
 \mathcal T_{\scrX}\simeq
 \mathcal T_0\oplus\Lf^*\mathcal T_{\scrY}.
\]
Take $A=\REnd_{\scrX}(\mathcal T_{\scrX})$, with $e$
corresponding to the summand $\Lf^*\mathcal T_{\scrY}$,
and put $B=eAe$ and $Q=A/^{\mathbf L}AeA$.
The dg Morita equivalences
\[
\begin{aligned}
 \Phi_{\scrX}&\coloneqq
 \RHom_{\scrX}(\mathcal T_{\scrX},-)
 \colon\D(\scrX)\xrightarrow{\sim}\D(A),\\
 \Phi_{\scrY}&\coloneqq
 \RHom_{\scrY}(\mathcal T_{\scrY},-)
 \colon\D(\scrY)\xrightarrow{\sim}\D(B)
\end{aligned}
\]
identify the algebraic and geometric recollements, with
\[
 \mathcal N\coloneqq\ker\Rf_*,\qquad
 \Phi_{\mathcal N}\colon\mathcal N\xrightarrow{\sim}\D(Q).
\]
Our dg Morita formulation uses perfect compact generators
\cite{BondalVanDenBergh,KellerDerivingDG}; no tilting or silting
hypothesis is imposed, and the endomorphism dg algebras need not
be ordinary.
Van den Bergh's tilting construction provides algebraic models
for threefold contractions \cite{VanDenBerghFlops}, with partial
contractions treated in Wemyss's work \cite{IyamaWemyssHMMP}.

Write $\iota\colon\mathcal N\hookrightarrow\D(\scrX)$ for the inclusion.
For a source $A\to Q\to L$, put
\[
 \mathcal E_L\coloneqq\Phi_{\scrX}^{-1}(L_A),\qquad
 \mathcal G\coloneqq\Phi_{\mathcal N}^{-1}G,\qquad
 \mathcal F\coloneqq\iota\mathcal G
       \simeq-\Lotimes_L\mathcal E_L,
\]
where $\mathcal E_L$ carries its transported left $L$-action.
Here $j^*=-\Lotimes_A Ae$ corresponds to $\Rf_*$, and
the adjoint chains are
$\iota^L\dashv\iota\dashv\iota^R$ and
$\Lf^*\dashv\Rf_*\dashv f^!$.
The geometric cotwists are naturally identified with the same
functor $C$:
\[
 \Cotw_{\mathcal F}\simeq\Cotw_{\mathcal G}\simeq C.
\]
The geometric lifting criterion
(\cref{prop:geometric-recollement}(2)) is
\[
 \mathcal F\text{ is spherical}
 \quad\Longleftrightarrow\quad
 \left\{\begin{gathered}
 \mathcal G\text{ is spherical},\\
 \mathcal E_L\in\Perf(\scrX),\\
 \RHom_{\scrX}(\mathcal E_L,\Lf^*\mathcal T_{\scrY})\simeq0.
 \end{gathered}\right.
\]
If $\mathcal G\colon\D(L)\to\mathcal N$ is spherical,
the lifting criterion becomes
\[
 \mathcal F\text{ is spherical}
 \quad\Longleftrightarrow\quad
 \mathcal F^R\Lf^*=0
 \quad\Longleftrightarrow\quad\mathcal F^Lf^!=0.
\]

When $\mathcal F$ is spherical, the twists intertwine all six
recollement functors, and the vertical Morita equivalences identify
the geometric and algebraic actions
(\cref{prop:geometric-recollement}(4)):
\begingroup\small
\[
\begin{tikzcd}[column sep=3em,row sep=5em]
 \D(L)\arrow[r,"\mathcal G"]\arrow[d,equal]
   \arrow[rr,bend left=48,"\mathcal F"]
   \arrow[source loop left,"{C[2]}"']
 &\mathcal N\arrow[r,"\iota" description]
   \arrow[d,"\Phi_{\mathcal N}","\sim"']
   \arrow[twist loop above,"\Tw_{\mathcal G}"]
 &\D(\scrX)\arrow[l,shift right=2.5ex,"\iota^L"']
   \arrow[l,shift left=2.5ex,"\iota^R"]
   \arrow[r,"\Rf_*" description]
   \arrow[d,"\Phi_{\scrX}","\sim"']
   \arrow[twist loop above,"\Tw_{\mathcal F}"]
 &\D(\scrY)\arrow[l,shift right=2.5ex,"\Lf^*"']
   \arrow[l,shift left=2.5ex,"f^!"]
   \arrow[d,"\Phi_{\scrY}","\sim"']
   \arrow[twist loop above,"\id"]\\
 \D(L)\arrow[r,"G"']
   \arrow[rr,bend right=48,"F"']
   \arrow[source loop left,"{C[2]}"']
 &\D(Q)\arrow[r,"i_*" description]
   \arrow[twist loop below,"\Tw_G"']
 &\D(A)\arrow[l,shift right=2.5ex,"i^*"']
   \arrow[l,shift left=2.5ex,"i^!"]
   \arrow[r,"j^*" description]
   \arrow[twist loop below,"\Tw_F"']
 &\D(B)\arrow[l,shift right=2.5ex,"j_!"']
   \arrow[l,shift left=2.5ex,"j_*"]
   \arrow[twist loop below,"\id"'].
\end{tikzcd}
\]
\endgroup
For every source $Q\to L$, the twists satisfy
\[
 \Rf_*\Tw_{\mathcal F}\simeq\Rf_*,\qquad
 \Tw_{\mathcal F}\iota\simeq\iota\Tw_{\mathcal G}.
\]
If $\mathcal F$ is spherical, then in addition
\[
 \Tw_{\mathcal F}\Lf^*\simeq\Lf^*.
\]
The criterion determines when $\Tw_{\mathcal F}$ is an
autoequivalence of $\D(\scrX)$ whose restriction to $\mathcal N$
is $\Tw_{\mathcal G}$ and which fixes objects in the image of
$\Lf^*$ (\cref{prop:geometric-recollement}).
Related compatibility properties
for contraction twists and flop--flop functors were established
by Donovan--Wemyss and
Bodzenta--Bondal under their respective geometric hypotheses
\cite{DonovanWemyssNCDef,BodzentaBondal}.

\subsection{Finite truncations and powers of twists}
\label{subsec:intro-finite}

Throughout this subsection and the next, assume that $A$ is
nonpositive.  For $r\geq1$, set
\[
 L_r\coloneqq\tau_{\geq1-r}Q,\qquad
 J_r\coloneqq\fib(Q\to L_r),\qquad I_r\coloneqq\fib(A\to L_r).
\]
The fibres fit into a morphism of triangles in $\D(A^{\e})$,
where the $Q$-actions are restricted along $q\colon A\to Q$:
\[
\begin{tikzcd}[column sep=large,row sep=large]
 I_r\arrow[r]\arrow[d]&A\arrow[r]\arrow[d,"q"]
   &L_r\arrow[r]\arrow[d,equal]&I_r[1]\arrow[d]\\
 J_r\arrow[r]&Q\arrow[r]&L_r\arrow[r]&J_r[1].
\end{tikzcd}
\]
This comparison is an instance of
\cref{lem:composite-fibre-comparison}(1).
Write
\[
 G_r\coloneqq\Res_{Q\to L_r}\colon\D(L_r)\longrightarrow\D(Q),
 \qquad
 F_r\coloneqq i_*G_r\colon\D(L_r)\longrightarrow\D(A),
\]
and put $\Tw_r^Q\coloneqq\Tw_{G_r}$ and $\Tw_r^A\coloneqq\Tw_{F_r}$.
By \cref{thm:spherical-restriction-criterion,thm:quotient-spherical-criterion},
\[
\begin{aligned}
 G_r\text{ is spherical}
 &\Longleftrightarrow
 \Tw_r^Q\text{ is an autoequivalence of }\D(Q)\\
 &\Longleftrightarrow J_r\text{ is invertible in }\D(Q^{\e}),\\[2pt]
 F_r\text{ is spherical}
 &\Longleftrightarrow
 \Tw_r^A\text{ is an autoequivalence of }\D(A)\\
 &\Longleftrightarrow I_r\text{ is invertible in }\D(A^{\e}).
\end{aligned}
\]
Grant relates compositions of periodic twists on the derived
categories of finite-dimensional symmetric algebras to splicing
truncated bimodule resolutions \cite{GrantPeriodicTwists}.
Here the fibres of the specified truncation maps satisfy the
following product formula.  We use the Tor-amplitude conventions
of \cref{subsec:truncations-tor-amplitude}.

\begin{introtheorem}[\cref{thm:truncation-kernel-products}]
Let $r,s\geq1$.  If
\[
 \Toramp_A(I_r)\subseteq[-r,0]
 \quad\text{or}\quad
 \Toramp_{A^{\op}}(I_s)\subseteq[-s,0],
\]
then
\[
 I_r\Lotimes_AI_s\simeq I_{r+s}\quad\text{in }\D(A^{\e}),
 \qquad \Tw_{r+s}^A\simeq\Tw_r^A\Tw_s^A.
\]
For a fixed $n\geq1$, if either
$\Toramp_A(I_n)\subseteq[-n,0]$ or
$\Toramp_{A^{\op}}(I_n)\subseteq[-n,0]$, then, for every
$\ell\geq1$,
\[
 I_{\ell n}\simeq I_n^{\otimes_A^{\mathbf L}\ell},\qquad
 \Tw_{\ell n}^A\simeq(\Tw_n^A)^\ell,
\]
and $F_{\ell n}$ is spherical if and only if
$F_n$ is spherical.
\end{introtheorem}

For ordinary $A$, we compute
\[
 I_1=AeA,\qquad
 I_r\simeq\tau_{\geq2-r}(Ae\Lotimes_BeA)
       \quad(r\geq2)
\]
in $\D(A^{\e})$ (\cref{cor:ordinary-truncation-kernels}(1)).
Examples of ordinary $A$ include noncommutative crepant
resolutions (NCCRs) and, more generally, modification algebras
associated with crepant partial resolutions
\cite{VanDenBerghFlops,IyamaWemyssAR,IyamaWemyssHMMP}.
In the threefold flopping setting of Donovan--Wemyss,
$\RHom_A(I_1,-)$ is the noncommutative contraction twist
\cite{DonovanWemyssNCDef,DonovanWemyssTwists}.
For simple threefold flops and one-curve crepant partial
resolutions of Du Val surfaces over complete local bases, Booth
identifies $\RHom_A(I_2,-)$ with mutation--mutation
\cite{BoothContraction}.

Under the normal-period assumptions below, sphericality of
$F_n$ supplies the bound
$\Toramp_{A^{\op}}(I_n)\subseteq[-n,0]$
(\cref{cor:normal-finite-sources}(3)).

\subsection{Normal periods and explicit cotwists}
\label{subsec:intro-normal}

Eisenbud's matrix factorisations provide the standard two-period
of hypersurface resolutions \cite{Eisenbud}.
Booth relates this two-period to the derived quotient through its
comparison with the dg singularity category \cite{BoothSingularity}.
To treat other period lengths and the automorphisms in the
one-periodic examples of
\cref{subsec:example-one-period,subsec:example-middle}, we use a dg
algebra automorphism $\sigma$ of $Q$.  Truncation induces an
automorphism of every $L_r$; on $\D(Q)$ and $\D(L_r)$, the symbol
$\sigma^*$ denotes restriction along the corresponding automorphism.
For $n\geq1$, let $\eta\in Z^{-n}(Q)$ satisfy
\[
 a\eta=(-1)^{n|a|}\eta\sigma(a),\qquad
 \sigma(\eta)=(-1)^n\eta
\]
for homogeneous $a\in Q$.  The pair $(\sigma,\eta)$ is a
\emph{normal datum} in the sense of
\cref{def:twisted-square-zero-Koszul-extension}.
Write ${}_\sigma Q$ for the regular $Q$-bimodule with left action
$a\cdot b=\sigma(a)b$.
Suppose, in addition, that left multiplication by $\eta$ induces
the bimodule isomorphism
\[
 m_\eta\colon{}_{\sigma}Q[n]\xrightarrow{\sim}
 J_n=\tau_{\leq-n}Q\qquad\text{in }\D(Q^{\e}).
\]
We call such a datum a \emph{normal period of length $n$}
(\cref{setup:normal-period}).
Write $\Cotw_r\coloneqq\Cotw_{G_r}\simeq\Cotw_{F_r}$
for the common cotwist.

\begin{introtheorem}[\cref{cor:normal-finite-sources,rem:normal-period-multiple-actions,cor:normal-period-multiples}]
Under these normal-period assumptions, for every $\ell\geq1$,
$G_{\ell n}\colon\D(L_{\ell n})\to\D(Q)$ is spherical and
\[
\begin{gathered}
 \Cotw_{\ell n}\simeq(\sigma^\ell)^*[-\ell n-2],\qquad
 \Tw_{\ell n}^Q\simeq(\sigma^\ell)^*[-\ell n],\\
 \Tw_{\ell n}^Ai_*\simeq i_*(\sigma^\ell)^*[-\ell n].
\end{gathered}
\]
The functor $F_n\colon\D(L_n)\to\D(A)$ is spherical
if and only if
\[
 (L_n)_A\in\per(A),\qquad \RHom_A(L_n,eA)\simeq0.
\]
If $F_n$ is spherical, then for every $\ell\geq1$,
$F_{\ell n}\colon\D(L_{\ell n})\to\D(A)$ is spherical and
\[
 I_{\ell n}\simeq I_n^{\otimes_A^{\mathbf L}\ell},\qquad
 \Tw_{\ell n}^A\simeq(\Tw_n^A)^\ell.
\]
\end{introtheorem}

The proof constructs a normal Koszul dg algebra $C$ and a map
$j\colon Q\to C$ whose fibre is the invertible bimodule
${}_\sigma Q[n]$.
Restriction $\D(C)\to\D(Q)$ is therefore spherical, and the
normal presentation computes its cotwist
(\cref{prop:normal-Koszul-kernels}).
The tail-period condition identifies this source $C$ with the
specified truncation $L_n$ by a dg algebra quasi-isomorphism
$C\xrightarrow{\sim}L_n$ under $Q$.  Transporting the adjunction
gives the formulas for $G_n$
(\cref{prop:strict-two-sided-Koszul-realization,prop:normal-source-transport}).
Applying the same construction to $(\sigma^\ell,\eta^\ell)$ gives
the cotwists for the longer truncations
(\cref{rem:normal-period-multiple-actions}).
Segal constructs spherical restriction functors from invertible
bimodules with compatible sections \cite{SegalSpherical};
\cref{rem:compatible-sections} explains the relation with the
normal Koszul extension used here.

\subsection{Contraction examples}

The base rings in the following examples are complete local
$\mathbb C$-algebras.
We identify spherical restrictions
$F_r\colon\D(L_r)\to\D(A)$ from the specified
truncations $L_r=\tau_{\geq1-r}Q$ and describe their twist
powers.  In the periodic examples we also compute the cotwists.
Write $\mathcal F_r\coloneqq\Phi_{\scrX}^{-1}F_r
\colon\D(L_r)\to\D(\scrX)$ for the corresponding geometric
functor.
For a Du Val singularity, take $A$ to be the NCCR defined by
the McKay generator, with $e$ corresponding to its free summand.
Every $F_r$ is spherical and
\[
 I_r\simeq I_1^{\otimes_A^{\mathbf L}r},\qquad
 \Tw_r^A\simeq(\Tw_1^A)^r\qquad(r\geq1),
\]
where $\Tw_1^A$ is the mutation equivalence at the full nonfree
summand (\cref{cor:Du-Val-sources}).

For the Atiyah flop, Booth's derived contraction algebra model
\cite{BoothContraction} gives
\[
 L_{2r}\simeq\mathbb C[\eta]/(\eta^r),\qquad
 |\eta|=-2,\qquad d\eta=0\qquad(r\geq1).
\]
Let $C$ be the exceptional curve.  The corresponding geometric
twists satisfy
\[
 \Tw_{\mathcal F_{2r}}\simeq T_{\mathcal O_C(-1)}^{\,r},\qquad
 \Tw_{\mathcal F_{2r}}(\mathcal O_C(-1))
       \simeq\mathcal O_C(-1)[-2r].
\]
Here $T_{\mathcal O_C(-1)}$ is the classical $3$-spherical twist
\cite{SeidelThomas,DonovanWemyssNCDef}; the longer truncations
give spherical sources for all its positive powers
(\cref{subsec:example-node}).

More generally, the matrix-factorisation two-period
\cite{Eisenbud,BlancRobaloToenVezzosi}, together with Booth's
connective comparison \cite{BoothSingularity}, makes
$G_{2r}\colon\D(L_{2r})\to\D(Q)$ spherical in the hypersurface
setting of \cref{subsec:threefold-models}.  If $A$ is an NCCR,
this sphericality lifts to
$F_{2r}\colon\D(L_{2r})\to\D(A)$, and the sources
$L_{2r}$ realise the positive powers of $\Tw_2^A$
(\cref{prop:threefold-finite-sources}).
For $uv=x^2$ and the middle resolution of $uv=x^2y$, the
two-period refines to a one-period, yielding spherical sources
at every truncation length.  Writing $\sigma$ for the normal
automorphism in each example, for every $r\geq1$ we obtain
\[
 \Cotw_r\simeq(\sigma^r)^*[-r-2],\qquad
 \Tw_r^Q\simeq(\sigma^r)^*[-r],\qquad
 \Tw_r^A\simeq(\Tw_1^A)^r.
\]
In particular, $\Tw_1^A$ is a spherical square root of $\Tw_2^A$.
For $uv=x^2$, the normal automorphism fixes
$L_1=\mathbb C[[y]]$, so $\Cotw_1\simeq[-3]$.
For the middle resolution, associated to the ordered factors
$x,y,x$, the induced automorphism of $L_1$ exchanges the two
vertices corresponding to the nonfree summands.  Let $S_1,S_2$
be the simple right $A$-modules at these two vertices in the
quiver presentation of $A$.  Then
\[
 \Tw_1^A(S_i)\simeq S_{3-i}[-1]\quad(i=1,2).
\]
The ordinary contraction twists in these two examples are already
known to be autoequivalences \cite{DonovanWemyssEnhancements}.
Godinho's results on periodic suspension also give the sphericality
and cotwists of $F_1$, and the actions of $\Tw_1^A$ on
vertex simples \cite{GodinhoTwist}.  The normal presentations
recover these actions and identify the truncations $L_r$ as spherical sources
for all positive twist powers
(\cref{subsec:example-one-period,subsec:example-middle}).

For the outer resolution of $uv=x^2y$, associated to the ordered
factors $y,x,x$, the classical contraction algebra
$L_1=H^0(Q)$, viewed as a right $A$-module, fails the
relative-sphericity condition of Donovan--Wemyss
\cite{DonovanWemyssEnhancements}.  Nevertheless,
$F_2\colon\D(L_2)\to\D(A)$ is spherical, with
$H^{-1}(L_2)\ne0$ and $\Cotw_2\simeq[-4]$; the sources
$L_{2r}$ realise all positive powers of $\Tw_2^A$
(\cref{subsec:example-outer}).

\subsection*{Organisation}
\Cref{sec:preliminaries} fixes conventions and records the bimodule
tools used throughout.
\Cref{sec:spherical-restrictions} establishes the spherical
restriction criterion and studies lifting along homological
epimorphisms.
\Cref{sec:quotient-recollements} applies these results to derived
idempotent quotients and transports them to geometric recollements.
\Cref{sec:finite-sources} computes the fibres of the truncation
maps and proves the product formulas underlying the construction
of twist powers.
\Cref{sec:periodicity} uses normal periods to construct explicit
models for the truncations, compute cotwists, and identify
spherical sources for positive twist powers.
\Cref{sec:geometric-examples} applies the theory to Du Val surfaces
and some threefold contractions.

\subsection*{Acknowledgements}
The author thanks Dong Yang and Michael Wemyss for helpful
discussions.  He also thanks the Institute of Mathematics and
Informatics, Bulgarian Academy of Sciences, for its support.

\section{Preliminaries}\label{sec:preliminaries}

We fix the conventions used for restriction functors and their bimodule
kernels, record the tensor bounds and perfect duality needed below,
and specify how sources are compared under a fixed dg algebra.
We work over a field $k$ of characteristic zero, and all unqualified
modules are right modules.

\subsection{Derived categories and derived functors}
\label{subsec:conventions}
\label{conv:categories-and-coherence}

Complexes are cohomologically graded, differentials have degree $+1$,
and $(X[1])^i=X^{i+1}$.  We sometimes abbreviate a distinguished
triangle $X\to Y\to Z\to X[1]$ as $X\to Y\to Z\to$,
leaving the final shifted term implicit.
Algebras are dg $k$-algebras unless stated otherwise.
A dg algebra $C$ is \emph{nonpositive} if $C^i=0$ for $i>0$,
and \emph{ordinary} if it is concentrated in degree zero.
For a dg algebra $C$, the symbol $\D(C)$ denotes the unbounded derived
category of right dg $C$-modules.

For a collection $\mathcal S$ in a triangulated category $\mathcal T$,
write $\thick_{\mathcal T}(\mathcal S)$ for the smallest full
triangulated subcategory containing $\mathcal S$ and closed under
direct summands.  When coproducts exist,
$\Loc_{\mathcal T}(\mathcal S)$ is the smallest such subcategory
also closed under coproducts.
For $\mathcal T=\D(C)$ we use the subscript $C$; we omit the
subscript when clear and braces for a single object.
The full subcategory of compact objects in $\D(C)$ is
\[
 \per(C)=\thick_C(C_C)=\D(C)^c;
\]
see \cite[Section~5.3]{KellerDerivingDG} for the dg compact-generation
theorem.

For a collection $\cU$ in a triangulated category $\mathcal T$,
write
\[
 \cU^\perp
 =\{V\in\mathcal T\mid
   \Hom_{\mathcal T}(U,V[r])=0
   \text{ for all }U\in\cU, r\in\mathbb Z\},
\]
and abbreviate $\{P\}^\perp$ to $P^\perp$.
For full triangulated subcategories $\cU,\mathcal V\subseteq\mathcal T$,
a semiorthogonal decomposition
$\mathcal T=\langle\mathcal V,\cU\rangle$ means that
$\mathcal V\subseteq\cU^\perp$, and every $X\in\mathcal T$
fits into a distinguished triangle
\[
 U_X\longrightarrow X\longrightarrow V_X\longrightarrow U_X[1],
 \qquad U_X\in\cU,\quad V_X\in\mathcal V.
\]
For background on semiorthogonal decompositions, see
\cite[Section~3]{BondalRepresentations} and
\cite[Section~2.1]{KuznetsovLuntsResolutions}.

A right dg $C$-module $P$ is \emph{semi-free} if it has an exhaustive
filtration $0=P_{-1}\subseteq P_0\subseteq P_1\subseteq\cdots$ by dg
submodules whose successive quotients are direct sums of shifts of $C_C$.
It is \emph{$K$-projective} if the complex $\Hom_C(P,N)$ is acyclic for every
acyclic right dg $C$-module $N$, and \emph{$K$-flat} if
$P\otimes_C N$ is acyclic for every acyclic left dg $C$-module $N$.
The left-module definitions are analogous.
Semi-free modules are $K$-projective and $K$-flat, so semi-free
resolutions compute derived Hom and tensor products;
see \cite[Sections~3 and~6.1]{KellerDerivingDG}.

\label{conv:derived-functors}
For an exact functor $H\colon\mathcal C\to\cD$ between triangulated
categories, we denote its left and right adjoints, when they exist, by
\[
 H^L\dashv H\dashv H^R.
\]
For a dg algebra map $u\colon S\to T$, restriction of scalars
$\Res_u\colon\D(T)\to\D(S)$ carries the standard enhanced
adjunctions
\[
 -\Lotimes_ST\dashv\Res_u\dashv\RHom_S(T,-).
\]
We write $\mu$ for multiplication, ordinary or derived according
to the displayed tensor product.  When the base needs to be specified,
we write
\[
 \mu_{T/S}\colon T\Lotimes_S T\longrightarrow T.
\]
An exact functor $H$ is \emph{conservative} if
\[
 H(X)\simeq0\quad\Longrightarrow\quad X\simeq0.
\]
Equivalently, a morphism $f$ is an isomorphism whenever $H(f)$ is.
Restriction of scalars is conservative because it leaves the
underlying complexes unchanged.

\subsection{Truncations and Tor-amplitude}
\label{subsec:truncations-tor-amplitude}

Throughout this subsection, $C$ is a nonpositive dg algebra.
We write $\tau_{\leq i},\tau_{\geq i}$ for canonical truncations of
complexes.  The standard $t$-structure on $\D(C)$ gives the notation
\[
\begin{aligned}
 \D^{\leq b}(C)&=\{E\in\D(C)\mid H^j(E)=0\text{ for }j>b\},\\
 \D^{\geq a}(C)&=\{E\in\D(C)\mid H^j(E)=0\text{ for }j<a\},\\
 \D^{[a,b]}(C)&=\D^{\geq a}(C)\cap\D^{\leq b}(C).
\end{aligned}
\]
We omit $C$ when the algebra is clear.  The heart of this $t$-structure
is equivalent to the category of right $H^0(C)$-modules.

For a right dg $C$-module $E$, we say that $E$ has
\emph{Tor-amplitude in $[a,b]$}, and write
$\Toramp_C(E)\subseteq[a,b]$, if
\[
 E\Lotimes_C N\in\D^{[a,b]}(k)
\]
for every left $H^0(C)$-module $N$, regarded as a dg $C$-module in
degree zero via $C\to H^0(C)$.
For a left dg $C$-module, use $\Toramp_{C^{\op}}(E)$ and test
right $H^0(C)$-modules.
For $E\in\D(C)$ and $F\in\D(C^{\op})$, the standard upper tensor bound is
\[
 E\in\D^{\leq a},\quad F\in\D^{\leq b}
 \quad\Longrightarrow\quad E\Lotimes_CF\in\D^{\leq a+b};
\]
see \cite[Proposition~2.8]{YekutieliDGTilting} and
\cite{MinamotoResolutions}.
If $\Toramp_C(E)\subseteq[a,b]$ and $F\in\D^{[c,d]}$, with
$c,d\in\mathbb Z$, then
\[
 E\Lotimes_CF\in\D^{[a+c,b+d]}.
\]
This follows by applying $E\Lotimes_C-$ to the finite Postnikov
filtration of $F$.  The analogous assertion holds for a Tor bound
on the left module.

\subsection{Bimodules, automorphism twists and duality}
\label{conv:central-base}
\label{subsec:perfect-bimodules}

For a dg algebra $C$, put
\[
 C^{\e}\coloneqq C^{\op}\otimes_k C.
\]
A right $C^{\e}$-module is viewed as a $C$-$C$-bimodule using the Koszul
convention
\[
 m\cdot(a^{\op}\otimes b)=(-1)^{|a||m|}amb,
 \qquad
 a^{\op}b^{\op}=(-1)^{|a||b|}(ba)^{\op}
\]
for homogeneous elements.  More generally, a dg bimodule ${}_B E_A$
is viewed as a right dg $(B^{\op}\otimes_k A)$-module.
For a homogeneous element $m\in M$, write $s^{-r}m$ for its
copy in $M[r]$, of degree $|m|-r$.  On this shifted bimodule,
\[
 a\cdot(s^{-r}m)\cdot b
   =(-1)^{r|a|}s^{-r}(amb),
 \qquad
 d(s^{-r}m)=(-1)^rs^{-r}(dm).
\]
An \emph{invertible} dg $C$-bimodule is an invertible
object of $(\D(C^{\e}),\Lotimes_C,C)$.
For a dg $C$-bimodule $P$, the power
$P^{\otimes_C^{\mathbf L}\ell}$ denotes its $\ell$-fold derived tensor
product over $C$.

For a dg algebra $B$ and
$\sigma\in\operatorname{Aut}_{\mathrm{dgAlg}}(B)$, write
\[
 \sigma^*\coloneqq\Res_\sigma\colon\D(B)\longrightarrow\D(B).
\]
For a right dg $B$-module $X$, put $X_\sigma\coloneqq\sigma^*X$.
By definition of restriction, its underlying complex is unchanged
and its right action is
\[
 x\mathbin{\cdot_\sigma}b\coloneqq x\sigma(b).
\]
Let ${}_\sigma B$ and $B_\sigma$ denote the regular dg
$B$-$B$-bimodules with left and right actions twisted by $\sigma$:
\[
\begin{aligned}
 {}_\sigma B\colon &b\cdot x\cdot c\coloneqq\sigma(b)xc,\\
 B_\sigma\colon &b\cdot x\cdot c\coloneqq bx\sigma(c).
\end{aligned}
\]
These bimodules are mutually inverse in $\D(B^{\e})$, and there
is a natural isomorphism
\[
 X_\sigma\simeq X\Lotimes_B B_\sigma.
\]
The corresponding derived Hom formula will be used to compute
twists and cotwists; compare \cite[Section~3.8]{KellerDGCategories}.

\begin{proposition}
\label{prop:twisted-regular-Hom}
For $X\in\D(B)$ and $r\in\mathbb Z$, there is a natural isomorphism
in $\D(B)$
\begin{equation}\label{eq:twisted-regular-Hom}
 \RHom_B({}_\sigma B[r],X)\simeq X_\sigma[-r]=\sigma^*X[-r].
\end{equation}
If $X\in\D(T^{\op}\otimes_k B)$ for a dg algebra $T$, this is
an isomorphism in $\D(T^{\op}\otimes_k B)$, with $\sigma^*$
twisting only the right $B$-action.
\end{proposition}

\begin{proof}
The left $B$-action on ${}_\sigma B$ induces a right $B$-action
on $\Hom_B({}_\sigma B,X)$ by precomposition.  For homogeneous
$f\in\Hom_B({}_\sigma B,X)$ and $b,b'\in B$, this action is
\[
 (f\cdot b)(b')\coloneqq f(\sigma(b)b').
\]
For $r=0$, evaluation at $1$ identifies the underlying Hom complex
with $X$ and satisfies
\[
 (f\cdot b)(1)=f(\sigma(b))=f(1)\sigma(b).
\]
It therefore identifies $\Hom_B({}_\sigma B,X)$ with $X_\sigma$.
Since $({}_\sigma B)_B=B_B$ is $K$-projective, ordinary Hom computes
derived Hom here.  The result for general $r$ follows by shifting.
Both evaluation and the Hom--shift isomorphism respect any additional
left $T$-action.
\end{proof}

We recall two standard consequences of tensor--Hom duality for dg
bimodules; see \cite[Section~6.2]{KellerDerivingDG} and
\cite[Lemma~2.1 and Corollary~2.2]{AnnoLogvinenko}.

\begin{lemma}
\label{lem:perfect-bimodule-duality}
Let $A$ and $B$ be dg $k$-algebras.
\begin{enumerate}[label=\textup{(\arabic*)}]
\item Let ${}_B E_A$ be a dg bimodule with $E_A\in\per(A)$, and put
$E^\vee\coloneqq\RHom_A(E,A)\in\D(A^{\op}\otimes_k B)$,
with its induced $A$--$B$-actions.
For $M\in\D(A)$, evaluation gives a natural isomorphism in $\D(B)$
\[
 M\Lotimes_A E^\vee\xrightarrow{\sim}\RHom_A(E,M).
\]
If $M$ also carries a compatible left action of a dg algebra $T$,
this is an isomorphism in $\D(T^{\op}\otimes_k B)$.

\item For a dg $A$-bimodule $I$, the adjunction on $\D(A)$
\[
 -\Lotimes_A I\ \dashv\ \RHom_A(I,-)
\]
is an adjoint equivalence if and only if $I$ is invertible in
$\D(A^{\e})$.  In this case $I_A\in\per(A)$ and
${}_AI\in\per(A^{\op})$.  With
$I^\vee\coloneqq\RHom_A(I,A)$, there are isomorphisms
\[
 I^\vee\simeq I^{-1}\quad\text{in }\D(A^{\e}),\qquad
 \RHom_A(I,-)\simeq-\Lotimes_A I^{-1}.
\]
\end{enumerate}
\end{lemma}

\begin{proof}
(1) The evaluation map respects the right $B$-action and any
compatible left $T$-action.  For fixed $M$, it is an isomorphism on
underlying complexes when $E_A=A_A$, and this property is preserved
under shifts, cones and direct summands in $E_A$.  It therefore holds
for $E_A\in\per(A)=\thick(A)$, giving the asserted isomorphism
in $\D(B)$ and, when applicable, in $\D(T^{\op}\otimes_k B)$.

(2) If $I$ is invertible, then $-\Lotimes_A I$ is an equivalence,
so its tensor--Hom adjunction is an adjoint equivalence.
Conversely, suppose that $F=-\Lotimes_A I$ is an equivalence.
Since $F$ preserves compact objects, $I_A=F(A_A)\in\per(A)$.
Part~(1) identifies $F^R$ with $-\Lotimes_A I^\vee$.
Evaluating the tensor--Hom unit and counit at $A_A$, and retaining
the induced left $A$-action, gives the bimodule maps
\[
 A\longrightarrow I\Lotimes_A I^\vee,
 \qquad I^\vee\Lotimes_A I\longrightarrow A.
\]
These maps are isomorphisms after forgetting the left $A$-action,
and hence in $\D(A^{\e})$.  Thus $I^\vee\simeq I^{-1}$,
with these maps giving coevaluation and evaluation.
On left modules, $I\Lotimes_A-$ is an equivalence with inverse
$I^\vee\Lotimes_A-$.  It sends ${}_AA$ to ${}_AI$ and preserves
compact objects, so ${}_AI\in\per(A^{\op})$.
\end{proof}

\subsection{Sources and comparisons}
\label{subsec:source-comparisons}

We form functorial cones, fibres and adjunction comparisons in the
standard dg enhancements.  For a morphism $f\colon X\to Y$, write
\[
 \fib(f)\coloneqq\Cone(f)[-1],\qquad
 \fib(f)\longrightarrow X\xrightarrow{f}Y\longrightarrow\fib(f)[1].
\]
Bimodule isomorphisms are understood in the indicated derived
categories.  When compatibility with structure maps is required,
we express it by a commutative diagram.

\begin{definition}
\label{def:source-comparisons}
Let $S$ be a dg $k$-algebra.  A \emph{source under $S$} is a dg
algebra $L$ with a specified map $u\colon S\to L$.
A comparison of sources is a dg algebra map $f\colon L\to L'$ making
the following triangle commute:
\[
\begin{tikzcd}[column sep=1.5em,row sep=large]
 L\arrow[rr,"f"]&&L'\\
 &S\arrow[ul,"u"]\arrow[ur,"u'"']&
\end{tikzcd}
\]
Two sources under $S$ are \emph{equivalent} if they are connected
by a zigzag of quasi-isomorphisms under $S$.
\end{definition}

For a quasi-isomorphism $f$ as above, put
$K\coloneqq\fib(u)$ and $K'\coloneqq\fib(u')$.
There is a commutative diagram of distinguished triangles in
$\D(S^{\e})$:
\[
\begin{tikzcd}[column sep=large,row sep=large]
 K\arrow[r]\arrow[d,"g"',"\sim"]
   &S\arrow[r,"u"]\arrow[d,equal]
   &L\arrow[r]\arrow[d,"f","\sim"']
   &K[1]\arrow[d,"{g[1]}","\sim"']\\
 K'\arrow[r]
   &S\arrow[r,"u'"']
   &L'\arrow[r]
   &K'[1].
\end{tikzcd}
\]

For a cofibrant replacement $c\colon S'\xrightarrow{\sim}S$,
precomposition of structure maps with $c$ induces an equivalence
between the categories of dg algebras under $S$ and under $S'$ after localisation at
quasi-isomorphisms.  This follows from left properness of dg
algebras over a field
\cite[Proposition~2.6 and Theorem~2.14]{BraunChuangLazarev}.
Thus comparisons under the fixed algebra $S$ compute the derived
under category.  When changing dg algebra models, we transport the
source maps and the associated restriction functors along these
comparisons, using a common cofibrant replacement of the base when
necessary.

Restriction along a source $u\colon S\to L$ is
$\Res_u\simeq-\Lotimes_L L_S$.
For a dg algebra map $f\colon L\to L'$ in a commuting source triangle,
put
\[
 F\coloneqq\Res_u,\qquad
 F'\coloneqq\Res_{u'},\qquad
 \Phi\coloneqq\Res_f.
\]
Then $F'=F\Phi$, giving the diagram
\[
\begin{tikzcd}[column sep=large,row sep=large]
 \D(L')\arrow[rr,"\Phi"]\arrow[dr,"F'"']
 &&\D(L)\arrow[dl,"F"]\\
 &\D(S).&
\end{tikzcd}
\]
If $f$ is a quasi-isomorphism, then $\Phi$ is an equivalence
\cite[Section~3.8]{KellerDGCategories}, and the adjoints are identified by
\[
 \Phi(F')^L\simeq F^L,\qquad
 \Phi(F')^R\simeq F^R.
\]
With the conventions of \cref{subsec:spherical-conventions}, we obtain
\[
 \Tw_{F'}\simeq\Tw_F,\qquad
 \Phi\Cotw_{F'}\simeq\Cotw_F\Phi.
\]
These comparisons preserve the units, counits and defining twist and
cotwist triangles by \cref{lem:spherical-equivalence-transport};
they apply to zigzags by composition.

The following table summarises the bimodule notation used for source
maps, their factorisations and finite truncations.
In the last row, $Q$ is nonpositive and $r\geq1$.
\begin{center}
\begin{tabular}{@{}p{0.25\linewidth}>{\raggedright\arraybackslash}p{0.70\linewidth}@{}}
\textbf{Setting}&\textbf{Bimodules and reference}\\[3pt]
$u\colon S\to L$&
$K\coloneqq\fib(S\to L)\in\D(S^{\e})$ and
$U\coloneqq\Cone(L\Lotimes_S L\xrightarrow{\mu}L)\in\D(L^{\e})$;
\cref{prop:ring-morphism-formulas}.\\[3pt]
$A\to Q\to L$&
$I\coloneqq\fib(A\to Q)$ and $I_L\coloneqq\fib(A\to L)$ in $\D(A^{\e})$;
$J_L\coloneqq\fib(Q\to L)\in\D(Q^{\e})$;
\cref{lem:composite-fibre-comparison}.\\[3pt]
$L_r\coloneqq\tau_{\geq1-r}Q$&
$I_r\coloneqq I_{L_r}\in\D(A^{\e})$ and
$J_r\coloneqq J_{L_r}\in\D(Q^{\e})$;
\cref{subsec:truncation-functors}.
\end{tabular}
\end{center}

\section{Spherical restrictions and localisation}
\label{sec:spherical-restrictions}

We characterise spherical restriction along a dg algebra map by
invertibility of its fibre bimodule in
\cref{thm:spherical-restriction-criterion}.  When adjoints are easier
to compute, \cref{cor:adjoint-comparison-criterion} instead uses an
autoequivalent cotwist and an isomorphism of adjoints.
We then compare restrictions through a homological epimorphism
and identify the obstruction to lifting sphericality in
\cref{prop:homological-epimorphism-lifting}.  These general results
will be applied to derived idempotent quotients in
\cref{sec:quotient-recollements}.

\subsection{Spherical adjunctions}
\label{subsec:spherical-conventions}

Let $H\colon \mathcal C\to\cD$ be an exact functor between
idempotent-complete triangulated categories, with adjoints
$H^L\dashv H\dashv H^R$.  Assume that this adjoint triple lifts
to an adjoint triple of dg quasi-functors between fixed
pretriangulated dg enhancements.  All functor triangles, fibres
and canonical comparisons below are formed in these enhancements,
following \cite[Sections~4.1--4.2]{AnnoLogvinenko}.
For $H\dashv H^R$ and $H^L\dashv H$, write the units and counits as
\[
\begin{aligned}
 \eta^R&\colon \id_{\mathcal C}\longrightarrow H^RH,
 &\varepsilon^R&\colon HH^R\longrightarrow\id_{\cD},\\
 \eta^L&\colon \id_{\cD}\longrightarrow HH^L,
 &\varepsilon^L&\colon H^LH\longrightarrow\id_{\mathcal C},
\end{aligned}
\]
respectively; we omit the superscripts when the adjunction is clear.
The twist, cotwist and their
dual functors are defined by the four triangles of
\cite[Section~5.1]{AnnoLogvinenko}:
\begin{align*}
 HH^R&\xrightarrow{\varepsilon}\id_{\cD}
    \longrightarrow\Tw_H\longrightarrow,
 &\Tw_H^\vee&\longrightarrow\id_{\cD}
    \xrightarrow{\eta}HH^L\longrightarrow,\\
 \Cotw_H&\longrightarrow\id_{\mathcal C}
    \xrightarrow{\eta}H^RH\longrightarrow,
 &H^LH&\xrightarrow{\varepsilon}\id_{\mathcal C}
    \longrightarrow\Cotw_H^\vee\longrightarrow.
\end{align*}
The enhanced adjunctions induce
$\Tw_H^\vee\dashv\Tw_H$ and
$\Cotw_H^\vee\dashv\Cotw_H$,
with specified units and counits
\cite[Propositions~5.3--5.5]{AnnoLogvinenko}.
The superscript $\vee$ denotes these dual functors; it does not
assert that they are inverse equivalences.
The triangular identities of the enhanced adjunctions give natural
isomorphisms
\begin{equation}\label{eq:twist-cotwist-image}
 \Tw_HH\simeq H\Cotw_H[2],\qquad
 \Tw_H^\vee H\simeq H\Cotw_H^\vee[-2].
\end{equation}
See \cite[Lemma~1.5]{Meachan} for the corresponding adjunction
calculation.

We use the notation of Anno--Logvinenko for the canonical
comparisons \cite[(5.11)--(5.12)]{AnnoLogvinenko}, using
superscripts $L$ and $R$ when distinguishing the adjunctions:
\[
\begin{aligned}
 \beta_H\colon
 H^L\Tw_H[-1]&\longrightarrow H^LHH^R
       \xrightarrow{\varepsilon^LH^R}H^R,\\
 \alpha_H\colon
 H^R&\xrightarrow{H^R\eta^L}H^RHH^L
       \longrightarrow\Cotw_HH^L[1].
\end{aligned}
\]
The unnamed arrows are induced by the defining twist and
cotwist triangles.

\begin{theorem}[Anno--Logvinenko
  {\cite[Theorem~5.1]{AnnoLogvinenko}}]
\label{thm:AL-two-out-of-four}
Let $H$ have enhanced left and right adjoints as above.  Any two of
the following conditions imply all four:
\begin{enumerate}[label=\textup{(\arabic*)}]
 \item $\Tw_H$ is an autoequivalence;
 \item $\Cotw_H$ is an autoequivalence;
 \item $\beta_H\colon H^L\Tw_H[-1]\to H^R$ is an isomorphism;
 \item $\alpha_H\colon H^R\to\Cotw_HH^L[1]$ is an isomorphism.
\end{enumerate}
\end{theorem}

We call $H$ \emph{spherical} when these four conditions hold.
In that case the dual functors are the inverses:
$\Tw_H^\vee\simeq\Tw_H^{-1}$ and
$\Cotw_H^\vee\simeq\Cotw_H^{-1}$.
The following triangles relate the defect of $\alpha_H$ to the
units of the twist and cotwist adjunctions.

\begin{lemma}
\label{lem:canonical-comparison-defects}
Put $\mathcal K_H=\fib(\alpha_H)$.  The specified adjunction
units fit into natural triangles
\[
\begin{aligned}
 \mathcal K_HH&\longrightarrow\id_{\mathcal C}
   \xrightarrow{\eta}\Cotw_H\Cotw_H^\vee\longrightarrow,\\
 H\mathcal K_H&\longrightarrow\id_{\cD}
   \xrightarrow{\eta}\Tw_H\Tw_H^\vee\longrightarrow.
\end{aligned}
\]
\end{lemma}

\begin{proof}
Diagram (5.34) of \cite{AnnoLogvinenko} identifies the functor
induced by its bimodule $Q$ with $\mathcal K_H$.
The bottom rows of (5.44) and (5.41) give the two triangles.
Propositions~5.4--5.5 of \emph{loc.\ cit.} identify the displayed
maps with the specified adjunction units.
\end{proof}

Restriction of scalars along a dg algebra morphism is conservative
by \cref{conv:derived-functors}.  The following consequence of
the Anno--Logvinenko criterion therefore detects sphericality of
the restriction functors considered below from their twists.

\begin{corollary}
\label{cor:conservative-spherical-criterion}
Let $H\colon \mathcal C\to\cD$ be conservative, with enhanced
left and right adjoints as above.  Then
\[
 H\text{ is spherical}
 \quad\Longleftrightarrow\quad
 \Tw_H\text{ is an autoequivalence}.
\]
\end{corollary}

\begin{proof}
The forward implication follows from the definition.
Conversely, suppose that $\Tw_H$ is an autoequivalence.
The unit of $\Tw_H^\vee\dashv\Tw_H$ is then an isomorphism,
so the triangle of \cref{lem:canonical-comparison-defects}
\[
 H\mathcal K_H\longrightarrow\id_{\cD}
   \xrightarrow{\eta}\Tw_H\Tw_H^\vee\longrightarrow
\]
gives
\begin{align*}
 H\mathcal K_H\simeq0
 &\Longrightarrow\mathcal K_H\simeq0
   \tag{since $H$ is conservative}\\
 &\Longrightarrow
   \alpha_H\colon H^R\xrightarrow{\sim}\Cotw_HH^L[1].
\end{align*}
Conditions \textup{(1)} and \textup{(4)} of
\cref{thm:AL-two-out-of-four} give sphericality.
\end{proof}

\Needspace{20\baselineskip}
The next lemma records how equivalences of source and target
transport adjunctions and their defining twist and cotwist triangles.

\begin{lemma}
\label{lem:spherical-equivalence-transport}
For $i=1,2$, let $H_i\colon \mathcal C_i\to\cD_i$ have
enhanced adjoints $H_i^L\dashv H_i\dashv H_i^R$.
Let $\Phi_{\mathcal C}\colon \mathcal C_1\xrightarrow{\sim}\mathcal C_2$
and $\Phi_{\cD}\colon \cD_1\xrightarrow{\sim}\cD_2$
be equivalences induced by invertible quasi-functors between the
chosen dg enhancements.  Suppose that
$\Phi_{\cD}H_1\simeq H_2\Phi_{\mathcal C}$ is induced by a
specified isomorphism of quasi-functors.
Then the vertical equivalences intertwine the horizontal functors
and loops in the following diagram:
\[
\begin{tikzcd}[column sep=7em,row sep=6em]
 \mathcal C_1
   \arrow[r,"H_1" description]
   \arrow[d,"\Phi_{\mathcal C}"',"\sim"]
   \arrow[loop,out=145,in=215,distance=2.5em,"\Cotw_{H_1}"']
 &\cD_1
   \arrow[l,bend right=35,"H_1^L" description]
   \arrow[l,bend left=35,"H_1^R" description]
   \arrow[d,start anchor=south,end anchor=north,"\Phi_{\cD}","\sim"']
   \arrow[loop,out=35,in=325,distance=2.5em,"\Tw_{H_1}"]\\
 \mathcal C_2
   \arrow[r,"H_2" description]
   \arrow[loop,out=145,in=215,distance=2.5em,"\Cotw_{H_2}"']
 &\cD_2
   \arrow[l,bend right=35,"H_2^L" description]
   \arrow[l,bend left=35,"H_2^R" description]
   \arrow[loop,out=35,in=325,distance=2.5em,"\Tw_{H_2}"]
\end{tikzcd}
\]
The induced comparisons preserve the units, counits and defining
triangles, and the same holds for the dual twist and cotwist.
In particular,
\[
 H_1\text{ is spherical}\quad\Longleftrightarrow\quad
 H_2\text{ is spherical}.
\]
\end{lemma}

\begin{proof}
Choose enhanced quasi-inverses of $\Phi_{\mathcal C}$ and
$\Phi_{\cD}$.  Transporting the adjunctions along the
specified comparison gives
\[
 H_2^L\simeq\Phi_{\mathcal C}H_1^L\Phi_{\cD}^{-1},
 \qquad
 H_2^R\simeq\Phi_{\mathcal C}H_1^R\Phi_{\cD}^{-1}.
\]
By uniqueness of adjoints, the transported adjoints are canonically
isomorphic to $H_2^L$ and $H_2^R$, with the isomorphisms
intertwining the corresponding units and counits; see
\cite[Lemmas~C.1--C.2 and Propositions~C.3--C.4]{BodzentaBondal}.
In particular, the counits and their cones give an isomorphism
of triangles of functors from $\cD_1$ to $\cD_2$:
\[
\begin{tikzcd}[column sep=large,row sep=large]
 \Phi_{\cD}H_1H_1^R
   \arrow[r,"\Phi_{\cD}\varepsilon_1"]
   \arrow[d,"\sim"']
 &\Phi_{\cD}\arrow[r]\arrow[d,equal]
 &\Phi_{\cD}\Tw_{H_1}\arrow[r]\arrow[d,"\sim"]&{}\\
 H_2H_2^R\Phi_{\cD}
   \arrow[r,"\varepsilon_2\Phi_{\cD}"']
 &\Phi_{\cD}\arrow[r]
 &\Tw_{H_2}\Phi_{\cD}\arrow[r]&{}.
\end{tikzcd}
\]
Here the cones are formed in the chosen enhancements.
The analogous comparison of units and their fibres gives
\[
 \Phi_{\mathcal C}\Cotw_{H_1}
   \simeq\Cotw_{H_2}\Phi_{\mathcal C}.
\]
Applying the same argument to the other adjunction transports
the dual twist and cotwist.  The induced twist and cotwist
adjunctions are preserved as well, since their units and counits
are constructed from the transported adjunction data.
Thus the twists and cotwists for $H_1$ are autoequivalences if
and only if those for $H_2$ are.  The sphericality equivalence
follows from \cref{thm:AL-two-out-of-four}(1),(2).
\end{proof}

\subsection{Spherical restriction criteria}
\label{subsec:dg-restriction-criteria}

Let $u\colon S\to L$ be a morphism of dg $k$-algebras, and put
\[
 F=\Res_u\colon \D(L)\longrightarrow\D(S),
\]
with its standard enhanced adjoints $F^L,F^R$ as in
\cref{conv:derived-functors}.  Put
\[
\begin{aligned}
 K&=\fib(S\xrightarrow{u}L)\in\D(S^{\e}),\\
 U&=\Cone(L\Lotimes_S L\xrightarrow{\mu}L)\in\D(L^{\e}).
\end{aligned}
\]
For ordinary ring morphisms, Godinho obtains these formulas under
a perfectness assumption on the restricted target module
\cite[Corollaries~3.8 and~3.15]{GodinhoTwist}.
We give the tensor--Hom calculation for arbitrary dg algebra maps,
identifying the maps induced by $u$ and $\mu$ with the adjunction
maps and retaining the bimodule actions.

\Needspace{18\baselineskip}
\begin{proposition}
\label{prop:ring-morphism-formulas}
There are natural identifications of adjunctions
\[
\begin{aligned}
 \Tw_F^{\vee}\simeq-\Lotimes_S K
   &\quad\dashv\quad \RHom_S(K,-)\simeq\Tw_F,\\
 \Cotw_F^{\vee}\simeq-\Lotimes_L U
   &\quad\dashv\quad \RHom_L(U,-)\simeq\Cotw_F.
\end{aligned}
\]
Their defining triangles are as follows.
\begin{enumerate}[label=\textup{(\arabic*)}]
\item For $X\in\D(S)$, the counit of $F\dashv F^R$ and
the unit of $F^L\dashv F$ give triangles in $\D(S)$:
\[
\begin{aligned}
 &\RHom_S(L,X)\Lotimes_L L_S
   \xrightarrow{\varepsilon}X
       \longrightarrow\RHom_S(K,X)\longrightarrow,\\
 &X\Lotimes_S K
   \longrightarrow X\xrightarrow{\eta}
       (X\Lotimes_S L)\Lotimes_L L_S\longrightarrow.
\end{aligned}
\]
\item For $Y\in\D(L)$, the unit of $F\dashv F^R$ and
the counit of $F^L\dashv F$ give triangles in $\D(L)$:
\[
\begin{aligned}
 &\RHom_L(U,Y)
   \longrightarrow Y\xrightarrow{\eta}
       \RHom_S(L,Y\Lotimes_L L_S)\longrightarrow,\\
 &(Y\Lotimes_L L_S)\Lotimes_S L
   \xrightarrow{\varepsilon}Y
       \longrightarrow Y\Lotimes_L U\longrightarrow.
\end{aligned}
\]
\end{enumerate}
The triangles are natural in $X$ and $Y$.
If $X$ or $Y$ has a compatible left action of a dg $k$-algebra $T$,
the corresponding triangles lie in $\D(T^{\op}\otimes_k S)$ or
$\D(T^{\op}\otimes_k L)$, respectively, and all displayed maps
preserve that action.
\end{proposition}

\begin{proof}
Apply $\RHom_S(-,X)$ and $X\Lotimes_S-$ to the bimodule triangle
$K\to S\xrightarrow{u}L\to$.
Under the standard identifications, precomposition with $u$ is the
evaluation counit
$\RHom_S(L,X)\Lotimes_L L_S\to X$, while tensoring $u$ with $X$
gives the unit $X\to(X\Lotimes_S L)\Lotimes_L L_S$.
This proves \textup{(1)}.

For \textup{(2)}, restriction is naturally identified with
$\Res_uY\simeq Y\Lotimes_L L_S$.
The extension--restriction adjunction therefore gives
\[
 \RHom_L(L\Lotimes_S L,Y)
   \simeq\RHom_S(L,Y\Lotimes_L L_S),
\]
under which precomposition with multiplication $\mu$ is the unit
$\eta$.  Applying $\RHom_L(-,Y)$ to
$L\Lotimes_S L\xrightarrow{\mu}L\to U\to$ gives the cotwist
triangle.
Tensoring the same triangle with $Y$ gives the dual cotwist
triangle: the associativity isomorphism
\[
 (Y\Lotimes_L L_S)\Lotimes_S L
   \simeq Y\Lotimes_L(L\Lotimes_S L)
\]
identifies the multiplication map with $\varepsilon$.
The Hom triangles are right adjoint to the tensor triangles,
so the tensor--Hom adjunctions for $K$ and $U$ identify the twist
and cotwist adjunctions.  All constructions preserve a compatible
left $T$-action.
\end{proof}

\Needspace{12\baselineskip}
Since restriction $F=\Res_u$ is conservative,
\cref{cor:conservative-spherical-criterion}, together with
the preceding formulas and perfect bimodule duality, gives the
following criterion.

\begin{theorem}[Spherical restriction criterion]
\label{thm:spherical-restriction-criterion}
The following conditions are equivalent:
\[
\begin{aligned}
 F\text{ is spherical}
 &\quad\Longleftrightarrow\quad
 K\text{ is invertible in }\D(S^{\e})\\
 &\quad\Longleftrightarrow\quad
 \Tw_F\text{ is an autoequivalence of }\D(S).
\end{aligned}
\]
Under these conditions,
\[
 L_S\in\per(S),\qquad {}_SL\in\per(S^{\op}),
\]
$U$ is invertible in $\D(L^{\e})$, and
\[
\begin{aligned}
 \Tw_F&\simeq\RHom_S(K,-)\simeq-\Lotimes_S K^{-1},
 &\Tw_F^{-1}&\simeq-\Lotimes_S K,\\
 \Cotw_F&\simeq\RHom_L(U,-)\simeq-\Lotimes_L U^{-1},
 &\Cotw_F^{-1}&\simeq-\Lotimes_L U.
\end{aligned}
\]
\end{theorem}

\begin{proof}
\Cref{lem:perfect-bimodule-duality} and the twist adjunction in
\cref{prop:ring-morphism-formulas} identify invertibility of $K$
with the autoequivalence property of $\Tw_F$.
Under either condition, $K$ is perfect left and right over $S$,
so the triangle $K\to S\to L\to$ gives the two perfectness
assertions for $L$.
Since $F$ is conservative, \cref{cor:conservative-spherical-criterion}
identifies these conditions with sphericality of $F$.
Applying \cref{lem:perfect-bimodule-duality} to the cotwist
adjunction makes $U$ invertible and gives the displayed twist
and cotwist formulas.
\end{proof}

Meachan proves an adjoint-comparison criterion for Fourier--Mukai
kernels \cite[Proposition~3.2]{Meachan}.
The following form adapts that argument to unbounded derived
categories of dg modules, using compact localisation; compare
\cite[Proposition~4.1.2]{HocheneggerMeachan}.

\begin{corollary}
\label{cor:adjoint-comparison-criterion}
Let $u\colon S\to L$ be a dg algebra map, with restriction
$F=\Res_u\colon \D(L)\to\D(S)$.
Put $C\coloneqq\Cotw_F$ and $C^\vee\coloneqq\Cotw_F^\vee$.
Suppose that $C$ is an autoequivalence.  Then
\[
 F\text{ is spherical}
 \quad\Longleftrightarrow\quad F^R\simeq CF^L[1],
\]
where the right-hand condition requires only the existence of a
natural isomorphism.  In this case the canonical comparison
$\alpha_F\colon F^R\to CF^L[1]$ is an isomorphism.
\end{corollary}

\begin{proof}
Sphericality supplies the canonical isomorphism $\alpha_F$.
Conversely, fix a natural isomorphism
$\widetilde\alpha_F\colon F^R\xrightarrow{\sim}CF^L[1]$, and put
$P=F(L)=L_S$ and $\mathcal K_F=\fib(\alpha_F)$.
Since $F^R=\RHom_S(P,-)$, one has $P^\perp=\ker F^R$.
On $P^\perp$, both $F^R$ and $CF^L[1]$ vanish by
$\widetilde\alpha_F$; hence $\mathcal K_F$ vanishes there.

The equivalence $C$ and the left adjoint $F^L$ preserve
coproducts, so $\widetilde\alpha_F$ shows that $F^R$ does
as well.  Since its right adjoint $F^R$ preserves coproducts,
$F$ preserves compact objects.  In particular, $P=F(L)$ is
compact in $\D(S)$.
The defining triangle of $\mathcal K_F$ also shows that
$\mathcal K_F$ preserves coproducts.
Since $C$ is an equivalence, the source unit triangle of
\cref{lem:canonical-comparison-defects} becomes
\[
 \mathcal K_FF\longrightarrow\id_{\D(L)}
       \xrightarrow{\sim}CC^\vee\longrightarrow.
\]
Hence $\mathcal K_FF=0$, and in particular $\mathcal K_F(P)=0$.
Thus $\mathcal K_F$ vanishes on $\Loc(P)$.

Compact localisation gives, for every $X\in\D(S)$, a triangle
\[
 X_P\longrightarrow X\longrightarrow X_{P^\perp}\longrightarrow,
 \qquad X_P\in\Loc(P),\quad X_{P^\perp}\in P^\perp;
\]
see \cite[Remark~1.3 and \S4]{DwyerGreenlees}.
Applying $\mathcal K_F$ to this triangle gives
$\mathcal K_F(X)=0$.  Thus $\alpha_F$ is an isomorphism, and
\cref{thm:AL-two-out-of-four}(2),(4) proves sphericality.
\end{proof}

\subsection{Homological epimorphisms and localisation}

For a factorisation $A\to Q\to L$, we first compare the fibre
bimodules of $A\to Q$, $Q\to L$ and $A\to L$.  The octahedron below will be applied
to finite truncations of $Q$ in \cref{sec:finite-sources}.
When $q\colon A\to Q$ is a homological epimorphism, extending
either bimodule action of $I_L$ along $q$ gives $J_L$, compatibly
with the fibre maps to $Q$.

Recall that $q\colon A\to Q$ is a homological epimorphism if multiplication
$Q\Lotimes_AQ\to Q$ is an isomorphism in $\D(Q^{\e})$.
Equivalently, restriction $\Res_q\colon \D(Q)\to\D(A)$
is fully faithful; see
\cite[\S4, Lemma~4]{NicolasSaorinRecollement}.
Restriction of bimodule actions along $q$ is understood below.

\Needspace{18\baselineskip}
\begin{lemma}
\label{lem:composite-fibre-comparison}
Let $A\xrightarrow{q}Q\xrightarrow{v}L$ be dg algebra maps,
and write
\[
 I=\fib(q),\qquad I_L=\fib(vq),\qquad J_L=\fib(v).
\]
\begin{enumerate}[label=\textup{(\arabic*)}]
\item The three defining fibre triangles fit into the following
natural octahedron in $\D(A^{\e})$:
\[
\begin{tikzpicture}[x=.82cm,y=.65cm,baseline=(A.base),
  every node/.style={inner sep=2pt}]
 \node (I) at (0,0) {$I$};
 \node (IL) at (1.6,2.4) {$I_L$};
 \node (JL) at (3.2,4.8) {$J_L$};
 \node (A) at (3.2,1.6) {$A$};
 \node (Q) at (4.8,2.4) {$Q$};
 \node (L) at (6.4,0) {$L$};
 \draw[->] (I) -- (IL);
 \draw[->] (IL) -- (JL);
 \draw[->] (JL) -- (Q);
 \draw[->] (Q) -- node[above right] {$\scriptstyle v$} (L);
 \draw[->] (I) -- (A);
 \draw[->] (IL) -- (A);
 \draw[->] (A) -- node[above left] {$\scriptstyle q$} (Q);
 \draw[->] (A) -- node[below left] {$\scriptstyle vq$} (L);
 \draw[->] (JL) -- (4.2,6.3);
 \draw[->] (Q) -- (6.2,3.1);
 \draw[->] (L) -- (7.8,-.7);
 \draw[->] (L) -- (7.4,-1.5);
\end{tikzpicture}
\]
Its fourth triangle is
\[
 I\longrightarrow I_L\longrightarrow J_L\longrightarrow I[1].
\]
\Needspace{18\baselineskip}
\item If $q$ is a homological epimorphism, the comparison
$I_L\to J_L$ in \textup{(1)} induces the following commutative
diagrams, whose horizontal arrows are isomorphisms:
\[
\begin{tikzcd}[column sep=1.5em,row sep=large]
 Q\Lotimes_AI_L\arrow[rr,"\sim"]\arrow[dr]
   &&J_L\arrow[dl]\\
   &Q&
\end{tikzcd}
\qquad\text{in }\D(Q^{\op}\otimes_k A),
\]
\[
\begin{tikzcd}[column sep=1.5em,row sep=large]
 I_L\Lotimes_AQ\arrow[rr,"\sim"]\arrow[dr]
   &&J_L\arrow[dl]\\
   &Q&
\end{tikzcd}
\qquad\text{in }\D(A^{\op}\otimes_k Q).
\]
Here the maps to $Q$ are induced by the defining fibre maps
$I_L\to A$ and $J_L\to Q$.
\end{enumerate}
\end{lemma}

\begin{proof}
For \textup{(1)}, the octahedral axiom applied to
$A\xrightarrow{q}Q\xrightarrow{v}L$ gives the fourth triangle
and the displayed diagram, with connecting map
$J_L\to Q\to I[1]$.  The specified fibres in the fixed
enhancement give its natural maps.

For \textup{(2)}, multiplication gives action isomorphisms
\[
 Q\Lotimes_AL
 \simeq(Q\Lotimes_AQ)\Lotimes_QL
 \xrightarrow{\sim}L,
 \qquad Q\Lotimes_AA\xrightarrow{\sim}Q.
\]
Tensoring the defining fibre triangle of $I_L$ on the left by
$Q$ gives a morphism of triangles
\[
\begin{tikzcd}[column sep=large,row sep=large]
 Q\Lotimes_AI_L\arrow[r]\arrow[d]
   &Q\Lotimes_AA\arrow[r]\arrow[d,"\sim"]
   &Q\Lotimes_AL\arrow[r]\arrow[d,"\sim"]&{}\\
 J_L\arrow[r]
   &Q\arrow[r,"v"']
   &L\arrow[r]&{}
\end{tikzcd}
\]
in $\D(Q^{\op}\otimes_k A)$, where the left vertical map
is induced by $I_L\to J_L$ and the left $Q$-action on $J_L$.
The other two vertical maps are the displayed action
isomorphisms, so the left vertical map is also an isomorphism.
The left square gives the first diagram in the statement.
Tensoring on the right by $Q$ gives the second diagram in
$\D(A^{\op}\otimes_k Q)$ in the same way.
\end{proof}

Assume now that $q\colon A\to Q$ is a homological epimorphism,
and retain the notation of \cref{lem:composite-fibre-comparison}.
The restriction functors factor as
\[
\begin{tikzcd}[column sep=large,row sep=large]
 \D(L)\arrow[r,"G=\Res_v"]
       \arrow[dr,"F=\Res_{vq}"']
 &\D(Q)\arrow[d,"i_*=\Res_q"]\\
 &\D(A).
\end{tikzcd}
\]
The restriction $i_*$ has the adjoint chain
\[
 i^*=-\Lotimes_AQ\dashv i_*\dashv i^!=\RHom_A(Q,-).
\]
Its full faithfulness makes the counit of $i^*\dashv i_*$
and the unit of $i_*\dashv i^!$ isomorphisms:
\begin{equation}\label{eq:hepi-adjunction-identities}
 i^*i_*\xrightarrow[\varepsilon]{\sim}\id_{\D(Q)}
       \xrightarrow[\eta]{\sim}i^!i_*.
\end{equation}
The composite adjunctions for $F=i_*G$ therefore give
\begin{equation}\label{eq:composite-restriction-adjoints}
\begin{aligned}
 F^L&\simeq G^Li^*,& F^R&\simeq G^Ri^!,\\
 F^Li_*&\simeq G^L,& F^Ri_*&\simeq G^R.
\end{aligned}
\end{equation}
The unit and counit of $F\dashv F^R$ factor as
\begin{equation}\label{eq:composite-restriction-unit-counit}
\begin{aligned}
 &\id\xrightarrow{\eta}G^RG
       \xrightarrow{G^R\eta G}G^Ri^!i_*G=F^RF,\\
 &FF^R=i_*GG^Ri^!\xrightarrow{i_*\varepsilon i^!}i_*i^!
       \xrightarrow{\varepsilon}\id.
\end{aligned}
\end{equation}
Applying the octahedral axiom to the first composite and its
fibres, and to the second composite and its cones, gives
\begin{equation}\label{eq:composite-twist-cotwist}
\begin{aligned}
 &\Cotw_G\longrightarrow\Cotw_F
    \longrightarrow G^R\Cotw_{i_*}G\longrightarrow,\\
 &i_*\Tw_Gi^!\longrightarrow\Tw_F
    \longrightarrow\Tw_{i_*}\longrightarrow;
\end{aligned}
\end{equation}
see \cite[Proposition~4.4.1]{HocheneggerMeachan}.
Since the unit in \eqref{eq:hepi-adjunction-identities} is an
isomorphism, $\Cotw_{i_*}=0$, so the first triangle gives
\[
 \Cotw_G\xrightarrow{\sim}\Cotw_F.
\]
The following proposition realises this common cotwist
by a bimodule kernel and identifies the defining twist triangles
after precomposition with $i_*$.

\begin{proposition}
\label{prop:homological-epimorphism-comparison}
For the factorisation above, the following hold.
\begin{enumerate}[label=\textup{(\arabic*)}]
\item The change-of-base map gives a commutative diagram
\[
\begin{tikzcd}[column sep=1.5em,row sep=large]
 L\Lotimes_A L\arrow[rr,"\sim"]\arrow[dr,"\mu_{L/A}"']
   &&L\Lotimes_Q L\arrow[dl,"\mu_{L/Q}"]\\
   &L&
\end{tikzcd}
\qquad\text{in }\D(L^{\e}).
\]
With $U\coloneqq \Cone(L\Lotimes_Q L\xrightarrow{\mu_{L/Q}}L)$,
the common cotwist is
\[
 C\coloneqq \Cotw_F\simeq\Cotw_G\simeq\RHom_L(U,-).
\]
The comparison in \eqref{eq:composite-twist-cotwist} identifies
the defining cotwist triangles:
\[
\begin{tikzcd}[column sep=large,row sep=large]
 \Cotw_G\arrow[r]\arrow[d,"\sim"']
   &\id_{\D(L)}\arrow[r,"\eta"]\arrow[d,equal]
   &G^RG\arrow[r]\arrow[d,"\sim"] &{}\\
 \Cotw_F\arrow[r]
   &\id_{\D(L)}\arrow[r,"\eta"']
   &F^RF\arrow[r] &{}
\end{tikzcd}
\]
\item There is an isomorphism of the defining twist triangles,
viewed as triangles of functors from $\D(Q)$ to $\D(A)$:
\[
\begin{tikzcd}[column sep=large,row sep=large]
 i_*GG^R\arrow[r,"i_*\varepsilon"]\arrow[d,"\sim"']
   &i_*\arrow[r]\arrow[d,equal]
   &i_*\Tw_G\arrow[r]\arrow[d,"\sim"] &{}\\
 FF^Ri_*\arrow[r,"\varepsilon i_*"']
   &i_*\arrow[r]
   &\Tw_Fi_*\arrow[r] &{}
\end{tikzcd}
\]
\end{enumerate}
\end{proposition}

\begin{proof}
For \textup{(1)}, the change-of-base map factors as
\[
 L\Lotimes_A L
 \simeq L\Lotimes_Q(Q\Lotimes_AQ)\Lotimes_Q L
 \xrightarrow{\sim}L\Lotimes_Q L,
\]
where the last arrow is induced by multiplication
$Q\Lotimes_AQ\to Q$.
Associativity of multiplication gives the triangle diagram in
\cref{prop:homological-epimorphism-comparison}(1); taking cones and
using \cref{prop:ring-morphism-formulas} identifies both
cotwists with $\RHom_L(U,-)$.

For the specified comparison of cotwist triangles, the unit
$\eta\colon \id_{\D(Q)}\to i^!i_*$ gives the isomorphism
\[
 G^R\eta G\colon G^RG\xrightarrow{\sim}G^Ri^!i_*G=F^RF.
\]
The composite-unit formula
\eqref{eq:composite-restriction-unit-counit} says that
\[
 \eta_F=(G^R\eta G)\circ\eta_G.
\]
Thus the right square of the cotwist diagram commutes.
Taking fibres gives its left vertical isomorphism, which is
precisely the comparison in \eqref{eq:composite-twist-cotwist}.

For \textup{(2)}, write $\eta_i,\varepsilon_i$ for the unit
and counit of $i_*\dashv i^!$ in this calculation.
By \eqref{eq:hepi-adjunction-identities}, the map
\[
 i_*GG^R\eta_i\colon i_*GG^R\xrightarrow{\sim}
 i_*GG^Ri^!i_*=FF^Ri_*
\]
is an isomorphism.  Naturality of $\varepsilon_G$ and the
triangle identity for $i_*\dashv i^!$ give, respectively,
\[
\begin{aligned}
 &(\varepsilon_G i^!i_*)\circ(GG^R\eta_i)
       =\eta_i\circ\varepsilon_G,\\
 &(\varepsilon_i i_*)\circ(i_*\eta_i)=\id_{i_*}.
\end{aligned}
\]
Using the composite-counit formula
\eqref{eq:composite-restriction-unit-counit}, we obtain
\[
\begin{aligned}
 (\varepsilon_F i_*)\circ(i_*GG^R\eta_i)
 &= (\varepsilon_i i_*)\circ
       i_*\bigl((\varepsilon_G i^!i_*)\circ(GG^R\eta_i)\bigr)\\
 &= (\varepsilon_i i_*)\circ(i_*\eta_i)\circ(i_*\varepsilon_G)\\
 &= i_*\varepsilon_G.
\end{aligned}
\]
This proves commutativity of the left square in the twist
diagram.  Its first two vertical maps are isomorphisms, so
taking cones gives the third vertical isomorphism and the
commuting square containing the maps from $i_*$.
\end{proof}

We now use these comparisons to determine when sphericality lifts
across the homological epimorphism.  For $X\in\D(A)$,
\cref{prop:ring-morphism-formulas}(1) applied to $q$ gives the
natural localisation triangles
\begin{equation}\label{eq:hepi-localization-triangles}
\begin{aligned}
 &X\Lotimes_AI\longrightarrow X\xrightarrow{\eta}i_*i^*X
       \longrightarrow,\\
 &i_*i^!X\xrightarrow{\varepsilon}X
       \longrightarrow\RHom_A(I,X)\longrightarrow.
\end{aligned}
\end{equation}
Here $\eta$ is the unit of $i^*\dashv i_*$ and
$\varepsilon$ is the counit of $i_*\dashv i^!$.

The next criterion lifts sphericality across a homological
epimorphism by testing the complementary localisation component.
It is a module-theoretic form of the spherical-codomain description
in \cite[Theorem~4.4.3]{HocheneggerMeachan}; we give a direct
proof using \cref{cor:adjoint-comparison-criterion}.

\begin{proposition}
\label{prop:homological-epimorphism-lifting}
For the factorisation $A\xrightarrow{q}Q\xrightarrow{v}L$
above, with $I=\fib(q)$, the following are equivalent:
\begin{enumerate}[label=\textup{(\arabic*)}]
\item $F$ is spherical.
\item $G$ is spherical and $F^R$ vanishes on $\ker i^*$.
\item $G$ is spherical, $L_A\in\per(A)$, and
$\RHom_A(L,I)\simeq0$.
\end{enumerate}
\end{proposition}

\begin{proof}
Tensoring $I\to A\to Q\to$ on the right by $Q$ gives
\[
 I\Lotimes_AQ\longrightarrow Q
       \xrightarrow{\sim}Q\Lotimes_AQ\longrightarrow,
\]
where the middle map is inverse to multiplication.  Thus
$I\Lotimes_AQ=0$, and the first triangle of
\eqref{eq:hepi-localization-triangles} gives
\[
 \ker i^*=\Loc(I).
\]
Indeed, $I\in\ker i^*$, and $i^*$ preserves triangles and
coproducts.  Conversely, $-\Lotimes_AI$ preserves triangles
and coproducts and sends the generator $A$ to $I$, so all its
values lie in $\Loc(I)$; if $i^*X=0$, the first triangle of
\eqref{eq:hepi-localization-triangles} identifies $X$ with
$X\Lotimes_AI$.

Suppose \textup{(1)} holds.  The common cotwist $C$ of
\cref{prop:homological-epimorphism-comparison}(1) is an
autoequivalence.  Precomposing the spherical comparison with
$i_*$ and using \eqref{eq:composite-restriction-adjoints} gives
\[
 G^R\simeq F^Ri_*
    \xrightarrow[\alpha_Fi_*]{\sim}CF^Li_*[1]
    \simeq CG^L[1].
\]
Thus $G$ is spherical by \cref{cor:adjoint-comparison-criterion},
which only requires a natural isomorphism of these adjoints.
Moreover, \cref{thm:spherical-restriction-criterion} gives
$L_A\in\per(A)$.
Since $i^*I=0$, the same adjoint identities give
\[
 F^R(I)\xrightarrow[\alpha_F(I)]{\sim}CF^L(I)[1]
       \simeq CG^Li^*(I)[1]\simeq0.
\]
This proves \textup{(3)}.

Under \textup{(3)}, perfectness of $L_A$ makes
$F^R=\RHom_A(L,-)$ preserve coproducts.  Its kernel is therefore
a localising subcategory containing $I$, so it contains
$\Loc(I)=\ker i^*$.  This proves \textup{(2)}.

Finally, assume \textup{(2)}.  Sphericality of $G$ makes $C$
an autoequivalence and supplies the isomorphism $\alpha_G$.
To apply \cref{cor:adjoint-comparison-criterion}, it suffices
to construct the first isomorphism in
\[
 \widetilde\alpha_F\colon
 F^R\xrightarrow{\sim}G^Ri^*
   \xrightarrow[\alpha_Gi^*]{\sim}CG^Li^*[1]
   \simeq CF^L[1].
\]
For every $X\in\D(A)$, associativity gives
\[
 i^*(X\Lotimes_AI)
   \simeq X\Lotimes_A(I\Lotimes_AQ)\simeq0.
\]
Applying $F^R$ to the first triangle of
\eqref{eq:hepi-localization-triangles} gives
\[
 F^R(X\Lotimes_AI)\longrightarrow F^R(X)
   \xrightarrow{F^R(\eta_X)}F^Ri_*i^*(X)\longrightarrow.
\]
The first term vanishes by \textup{(2)}, so
\eqref{eq:composite-restriction-adjoints} gives the natural
isomorphism
\[
 F^R\xrightarrow[F^R\eta]{\sim}F^Ri_*i^*\simeq G^Ri^*.
\]
The resulting $\widetilde\alpha_F$ proves \textup{(1)}.
\end{proof}

\section{Spherical sources in quotient recollements}
\label{sec:quotient-recollements}

We specialise the lifting criterion of
\cref{prop:homological-epimorphism-lifting} to a derived idempotent
quotient.  \Cref{thm:quotient-twist-components} describes the twists
on its recollement and identifies the component that controls
sphericality.  The resulting test on $eA$ is
\cref{thm:quotient-spherical-criterion}.
Using compact generators, \cref{prop:geometric-recollement} transports
these results to a geometric recollement.

\subsection{Derived idempotent recollement}
\label{subsec:derived-quotients}

\begin{setup}\label{setup:derived-quotient}
For this and the following subsection, let $A$ be a dg
$k$-algebra, fix an idempotent $e\in Z^0(A)$, and put
\[
 B=eAe,\qquad q\colon A\longrightarrow Q=A/^{\mathbf L}AeA.
\]
\end{setup}

The derived quotient is homotopy initial among dg algebras under
$A$ in which $e$ is null-homotopic
\cite[Section~9]{BraunChuangLazarev}.
We regard $Q$ as a dg algebra under $A$, retaining the quotient
map in all comparisons as in \cref{def:source-comparisons}.
No nonpositivity assumption on $A$ is needed for the recollement.

We record the recollement determined by $q$, including its
adjunction maps.  For the ordinary-algebra description, see
\cite[Proposition~2.10]{KalckYangI},
\cite[Proposition~6.1 and Lemma~6.2]{KalckYangII}, and
\cite[Theorem~3.3.1]{BoothSingularity}.

\Needspace{12\baselineskip}
\begin{corollary}
\label{prop:RSC-recollement}
The derived quotient $q\colon A\to Q$ is a homological epimorphism.
Its fibre is identified by the bimodule triangle
\begin{equation}\label{eq:localization-triangle}
 I\coloneqq \fib(q)\simeq Ae\Lotimes_BeA\xrightarrow{\mu}A
       \xrightarrow{q}Q\longrightarrow
       \quad\text{in }\D(A^\e),
\end{equation}
where $\mu$ is multiplication.  The following hold.
\begin{enumerate}[label=\textup{(\arabic*)}]
\item There is a recollement
\[
\begin{tikzcd}[column sep=huge]
 \D(Q)\arrow[r,"i_*" description]
 &\D(A)\arrow[l,shift right=2ex,"i^*"']
          \arrow[l,shift left=2ex,"i^!"]
          \arrow[r,"j^*" description]
 &\D(B)\arrow[l,shift right=2ex,"j_!"']
          \arrow[l,shift left=2ex,"j_*"]
\end{tikzcd}
\]
with adjoint chains
\[
\begin{aligned}
 i^*=-\Lotimes_AQ
   &\dashv i_*=\Res_q
    \dashv i^!=\RHom_A(Q,-),\\
 j_!=-\Lotimes_BeA
   &\dashv j^*=-\Lotimes_AAe
    \dashv j_*=\RHom_B(Ae,-).
\end{aligned}
\]
For $X\in\D(A)$, these formulas give
\[
 j^*X\simeq X\Lotimes_AAe\simeq Xe\simeq\RHom_A(eA,X).
\]
\item The recollement triangles admit natural identifications
\[
\begin{tikzcd}[column sep=large,row sep=large]
 j_!j^*X\arrow[r,"\varepsilon"]\arrow[d,"\sim"']
  &X\arrow[r,"\eta"]\arrow[d,equal]
  &i_*i^*X\arrow[r]\arrow[d,"\sim"]&{}\\
 X\Lotimes_AI\arrow[r]
  &X\arrow[r]
  &X\Lotimes_AQ\arrow[r]&{}
\end{tikzcd}
\]
and
\[
\begin{tikzcd}[column sep=large,row sep=large]
 i_*i^!X\arrow[r,"\varepsilon"]\arrow[d,"\sim"']
  &X\arrow[r,"\eta"]\arrow[d,equal]
  &j_*j^*X\arrow[r]\arrow[d,"\sim"]&{}\\
 \RHom_A(Q,X)\arrow[r]
  &X\arrow[r]
  &\RHom_A(I,X)\arrow[r]&{}.
\end{tikzcd}
\]
The first upper row uses the counit of $j_!\dashv j^*$ and
the unit of $i^*\dashv i_*$; the second uses the counit of
$i_*\dashv i^!$ and the unit of $j^*\dashv j_*$.
The lower rows are obtained from \eqref{eq:localization-triangle}
by applying $X\Lotimes_A-$ and $\RHom_A(-,X)$, respectively.
\item The essential images satisfy
\[
\begin{aligned}
 j_!\D(B)&=\ker i^*=\Loc(eA)
        =\{X\in\D(A)\mid X\Lotimes_AQ\simeq0\},\\
 i_*\D(Q)&=\ker j^*=\Loc(eA)^\perp
        =\{X\in\D(A)\mid Xe\simeq0\}.
\end{aligned}
\]
The two recollement triangles give the semiorthogonal decompositions
\[
 \D(A)=\langle i_*\D(Q),j_!\D(B)\rangle
       =\langle j_*\D(B),i_*\D(Q)\rangle.
\]
\end{enumerate}
\end{corollary}

\begin{proof}
The module localisation and recollement are
\cite[Proposition~9.4 and Remark~9.5]{BraunChuangLazarev}.
Thus $i_*=\Res_q$ is fully faithful; equivalently, $q$
is a homological epimorphism.  The bimodule cellularisation
triangle of \cite[Proposition~3.2.2]{BoothSingularity} identifies the
fibre of $q$ with $Ae\Lotimes_BeA$ and its multiplication map
to $A$, giving \eqref{eq:localization-triangle}.
The adjoint chains in \textup{(1)} follow from tensor--Hom
adjunction.  Since $eA$ is a direct summand of $A$,
$\RHom_A(eA,X)\simeq Xe\simeq X\Lotimes_AAe$.

For \textup{(2)}, specialise
\eqref{eq:hepi-localization-triangles} using
$I\simeq Ae\Lotimes_BeA$.  The complementary terms become
\[
\begin{aligned}
 X\Lotimes_AI
 &\simeq(X\Lotimes_AAe)\Lotimes_BeA\\
 &\simeq Xe\Lotimes_BeA=j_!j^*X,\\[3pt]
 \RHom_A(I,X)
 &\simeq\RHom_B(Ae,\RHom_A(eA,X))\\
 &\simeq\RHom_B(Ae,Xe)=j_*j^*X.
\end{aligned}
\]
The maps $X\to i_*i^*X$ and $i_*i^!X\to X$ are the unit
and counit specified in \eqref{eq:hepi-localization-triangles}.
Under the first identification, $X\Lotimes_A\mu$ is the
evaluation counit of $j_!\dashv j^*$.
Under the second, $\RHom_A(\mu,X)$ corresponds to $\id_{Xe}$
under $j^*\dashv j_*$, and is therefore its unit.
This gives both diagrams, including their adjunction maps.

For \textup{(3)}, the first recollement triangle gives
\[
\begin{aligned}
 i^*X=0
 &\quad\Longleftrightarrow\quad
 \varepsilon_X\colon j_!j^*X\xrightarrow{\sim}X,\\
 j^*X=0
 &\quad\Longleftrightarrow\quad
 \eta_X\colon X\xrightarrow{\sim}i_*i^*X.
\end{aligned}
\]
Here the reverse implications use $i^*j_!=0$ and $j^*i_*=0$.
Thus $\ker i^*=j_!\D(B)$ and $\ker j^*=i_*\D(Q)$.
The kernel of $i^*$ is localising and contains $eA=j_!B$,
so it contains $\Loc(eA)$.  Conversely, $\D(B)=\Loc(B)$ and
$j_!$ preserves triangles and coproducts, hence
$j_!\D(B)\subseteq\Loc(eA)$.
The identification $j^*\simeq\RHom_A(eA,-)$ gives
$\ker j^*=(eA)^\perp=\Loc(eA)^\perp$:
right orthogonality to $eA$ extends to shifts, triangles and
coproducts in its first argument.
Finally, for $Y\in\D(B)$ and $Z\in\D(Q)$, adjunction gives
\[
\begin{aligned}
 \Hom_{\D(A)}(j_!Y,i_*Z)
   &\simeq\Hom_{\D(B)}(Y,j^*i_*Z)=0,\\
 \Hom_{\D(A)}(i_*Z,j_*Y)
   &\simeq\Hom_{\D(B)}(j^*i_*Z,Y)=0.
\end{aligned}
\]
These vanishings and the two triangles in \textup{(2)} give
both semiorthogonal decompositions.
\end{proof}

\subsection{Twists and sphericality on the quotient recollement}
\label{subsec:quotient-recollement-twists}

Retain the recollement of \cref{prop:RSC-recollement}.
For a dg algebra map $v\colon Q\to L$, put
\[
 G\coloneqq\Res_v\colon\D(L)\to\D(Q),\qquad
 F\coloneqq i_*G\colon\D(L)\to\D(A).
\]
Full faithfulness of $i_*$ gives $\Cotw_{i_*}=0$, so
\eqref{eq:composite-twist-cotwist} identifies
$\Cotw_F\simeq\Cotw_G$.
The recollement triangles in \cref{prop:RSC-recollement}(2)
are the defining dual twist and twist triangles of $i_*$, giving
\[
 \Tw_{i_*}^\vee\simeq j_!j^*,\qquad
 \Tw_{i_*}\simeq j_*j^*.
\]
Substituting the second identification into
\eqref{eq:composite-twist-cotwist} gives
\begin{equation}\label{eq:quotient-recollement-twist-triangle}
 i_*\Tw_Gi^!\longrightarrow\Tw_F
     \longrightarrow j_*j^*\longrightarrow.
\end{equation}
The following theorem describes the resulting action on the
recollement.  If $G$ is spherical, the obstruction to sphericality
of $F$ lies on $j_!\D(B)$; compare the spherical-codomain
description in \cite[Theorem~4.4.3]{HocheneggerMeachan}.

\Needspace{22\baselineskip}
\begin{theorem}[Twists on the quotient recollement]
\label{thm:quotient-twist-components}
Write $C\coloneqq\Cotw_F\simeq\Cotw_G$ for the common cotwist of
\textnormal{\cref{prop:homological-epimorphism-comparison}(1)}, and let
$t\colon \id_{\D(A)}\to\Tw_F$ be the map in the defining twist triangle.
\begin{enumerate}[label=\textup{(\arabic*)}]
\item The following diagram commutes up to natural isomorphism:
\[
\begin{tikzcd}[column sep=5em,row sep=4em]
 \D(L)\arrow[d,"G"',end anchor=north]
   \arrow[dr,"F",out=0,in=90,end anchor=north]
   \arrow[source loop,"{C[2]}"]&&\\
 \D(Q)\arrow[r,shift left=1.2ex,"i_*"]
   \arrow[twist loop below,"\Tw_G"']
 &\D(A)\arrow[l,shift left=1.2ex,"i^!"]
   \arrow[r,shift left=1.2ex,"j^*"]
   \arrow[twist loop below,"\Tw_F"']
 &\D(B)\arrow[l,shift left=1.2ex,"j_*"]
   \arrow[twist loop below,"\id"']
\end{tikzcd}
\]
In particular, there are natural isomorphisms
\[
\begin{aligned}
 \Tw_Fi_*&\simeq i_*\Tw_G,&
 i^!\Tw_F&\simeq\Tw_Gi^!,\\
 j^*t\colon j^*&\xrightarrow{\sim}j^*\Tw_F,&
 t j_*\colon j_*&\xrightarrow{\sim}\Tw_Fj_*.
\end{aligned}
\]
\item If $G$ is spherical, then
\[
 F\text{ is spherical}
 \quad\Longleftrightarrow\quad F^Rj_!=0
 \quad\Longleftrightarrow\quad F^Lj_*=0.
\]
\Needspace{9\baselineskip}
\item The twists satisfy
\[
 \Tw_F\text{ is an autoequivalence}
 \quad\Longleftrightarrow\quad
 \left\{
 \begin{gathered}
  \Tw_G\text{ is an autoequivalence},\\
  \Tw_F(j_!\D(B))\subseteq j_!\D(B).
 \end{gathered}
 \right.
\]
\item If $F$ is spherical, the comparisons in \textup{(1)} extend to
\[
 i^*\Tw_F\simeq\Tw_Gi^*,\qquad
 t j_!\colon j_!\xrightarrow{\sim}\Tw_Fj_!.
\]
Thus the triple
$(\Tw_G,\Tw_F,\id_{\D(B)})$ consists of autoequivalences
intertwining all six recollement functors up to natural isomorphism.
\end{enumerate}
\end{theorem}

\begin{proof}
For \textup{(1)}, \eqref{eq:composite-restriction-adjoints}
and \eqref{eq:hepi-adjunction-identities} give
$i^*F\simeq G\simeq i^!F$; the recollement also gives $j^*F=0$.
The comparison on $i_*$, including its defining triangles,
is \cref{prop:homological-epimorphism-comparison}(2).
Applying $i^!$ to \eqref{eq:quotient-recollement-twist-triangle}
and using $i^!i_*\simeq\id$ and $i^!j_*=0$ gives
\[
 \Tw_Gi^!\xrightarrow{\sim}i^!\Tw_F\longrightarrow0
       \longrightarrow.
\]
Since $F^Rj_*=G^Ri^!j_*=0$ and $j^*F=0$, the defining twist
triangle gives
\[
\begin{aligned}
 &0\longrightarrow j_*\xrightarrow{t j_*}\Tw_Fj_*
      \longrightarrow,\\
 &0\longrightarrow j^*\xrightarrow{j^*t}j^*\Tw_F
      \longrightarrow.
\end{aligned}
\]
These supply the remaining two isomorphisms.
The upper arrows in the diagram follow from
\eqref{eq:twist-cotwist-image}; their compatibility with
$F=i_*G$ follows from the common cotwist and the comparisons
of defining triangles in
\cref{prop:homological-epimorphism-comparison}.

For \textup{(2)}, \cref{prop:homological-epimorphism-lifting}
and $\ker i^*=j_!\D(B)$ give
\[
 F\text{ is spherical}
 \quad\Longleftrightarrow\quad
 G\text{ is spherical and }F^Rj_!=0.
\]
To compare the two vanishing conditions, precompose the first
recollement triangle of \cref{prop:RSC-recollement}(2) with $j_*$.
Since $j^*j_*\simeq\id$, this gives
\[
 j_!\longrightarrow j_*\longrightarrow i_*i^*j_*\longrightarrow.
\]
Applying $i^!$ and using $i^!j_*=0$ and $i^!i_*\simeq\id$
gives
\[
 i^!j_!\longrightarrow0\longrightarrow i^*j_*\longrightarrow,
 \qquad i^*j_*\simeq i^!j_![1].
\]
If $G$ is spherical, its canonical comparison and
\eqref{eq:composite-restriction-adjoints} therefore give
\[
\begin{aligned}
 F^Rj_!&\simeq G^Ri^!j_!
   \xrightarrow[\alpha_Gi^!j_!]{\sim}CG^Li^!j_![1]\\
 &\simeq CG^Li^*j_*\simeq CF^Lj_*.
\end{aligned}
\]
The common cotwist $C$ is an autoequivalence, so
$F^Rj_!=0$ if and only if $F^Lj_*=0$.

For \textup{(3)}, apply $i^*$ to the defining twist triangle
after composition with $j_!$.  Since
$i^*j_!=0$ and $i^*F\simeq G$, this gives
\[
 GF^Rj_!\longrightarrow0\longrightarrow i^*\Tw_Fj_!
       \longrightarrow GF^Rj_![1].
\]
As $G$ is conservative and $\ker i^*=j_!\D(B)$, it follows that
\[
 \Tw_F(j_!\D(B))\subseteq j_!\D(B)
 \quad\Longleftrightarrow\quad F^Rj_!=0.
\]
Using \cref{thm:spherical-restriction-criterion} for $F$ and $G$,
the equivalences just proved give
\[
\begin{aligned}
 \Tw_F\text{ is an autoequivalence}
 &\quad\Longleftrightarrow\quad F\text{ is spherical}\\
 &\quad\Longleftrightarrow\quad
    G\text{ is spherical and }F^Rj_!=0\\
 &\quad\Longleftrightarrow\quad
 \left\{\begin{gathered}
   \Tw_G\text{ is an autoequivalence},\\
   \Tw_F(j_!\D(B))\subseteq j_!\D(B).
 \end{gathered}\right.
\end{aligned}
\]
This is the asserted twist criterion.

For \textup{(4)}, sphericality of $F$ implies sphericality of $G$
by \cref{prop:homological-epimorphism-lifting}.  Taking left
adjoints of the comparison
$\Tw_Fi_*\simeq i_*\Tw_G$ in \textup{(1)} gives
\[
 i^*\Tw_F^{-1}\simeq\Tw_G^{-1}i^*.
\]
Composing on the left with $\Tw_G$ and on the right with $\Tw_F$
yields $\Tw_Gi^*\simeq i^*\Tw_F$.
Moreover, \textup{(2)} gives $F^Rj_!=0$, so the defining twist
triangle gives
\[
 0\longrightarrow j_!\xrightarrow{t j_!}\Tw_Fj_!\longrightarrow.
\]
Thus $t j_!$ is an isomorphism.  Together with \textup{(1)}, these
are the comparisons for all six recollement functors.
\end{proof}

Without sphericality, part \textup{(1)} compares the twist with
$i_*,i^!,j^*,j_*$.  Taking left adjoints gives the complementary
dual twist comparisons
\[
\begin{aligned}
 \Tw_F^\vee i_*&\simeq i_*\Tw_G^\vee,&
 i^*\Tw_F^\vee&\simeq\Tw_G^\vee i^*,\\
 j^*\Tw_F^\vee&\simeq j^*,&
 \Tw_F^\vee j_!&\simeq j_!.
\end{aligned}
\]
Part \textup{(4)} adds $i^*$ and $j_!$ to the twist comparisons
when $F$ is spherical.

For the derived idempotent quotient, the vanishing condition in
\cref{prop:homological-epimorphism-lifting} can be tested on
$eA$: the recollement gives $\ker i^*=\Loc(eA)$, and
perfectness of $L_A$ makes $F^R$ preserve coproducts.
Combining this observation with the fibre criterion gives the
following statement.  Recall that $I_L=\fib(vq)$ and
$J_L=\fib(v)$.

\Needspace{9\baselineskip}
\begin{corollary}
\label{thm:quotient-spherical-criterion}
The restriction $G$ satisfies
\[
 G\text{ is spherical}
 \quad\Longleftrightarrow\quad
 J_L\text{ is invertible in }\D(Q^{\e}).
\]
For the factorisation $A\to Q\to L$, the following are equivalent:
\begin{enumerate}[label=\textup{(\arabic*)}]
\item $F\colon \D(L)\to\D(A)$ is spherical.
\item $I_L$ is invertible in $\D(A^{\e})$.
\item $G$ is spherical,
$L_A\in\per(A)$, and \mbox{$\RHom_A(L,eA)\simeq0$}.
\end{enumerate}
\end{corollary}

\begin{proof}
The restriction criterion
\cref{thm:spherical-restriction-criterion} gives
\textup{(1)$\Longleftrightarrow$(2)}, the displayed criterion
for $G$, and the necessity of $L_A\in\per(A)$ in \textup{(1)}.
If $L_A$ is perfect, then $F^R=\RHom_A(L,-)$ preserves
coproducts, so its kernel is localising.  Since
$\ker i^*=\Loc(eA)$ by \cref{prop:RSC-recollement}(3),
\[
 \RHom_A(L,eA)\simeq0
 \quad\Longleftrightarrow\quad F^R|_{\Loc(eA)}=0
 \quad\Longleftrightarrow\quad F^R|_{\ker i^*}=0.
\]
Now \cref{prop:homological-epimorphism-lifting}(1),(2)
gives \textup{(1)$\Longleftrightarrow$(3)}.
\end{proof}

The next lemma gives a sufficient condition for
$\RHom_A(L,eA)$ to vanish for every source through $Q$, as required
in \cref{thm:quotient-spherical-criterion}(3).
It compares the two recollement images
\[
 j_!B\simeq eA,\qquad j_*B\simeq\RHom_B(Ae,B)
       \quad\text{in }\D(B^{\op}\otimes_k A).
\]
In the geometric setting below, this bimodule isomorphism is
equivalent to $f^!\mathcal O_{\scrY}\simeq\mathcal O_{\scrX}$; see
\cref{rem:crepant-corner-duality}.

\begin{lemma}
\label{lem:corner-duality}
Suppose that there is an isomorphism
\[
 eA\simeq\RHom_B(Ae,B)
       \quad\text{in }\D(B^{\op}\otimes_k A).
\]
For every dg algebra map $Q\to L$, one has
$\RHom_A(L,eA)\simeq0$.  Consequently, the associated
restrictions satisfy
\[
 F\text{ is spherical}
 \quad\Longleftrightarrow\quad
 G\text{ is spherical and }L_A\in\per(A).
\]
\end{lemma}

\begin{proof}
Since $L_A=i_*G(L)$ belongs to $\ker j^*$, one has
$L\Lotimes_AAe\simeq Le\simeq0$.  Tensor--Hom adjunction gives
\[
\begin{aligned}
 \RHom_A(L,eA)
 &\simeq\RHom_A(L,\RHom_B(Ae,B))\\
 &\simeq\RHom_B(L\Lotimes_AAe,B)\simeq0.
\end{aligned}
\]
The criterion follows from \cref{thm:quotient-spherical-criterion}.
\end{proof}

The hypersurface examples distinguish sphericality over $Q$
from sphericality over $A$.  Under the maximal Cohen--Macaulay
hypotheses of \cref{prop:threefold-finite-sources}(1), periodicity
gives spherical restrictions
$G_{2r}\colon\D(L_{2r})\to\D(Q)$, while Gorenstein duality
supplies the bimodule isomorphism required in
\cref{lem:corner-duality}.
If $A$ is moreover an NCCR, its finite global dimension and the
bounded, finitely generated $A$-cohomology of $L_{2r}$ imply
$(L_{2r})_A\in\per(A)$.
These facts are verified in \cref{subsec:examples-common};
\cref{prop:threefold-finite-sources}(2) therefore gives spherical
restrictions $F_{2r}\colon\D(L_{2r})\to\D(A)$.

\subsection{Geometric realisation of the quotient recollement}
\label{subsec:geometric-realization}

We now realise the quotient recollement geometrically and transport its
sphericality criterion.  The key comparison identifies derived
pushforward $\Rf_*$ with $j^*=-\Lotimes_A Ae$.
For threefold contractions,
this comparison comes from Van den Bergh's tilting bundles
\cite{VanDenBerghFlops}; see also
\cite[Section~3]{DonovanWemyssEnhancements}
and, for partial contractions,
\cite[Proposition~2.14]{IyamaWemyssHMMP}.
Here we obtain it from compact generators and derived adjunction.

\begin{setup}\label{setup:geometric-recollement}
Throughout this subsection, let $f\colon\scrX\to\scrY$ be a
quasi-compact separated morphism
between quasi-compact separated $k$-schemes.  Write
$\D(\scrX)=\D_{\mathrm{qc}}(\scrX)$ and similarly for $\scrY$.
Let
\[
 \eta\colon \id_{\D(\scrY)}\longrightarrow\Rf_*\Lf^*
\]
be the unit of $\Lf^*\dashv\Rf_*$.
Since $\Lf^*\mathcal O_{\scrY}\simeq\mathcal O_{\scrX}$,
its component at the structure sheaf is a map
\[
 \eta\colon \mathcal O_{\scrY}\longrightarrow
       \Rf_*\mathcal O_{\scrX},
\]
which we assume to be an isomorphism.  Choose perfect compact
generators $\mathcal T_{\scrX}$ and $\mathcal T_{\scrY}$ with
\[
 \mathcal T_{\scrX}
   \simeq\mathcal T_0\oplus\Lf^*\mathcal T_{\scrY}.
\]
\end{setup}

One may choose $\mathcal T_0\in\D(\scrX)$ and
$\mathcal T_{\scrY}\in\D(\scrY)$ to be perfect compact generators by
\cite[Theorem~3.1.1]{BondalVanDenBergh}, and set
$\mathcal T_{\scrX}=\mathcal T_0\oplus\Lf^*\mathcal T_{\scrY}$.
The pullback summand is perfect, while $\mathcal T_0$ ensures
that $\mathcal T_{\scrX}$ generates $\D(\scrX)$.  In the partial-contraction
setting, the geometrically constructed tilting bundles admit such
a decomposition; see
\cite[Proposition~2.14]{IyamaWemyssHMMP}.

We omit the object subscript on components of the unit when the
source is clear.  For any $N\in\D(\scrY)$, the composite
\begin{align*}
 N&\xrightarrow{\sim}
 N\Lotimes_{\mathcal O_{\scrY}}\Rf_*\mathcal O_{\scrX}
       \tag{by $1\otimes\eta$}\\
 &\xrightarrow{\sim}\Rf_*\bigl(
       \Lf^*N\Lotimes_{\mathcal O_{\scrX}}\mathcal O_{\scrX}
       \bigr)
       \tag{by the projection formula}\\
 &\simeq\Rf_*\Lf^*N
\end{align*}
is the unit at $N$; the projection formula is
\cite[Proposition~2.15]{BalmerDellAmbrogioSanders}.
Thus the unit is an isomorphism on all of $\D(\scrY)$, and
$\Lf^*$ is fully faithful.

For $\scrZ=\scrX,\scrY$, we use global derived Hom and endomorphisms:
\[
\begin{aligned}
 \RHom_{\scrZ}(E,F)&=\mathbf R\Gamma\bigl(\scrZ,\RHomSheaf_{\scrZ}(E,F)\bigr),\\
 \REnd_{\scrZ}(E)&=\RHom_{\scrZ}(E,E).
\end{aligned}
\]
Choose compatible dg models for the pullback and the displayed
decomposition, and put
\[
 A=\REnd_{\scrX}(\mathcal T_{\scrX}),\qquad
 B=eAe,\qquad Q=A/^{\mathbf L}AeA,
\]
where $e\in A$ is the projector onto
$\Lf^*\mathcal T_{\scrY}$.
The corner $B$ is the dg endomorphism algebra of the chosen
pullback summand.  The dg lift of $\Lf^*$ induces a morphism
of dg endomorphism algebras; full faithfulness on all shifts makes
this morphism a quasi-isomorphism:
\[
 \Lf^*\colon
 \REnd_{\scrY}(\mathcal T_{\scrY})\xrightarrow{\sim}
 \REnd_{\scrX}(\Lf^*\mathcal T_{\scrY})
 \simeq B.
\]
All $B$-actions below are transported along the derived equivalence
induced by this quasi-isomorphism; we suppress the scalar-change
functors from the notation.  With this convention, the compact
generators give Morita equivalences of the chosen dg enhancements,
\[
\begin{aligned}
 \Phi_{\scrX}
   &=\RHom_{\scrX}(\mathcal T_{\scrX},-)\colon
       \D(\scrX)\xrightarrow{\sim}\D(A),\\
 \Phi_{\scrY}
   &=\RHom_{\scrY}(\mathcal T_{\scrY},-)\colon
       \D(\scrY)\xrightarrow{\sim}\D(B);
\end{aligned}
\]
see \cite[Corollary~3.1.8]{BondalVanDenBergh},
\cite[Theorem~3.8]{KellerDGCategories}, and compare
\cite[Example~4.2]{AnnoLogvinenko}.

For $M\in\D(\scrX)$, the right $A$-action on
$\RHom_{\scrX}(\mathcal T_{\scrX},M)$ comes from the dg
endomorphisms of $\mathcal T_{\scrX}$.  The projector $e$ selects
the direct summand
$\RHom_{\scrX}(\Lf^*\mathcal T_{\scrY},M)$.
Thus, recalling that $j^*=-\Lotimes_A Ae$, we obtain functorially
\begin{align*}
 j^*\Phi_{\scrX}(M)
 &\simeq\RHom_{\scrX}(\mathcal T_{\scrX},M)e\\
 &\simeq\RHom_{\scrX}(\Lf^*\mathcal T_{\scrY},M)\\
 &\simeq\RHom_{\scrY}(\mathcal T_{\scrY},\Rf_*M)
       \tag{by derived adjunction}\\
 &=\Phi_{\scrY}(\Rf_*M).
\end{align*}
These are isomorphisms in $\D(B)$, so
$j^*\Phi_{\scrX}\simeq\Phi_{\scrY}\Rf_*$,
giving the commutative square
\[
\begin{tikzcd}[column sep=huge,row sep=large]
 \D(\scrX)\arrow[r,"\Phi_{\scrX}","\sim"']
       \arrow[d,"\Rf_*"']
   &\D(A)\arrow[d,"j^*"]\\
 \D(\scrY)\arrow[r,"\Phi_{\scrY}","\sim"']
   &\D(B).
\end{tikzcd}
\]
Transporting $j_!\dashv j^*\dashv j_*$ along these equivalences
gives the adjoint chain
\[
 \Phi_{\scrX}^{-1}j_!\Phi_{\scrY}
   \dashv\Rf_*\dashv
 \Phi_{\scrX}^{-1}j_*\Phi_{\scrY}.
\]
By uniqueness of left adjoints, the leftmost functor is
$\Lf^*$; denote the rightmost functor by $f^!$.
In particular,
\[
 \Phi_{\scrX}\Lf^*\simeq j_!\Phi_{\scrY},\qquad
 \Phi_{\scrX}f^!\simeq j_*\Phi_{\scrY}.
\]

Put $\mathcal N=\ker\Rf_*$, and let
$\iota\colon \mathcal N\hookrightarrow\D(\scrX)$ be the inclusion.
Since $\Phi_{\scrY}$ is an equivalence, the square and
\cref{prop:RSC-recollement}(3) give
\[
\begin{aligned}
 M\in\mathcal N
 &\Longleftrightarrow\Rf_*M\simeq0\\
 &\Longleftrightarrow j^*\Phi_{\scrX}(M)\simeq0\\
 &\Longleftrightarrow\Phi_{\scrX}(M)\in i_*\D(Q).
\end{aligned}
\]
Thus $\Phi_{\scrX}$ restricts to an equivalence
$\mathcal N\simeq i_*\D(Q)$.  Since $i^*i_*\simeq\id$, the
restriction of $i^*$ to this essential image is a quasi-inverse to
$i_*$, giving the equivalence
\[
 \Phi_{\mathcal N}
   \coloneqq i^*\Phi_{\scrX}|_{\mathcal N}\colon
       \mathcal N\xrightarrow{\sim}\D(Q),
 \qquad
 \Phi_{\scrX}\iota\simeq i_*\Phi_{\mathcal N}.
\]
Transporting the remaining adjoints gives
\[
 \iota^L\dashv\iota\dashv\iota^R,
 \qquad
 \Lf^*\dashv\Rf_*\dashv f^!.
\]
The two triangles of \cref{prop:RSC-recollement}(2) become
the geometric recollement triangles
\[
\begin{aligned}
 &\Lf^*\Rf_*M
       \xrightarrow{\varepsilon}M
       \xrightarrow{\eta}\iota\iota^L M\longrightarrow,\\
 &\iota\iota^R M
       \xrightarrow{\varepsilon}M
       \xrightarrow{\eta}f^!\Rf_*M\longrightarrow.
\end{aligned}
\]
Here each arrow labelled $\eta$ or $\varepsilon$ is the unit
or counit of the corresponding adjoint pair.
These are the underlying recollements displayed in
\cref{prop:geometric-recollement}(4); their existence does not
require sphericality.

For a dg algebra map $Q\to L$, retain $G=\Res_{Q\to L}$
and $F=i_*G$, and define
\[
\begin{aligned}
 \mathcal G&=\Phi_{\mathcal N}^{-1}G\colon
       \D(L)\longrightarrow\mathcal N,\\
 \mathcal F&=\iota\mathcal G\simeq\Phi_{\scrX}^{-1}F\colon
       \D(L)\longrightarrow\D(\scrX),\\
 \mathcal E_L&=\mathcal F(L)
       \simeq L\Lotimes_A\mathcal T_{\scrX}.
\end{aligned}
\]
The left $L$-action on $L_A$ transports to $\mathcal E_L$.
The inverse Morita functor is
$-\Lotimes_A\mathcal T_{\scrX}$, so associativity gives
\[
 \mathcal F(V)
 \simeq V\Lotimes_A\mathcal T_{\scrX}
 \simeq V\Lotimes_L\mathcal E_L
 \qquad(V\in\D(L)).
\]
Since $\mathcal F=\iota\mathcal G$, one has
$\Rf_*\mathcal E_L=0$.
Transporting $F^L\dashv F\dashv F^R$ gives
\[
\begin{aligned}
 \mathcal F^L(M)
 &\simeq\Phi_{\scrX}(M)\Lotimes_A L,\\
 \mathcal F^R(M)
 &\simeq\RHom_A(L,\Phi_{\scrX}(M))
 \simeq\RHom_{\scrX}(\mathcal E_L,M).
\end{aligned}
\]
The right dg $L$-action on
$\RHom_{\scrX}(\mathcal E_L,M)$ is induced by the left dg
$L$-action on $\mathcal E_L$.
The counit is evaluation, so the defining twist triangle is
\[
 \RHom_{\scrX}(\mathcal E_L,M)\Lotimes_L\mathcal E_L
       \xrightarrow{\mathrm{ev}}M
       \longrightarrow\Tw_{\mathcal F}(M)\longrightarrow.
\]

The following proposition describes when sphericality of
$\mathcal G\colon\D(L)\to\mathcal N$ lifts to
$\mathcal F\colon\D(L)\to\D(\scrX)$.
The twist preserves derived pushforward for every source; when
$\mathcal F$ is spherical, it also acts as the identity on the
image of derived pullback.

\Needspace{9\baselineskip}
\begin{proposition}
\label{prop:geometric-recollement}
The geometric cotwists are naturally identified with the common
cotwist $C$ of \textnormal{\cref{prop:homological-epimorphism-comparison}}:
\[
 \Cotw_{\mathcal F}\simeq\Cotw_{\mathcal G}
   \simeq C.
\]
Write $t\colon \id_{\D(\scrX)}\to\Tw_{\mathcal F}$ for the
map in the defining twist triangle.
\begin{enumerate}[label=\textup{(\arabic*)}]
\item There are natural isomorphisms
\[
\begin{aligned}
 \Tw_{\mathcal F}\iota&\simeq\iota\Tw_{\mathcal G},&
 \iota^R\Tw_{\mathcal F}&\simeq\Tw_{\mathcal G}\iota^R,\\
 \Rf_*t\colon \Rf_*&\xrightarrow{\sim}
       \Rf_*\Tw_{\mathcal F},&
 t f^!\colon f^!&\xrightarrow{\sim}\Tw_{\mathcal F}f^!.
\end{aligned}
\]
\item Sphericality is characterised by
\[
 \mathcal F\text{ is spherical}
 \quad\Longleftrightarrow\quad
 \left\{
 \begin{gathered}
  \mathcal G\text{ is spherical},\\
  \mathcal E_L\in\Perf(\scrX),\\
  \RHom_{\scrX}
       (\mathcal E_L,\Lf^*\mathcal T_{\scrY})\simeq0.
 \end{gathered}
 \right.
\]
If $\mathcal G$ is spherical, then
\[
 \mathcal F\text{ is spherical}
 \quad\Longleftrightarrow\quad
 \mathcal F^R\Lf^*=0
 \quad\Longleftrightarrow\quad\mathcal F^Lf^!=0.
\]
\item The twists satisfy
\[
 \Tw_{\mathcal F}\text{ is an autoequivalence}
 \quad\Longleftrightarrow\quad
 \left\{\begin{gathered}
  \Tw_{\mathcal G}\text{ is an autoequivalence},\\
  \Tw_{\mathcal F}(\Lf^*\D(\scrY))
      \subseteq\Lf^*\D(\scrY).
 \end{gathered}\right.
\]
\item If $\mathcal F$ is spherical, there are also natural
isomorphisms
\[
 \iota^L\Tw_{\mathcal F}\simeq\Tw_{\mathcal G}\iota^L,
 \qquad
 t\Lf^*\colon \Lf^*\xrightarrow{\sim}
       \Tw_{\mathcal F}\Lf^*.
\]
Thus
$(\Tw_{\mathcal G},\Tw_{\mathcal F},\id_{\D(\scrY)})$
consists of autoequivalences intertwining all six geometric
recollement functors up to natural isomorphism.
The vertical Morita equivalences identify these endofunctors
with their algebraic counterparts in the following diagram:
\[
\begin{tikzcd}[column sep=3em,row sep=5em]
 \D(L)\arrow[r,"\mathcal G"]\arrow[d,equal]
   \arrow[rr,bend left=48,"\mathcal F"]
   \arrow[source loop left,"{C[2]}"']
 &\mathcal N\arrow[r,"\iota" description]
   \arrow[d,"\Phi_{\mathcal N}","\sim"']
   \arrow[twist loop above,"\Tw_{\mathcal G}"]
 &\D(\scrX)\arrow[l,shift right=2.5ex,"\iota^L"']
   \arrow[l,shift left=2.5ex,"\iota^R"]
   \arrow[r,"\Rf_*" description]
   \arrow[d,"\Phi_{\scrX}","\sim"']
   \arrow[twist loop above,"\Tw_{\mathcal F}"]
 &\D(\scrY)\arrow[l,shift right=2.5ex,"\Lf^*"']
   \arrow[l,shift left=2.5ex,"f^!"]
   \arrow[d,"\Phi_{\scrY}","\sim"']
   \arrow[twist loop above,"\id"]\\
 \D(L)\arrow[r,"G"']
   \arrow[rr,bend right=48,"F"']
   \arrow[source loop left,"{C[2]}"']
 &\D(Q)\arrow[r,"i_*" description]
   \arrow[twist loop below,"\Tw_G"']
 &\D(A)\arrow[l,shift right=2.5ex,"i^*"']
   \arrow[l,shift left=2.5ex,"i^!"]
   \arrow[r,"j^*" description]
   \arrow[twist loop below,"\Tw_F"']
 &\D(B)\arrow[l,shift right=2.5ex,"j_!"']
   \arrow[l,shift left=2.5ex,"j_*"]
   \arrow[twist loop below,"\id"'].
\end{tikzcd}
\]
\end{enumerate}
\end{proposition}

\begin{proof}
By \cref{lem:spherical-equivalence-transport}, the Morita
comparisons for the sources identify their defining twist and
cotwist triangles.  In particular,
\[
 \Phi_{\scrX}\Tw_{\mathcal F}
       \simeq\Tw_F\Phi_{\scrX},\qquad
 \Phi_{\mathcal N}\Tw_{\mathcal G}
       \simeq\Tw_G\Phi_{\mathcal N}.
\]
Together with \cref{prop:homological-epimorphism-comparison}(1),
this identifies the four cotwists.
For \textup{(1)}, transport the comparisons of
\cref{thm:quotient-twist-components}(1) along the recollement
equivalences constructed above.  The transport lemma identifies
the defining maps $\id\to\Tw_F$ and $t$, giving the specified
arrows on $\Rf_*$ and $f^!$.

For \textup{(2)}, the Morita equivalences identify
\[
 \Phi_{\scrX}(\mathcal E_L)\simeq L_A,
 \qquad
 \Phi_{\scrX}
       (\Lf^*\mathcal T_{\scrY})
       \simeq j_!B=eA.
\]
They preserve compact objects and derived Hom complexes, so
\[
\begin{gathered}
 \mathcal E_L\in\Perf(\scrX)
       \Longleftrightarrow L_A\in\per(A),\\
 \RHom_{\scrX}
       (\mathcal E_L,\Lf^*\mathcal T_{\scrY})
       \simeq\RHom_A(L,eA).
\end{gathered}
\]
The first criterion follows from
\cref{thm:quotient-spherical-criterion} and invariance of
sphericality under transport.  Moreover, the adjoint comparisons give
\[
 \mathcal F^R\Lf^*\simeq F^Rj_!\Phi_{\scrY},
 \qquad
 \mathcal F^Lf^!\simeq F^Lj_*\Phi_{\scrY}.
\]
Since $\Phi_{\scrY}$ is an equivalence, the vanishing criterion
is \cref{thm:quotient-twist-components}(2).

For \textup{(3)}, the comparison
$\Phi_{\scrX}\Lf^*\simeq j_!\Phi_{\scrY}$ identifies
\[
 \Phi_{\scrX}(\Lf^*\D(\scrY))=j_!\D(B).
\]
Thus the condition becomes
$\Tw_F(j_!\D(B))\subseteq j_!\D(B)$, and
\cref{thm:quotient-twist-components}(3) applies.

Finally, \textup{(4)} is the transport of
\cref{thm:quotient-twist-components}(4).  The same identification
of the defining twist maps gives the specified comparison
$t\Lf^*$.
\end{proof}

Write $\D(B^{\op}\otimes_k\mathcal O_{\scrX})$
for the derived category of right dg modules over the indicated
sheaf of dg algebras whose underlying $\mathcal O_{\scrX}$-complexes
have quasi-coherent cohomology.
The vanishing condition in \cref{prop:geometric-recollement}(2)
is automatic under the following equivalent duality conditions.

\begin{proposition}
\label{rem:crepant-corner-duality}
In \textnormal{\cref{setup:geometric-recollement}}, the following
conditions are equivalent:
\begin{enumerate}[label=\textup{(\alph*)}]
\item $f^!\mathcal O_{\scrY}\simeq\mathcal O_{\scrX}$ in $\D(\scrX)$.
\item There is an isomorphism
\[
 \Lf^*\mathcal T_{\scrY}\simeq f^!\mathcal T_{\scrY}
 \quad\text{in }\D(B^{\op}\otimes_k\mathcal O_{\scrX}).
\]
\item There is an isomorphism
\[
 eA\simeq\RHom_B(Ae,B)
       \quad\text{in }\D(B^{\op}\otimes_k A).
\]
\end{enumerate}
Condition \textup{(c)} is the corner condition of
\textnormal{\cref{lem:corner-duality}}.
Under these equivalent conditions,
\[
 \mathcal F\text{ is spherical}
 \quad\Longleftrightarrow\quad
 \mathcal G\text{ is spherical and }
 \mathcal E_L\in\Perf(\scrX).
\]
\end{proposition}

\begin{proof}
For \textup{(a)$\Longrightarrow$(b)}, perfectness of
$\mathcal T_{\scrY}$ gives
\begin{align*}
 f^!\mathcal T_{\scrY}
 &\simeq\Lf^*\mathcal T_{\scrY}
       \Lotimes_{\mathcal O_{\scrX}}f^!\mathcal O_{\scrY}
       \tag{by \cite[Proposition~5.4]{FauskHuMay}}\\
 &\simeq\Lf^*\mathcal T_{\scrY}
       \tag{by \textup{(a)}}.
\end{align*}
The first comparison is constructed from the projection isomorphism
and the counit of $\Rf_*\dashv f^!$ in the fixed dg models,
and respects the induced left dg $B$-actions.

Conversely, assume \textup{(b)}, and put
\[
 N\coloneqq\Phi_{\scrY}(\mathcal O_{\scrY})
   =\RHom_{\scrY}(\mathcal T_{\scrY},\mathcal O_{\scrY})
       \in\D(B).
\]
The counit of the Morita equivalence
$-\Lotimes_B\mathcal T_{\scrY}\dashv\Phi_{\scrY}$ is the
evaluation isomorphism
\[
 N\Lotimes_B\mathcal T_{\scrY}
       \xrightarrow{\sim}\mathcal O_{\scrY};
\]
see \cite[Corollary~3.1.8]{BondalVanDenBergh} and
\cite[Theorem~3.8]{KellerDGCategories}.
Applying $\Lf^*$ gives
\[
\begin{aligned}
 N\Lotimes_B\Lf^*\mathcal T_{\scrY}
 &\simeq\Lf^*\bigl(N\Lotimes_B\mathcal T_{\scrY}\bigr)\\
 &\simeq\mathcal O_{\scrX}.
\end{aligned}
\]
The $B$-linearity in \textup{(b)} allows us to apply
$N\Lotimes_B-$ to its isomorphism.  Using the same $B$-linear
comparison as above, we obtain
\begin{align*}
 \mathcal O_{\scrX}
 &\simeq N\Lotimes_B\Lf^*\mathcal T_{\scrY}\\
 &\simeq N\Lotimes_B f^!\mathcal T_{\scrY}
       \tag{by \textup{(b)}}\\
 &\simeq N\Lotimes_B\bigl(
       \Lf^*\mathcal T_{\scrY}
       \Lotimes_{\mathcal O_{\scrX}}f^!\mathcal O_{\scrY}\bigr)
       \tag{by \cite[Proposition~5.4]{FauskHuMay}}\\
 &\simeq\bigl(N\Lotimes_B\Lf^*\mathcal T_{\scrY}\bigr)
       \Lotimes_{\mathcal O_{\scrX}}f^!\mathcal O_{\scrY}\\
 &\simeq f^!\mathcal O_{\scrY}.
\end{align*}
This proves \textup{(a)}.

For \textup{(b)$\Longleftrightarrow$(c)}, the Morita comparisons
with the two adjoints of $\Rf_*$ give
\[
\begin{aligned}
 \Phi_{\scrX}(\Lf^*\mathcal T_{\scrY})
       &\simeq j_!B\simeq eA,\\
 \Phi_{\scrX}(f^!\mathcal T_{\scrY})
       &\simeq j_*B\simeq\RHom_B(Ae,B).
\end{aligned}
\]
Both sides carry the left dg $B$-action inherited from
$\Lf^*\mathcal T_{\scrY}$ or $f^!\mathcal T_{\scrY}$,
and the right dg $A$-action comes from $\mathcal T_{\scrX}$ in
$\Phi_{\scrX}=\RHom_{\scrX}(\mathcal T_{\scrX},-)$.
The dg Morita equivalence $\Phi_{\scrX}$ extends to objects with
a left dg $B$-action and identifies the isomorphisms in
\textup{(b)} with those in \textup{(c)}.

Under these equivalent conditions, the vanishing required in
\cref{prop:geometric-recollement}(2) follows by adjunction:
\[
\begin{aligned}
 \RHom_{\scrX}
       (\mathcal E_L,\Lf^*\mathcal T_{\scrY})
 &\simeq\RHom_{\scrX}
       (\mathcal E_L,f^!\mathcal T_{\scrY})\\
 &\simeq\RHom_{\scrY}
       (\Rf_*\mathcal E_L,\mathcal T_{\scrY})
 \simeq0,
\end{aligned}
\]
since $\Rf_*\mathcal E_L=0$;
compare \cite[proof of Lemma~7.15]{DonovanWemyssNCDef}.
The final assertion now follows from
\cref{prop:geometric-recollement}(2).
\end{proof}

For a proper birational morphism $f\colon\scrX\to\scrY$ of
Gorenstein varieties of dimension $d$, Grothendieck duality gives
\[
 f^!(\omega_{\scrY}[d])\simeq\omega_{\scrX}[d];
\]
see \cite[Theorem~4.8.1 and Section~4.10]{LipmanDuality}.
Since $\scrY$ is Gorenstein, $\omega_{\scrY}$ is invertible,
so $\omega_{\scrY}^{-1}$ is perfect.  Hence
\begin{align*}
 f^!\mathcal O_{\scrY}
 &\simeq f^!\bigl(\omega_{\scrY}^{-1}
       \Lotimes_{\mathcal O_{\scrY}}\omega_{\scrY}\bigr)\\
 &\simeq\Lf^*(\omega_{\scrY}^{-1})
       \Lotimes_{\mathcal O_{\scrX}}f^!\omega_{\scrY}
       \tag{by \cite[Proposition~5.4]{FauskHuMay}}\\
 &\simeq f^*(\omega_{\scrY}^{-1})
       \otimes_{\mathcal O_{\scrX}}\omega_{\scrX}.
\end{align*}
Thus condition \textup{(a)} of
\cref{rem:crepant-corner-duality} is equivalent to the crepant
condition $\omega_{\scrX}\simeq f^*\omega_{\scrY}$.

\section{Finite truncations and twist powers}
\label{sec:finite-sources}

We study the finite truncations $L_r$ of the derived idempotent
quotient $Q$ as specified dg sources under $A$.
\Cref{prop:truncation-kernel} computes their fibres
$I_r=\fib(A\to L_r)$, and \cref{cor:ordinary-truncation-kernels}
gives a concrete description when $A$ is ordinary.
Under Tor-amplitude bounds, \cref{thm:truncation-kernel-products}
identifies tensor products of these fibres and shows that longer
truncations realise compositions and positive powers of twists.

\subsection{Finite truncations}
\label{subsec:truncation-functors}

\begin{setup}\label{setup:finite-truncations}
Throughout this section, retain \cref{setup:derived-quotient}
and assume that $A$ is nonpositive.  Then $Q$ admits a nonpositive
model under $A$ by \cite[Proposition~9.6]{BraunChuangLazarev};
throughout, $Q$ denotes such a model.  Write
\[
 I=Ae\Lotimes_BeA\simeq\fib(q).
\]
For $r\geq1$, put
\[
 L_r=\tau_{\geq1-r}Q,\qquad J_r=\tau_{\leq-r}Q,
 \qquad \pi_r\colon Q\longrightarrow L_r,
 \qquad I_r=\fib(\pi_rq).
\]
\end{setup}

Recall the fibre triangle of $q$
\[
 I\xrightarrow{\mu}A\xrightarrow{q}Q\longrightarrow I[1]
       \quad\text{in }\D(A^\e).
\]
The finite truncation $L_r$ is the quotient dg algebra with
\[
 L_r^i=
 \begin{cases}
 0,&i<1-r,\\
 Q^{1-r}/d(Q^{-r}),&i=1-r,\\
 Q^i,&i>1-r.
 \end{cases}
\]
The kernel of $\pi_r$ is a two-sided dg ideal.  Indeed, negative-degree
factors lower degree, while for $a\in Q^0$ and $x\in Q^{-r}$,
nonpositivity gives $da=0$ and hence
\[
 a\,d(x)=d(ax),\qquad d(x)\,a=d(xa).
\]
In particular,
\[
 L_r\in\D^{[1-r,0]}(Q^\e),\qquad
 H^i(L_r)\simeq H^i(Q)\quad(1-r\leq i\leq0).
\]

The truncation triangle
\begin{equation}\label{eq:quotient-tail-notation}
 J_r\xrightarrow{j_r}Q\xrightarrow{\pi_r}L_r
       \longrightarrow J_r[1]
       \quad\text{in }\D(Q^{\e})
\end{equation}
identifies $J_r$ with the fibre of $\pi_r$.
Write $p_r\colon I_r\to A$ for the fibre map.
Apply \cref{lem:composite-fibre-comparison}(1) to
$A\xrightarrow{q}Q\xrightarrow{\pi_r}L_r$.  Its octahedron
compares the fibre triangles of $q$ and $\pi_rq$ by
\[
\begin{tikzcd}[column sep=large,row sep=large]
 I\arrow[r,"\mu"]\arrow[d,"b_r"']
   &A\arrow[r,"q"]\arrow[d,equal]
   &Q\arrow[r]\arrow[d,"\pi_r"]&{}\\
 I_r\arrow[r,"p_r"']&A\arrow[r,"\pi_rq"']&L_r\arrow[r]&{}
\end{tikzcd}
\]
and gives the remaining triangle
\begin{equation}\label{eq:layer-zero-four-d}
 I\xrightarrow{b_r}I_r\longrightarrow J_r
       \longrightarrow I[1]
       \quad\text{in }\D(A^{\e}).
\end{equation}

Here the $Q$-actions on $J_r$ are restricted along $q$, and the
comparison satisfies $p_rb_r=\mu$.
Specialising the restriction functors of
\cref{subsec:quotient-recollement-twists} to $L=L_r$ and
$v=\pi_r$, put
\[
 G_r=\Res_{\pi_r}\colon \D(L_r)\longrightarrow\D(Q),
 \qquad
 F_r=i_*G_r=\Res_{\pi_rq}\colon
       \D(L_r)\longrightarrow\D(A),
\]
and write
\[
 \Tw_r^Q=\Tw_{G_r},\qquad
 \Tw_r^A=\Tw_{F_r},\qquad
 \Cotw_r=\Cotw_{G_r}\simeq\Cotw_{F_r}.
\]
The common cotwist and the comparison on $i_*$ below are given by
\cref{prop:homological-epimorphism-comparison}; the twist formulas
are those of \cref{prop:ring-morphism-formulas}:
\[
 \Tw_r^A\simeq\RHom_A(I_r,-),\qquad
 \Tw_r^Q\simeq\RHom_Q(J_r,-),\qquad
 \Tw_r^A i_*\simeq i_*\Tw_r^Q.
\]
By \cref{thm:quotient-spherical-criterion},
\[
\begin{aligned}
 G_r\text{ is spherical}
 &\quad\Longleftrightarrow\quad
 J_r\text{ is invertible in }\D(Q^\e),\\
 F_r\text{ is spherical}
 &\quad\Longleftrightarrow\quad
 I_r\text{ is invertible in }\D(A^\e).
\end{aligned}
\]
Once $J_r$ is invertible, the lifting criterion becomes
\[
 F_r\text{ is spherical}
 \quad\Longleftrightarrow\quad
 (L_r)_A\in\per(A)\text{ and }\RHom_A(L_r,eA)\simeq0.
\]
We now compute the cohomology of the fibres $I_r$ over $A$.

\begin{proposition}
\label{prop:truncation-kernel}
For $r\geq1$, there are identifications
\[
 H^i(I_r)\simeq
 \begin{cases}
 H^i(A),&i<1-r,\\
 \operatorname{im}\bigl(H^{1-r}(I)\xrightarrow{H^{1-r}(\mu)}H^{1-r}(A)\bigr),&i=1-r,\\
 H^i(I),&i>1-r.
 \end{cases}
\]
The identifications are induced by $p_r$ in the first two ranges
and by $b_r$ in the third.  In particular,
$I_r\in\D^{\leq0}(A^\e)$.
\end{proposition}

\begin{proof}
Put $m=1-r$.  The long exact cohomology sequences of
$I_r\xrightarrow{p_r}A\to L_r\to$ and
\eqref{eq:layer-zero-four-d} contain, respectively,
\[
\begin{aligned}
 &H^{i-1}(L_r)\longrightarrow H^i(I_r)
   \xrightarrow{H^i(p_r)}H^i(A)\longrightarrow H^i(L_r),\\
 &H^{i-1}(J_r)\longrightarrow H^i(I)
   \xrightarrow{H^i(b_r)}H^i(I_r)\longrightarrow H^i(J_r).
\end{aligned}
\]
For $i<m$, both outer terms of the first sequence vanish,
proving the first range.
At $i=m$, the vanishings $H^{m-1}(L_r)=0$ and $H^m(J_r)=0$
show that $H^m(p_r)$ is injective and $H^m(b_r)$ is surjective.
Thus the factorisation
\[
 H^m(I)\xrightarrow{H^m(b_r)}H^m(I_r)
       \xrightarrow{H^m(p_r)}H^m(A),\qquad p_rb_r=\mu,
\]
identifies $H^m(I_r)$ with $\operatorname{im}H^m(\mu)$.
For $i>m$, both outer terms of the second sequence vanish,
since $J_r\in\D^{\leq m-1}$.  This proves the third range.

For the final assertion, nonpositivity of $A$ makes $B=eAe$,
$Ae$ and $eA$ nonpositive.  The standard cohomological bound for
derived tensor products therefore gives
$I=Ae\Lotimes_BeA\in\D^{\leq0}$.
Since $J_r\in\D^{\leq-r}$, the triangle
\eqref{eq:layer-zero-four-d} now gives $I_r\in\D^{\leq0}$.
\end{proof}

The maps between consecutive truncations also compare their fibres.

\begin{proposition}
\label{prop:adjacent-truncations}
For $n\geq1$, let $f_n\colon L_{n+1}\to L_n$ be the truncation
map and $g_n\colon I_{n+1}\to I_n$ the induced map of fibres.
They fit into a commutative diagram in $\D(A^\e)$ whose rows
and columns are distinguished triangles, with connecting maps omitted:
\[
\begin{tikzcd}[column sep=large,row sep=large]
 H^{-n}(Q)[n-1]\arrow[r]\arrow[d]
   &0\arrow[r]\arrow[d]&H^{-n}(Q)[n]\arrow[d]\\
 I_{n+1}\arrow[r,"p_{n+1}"]\arrow[d,"g_n"']
   &A\arrow[r,"\pi_{n+1}q"]\arrow[d,equal]
   &L_{n+1}\arrow[d,"f_n"]\\
 I_n\arrow[r,"p_n"']&A\arrow[r,"\pi_nq"']&L_n.
\end{tikzcd}
\]
The right-hand column is a distinguished triangle in $\D(Q^\e)$.
Consequently,
\[
 g_n\colon I_{n+1}\xrightarrow{\sim}I_n
 \quad\Longleftrightarrow\quad H^{-n}(Q)=0
 \quad\Longleftrightarrow\quad
 f_n\colon L_{n+1}\xrightarrow{\sim}L_n,
\]
where the isomorphisms are taken in $\D(A^\e)$ and
$\D(Q^\e)$, respectively.
\end{proposition}

\begin{proof}
Canonical truncation gives the right-hand column and identifies
$\fib(f_n)\simeq H^{-n}(Q)[n]$ in $\D(Q^\e)$.
The identity $f_n\pi_{n+1}=\pi_n$ induces $g_n$ between the
fibres of the maps from $A$.
Applying the octahedral fibre comparison of
\cref{lem:composite-fibre-comparison}(1) to
$A\to L_{n+1}\to L_n$ gives the displayed diagram and
\[
 \fib(g_n)\simeq\fib(f_n)[-1]\simeq H^{-n}(Q)[n-1]
       \quad\text{in }\D(A^\e).
\]
The equivalences follow by vanishing of these fibres.
\end{proof}

\Needspace{10\baselineskip}
\subsection{Truncation kernels over an ordinary algebra}
\label{subsec:ordinary-truncation-kernels}

We now specialise the truncation kernels to ordinary algebras.

\begin{corollary}
\label{cor:ordinary-truncation-kernels}
Suppose that $A$ is ordinary, and retain the notation of
\cref{subsec:truncation-functors}.
\begin{enumerate}[label=\textup{(\arabic*)}]
\item The first source is $L_1\simeq A/AeA$ as a dg algebra
under $A$.  The kernels satisfy
\[
 I_1\simeq AeA,\qquad
 I_r\simeq\tau_{\geq2-r}(Ae\Lotimes_BeA)\quad(r\geq2)
       \qquad\text{in }\D(A^\e).
\]
\item The second kernel is $I_2\simeq Ae\otimes_BeA$, and the
underlying object of $L_2$ in $\D(A^{\e})$ is represented by
\[
 \bigl[Ae\otimes_BeA\longrightarrow A\bigr]
       \qquad\text{in degrees }-1,0,
\]
with differential given by multiplication.  Multiplication also
gives the exact sequence of $A$-bimodules
\[
 0\longrightarrow H^{-1}(Q)\longrightarrow Ae\otimes_BeA
   \longrightarrow AeA\longrightarrow0.
\]
\end{enumerate}
\end{corollary}

\begin{proof}
Since $A$ is ordinary, $H^i(A)=0$ for $i\ne0$ and $H^0(A)=A$.
Together with $I\in\D^{\leq0}$, the cohomology sequence of
$I\xrightarrow{\mu}A\to Q\to$ therefore gives
\[
 H^0(I)\xrightarrow{H^0(\mu)}A
   \longrightarrow H^0(Q)\longrightarrow0.
\]
Here $H^0(I)=Ae\otimes_BeA$, and $H^0(\mu)$ is the multiplication
$ae\otimes ea'\mapsto aea'$, whose image is $AeA$.
Thus $L_1\simeq H^0(Q)=A/AeA$ as a source under $A$, and
$I_1\simeq AeA$ in $\D(A^\e)$.

For $r\geq2$, set $c=2-r$.  Since $A$ has no negative
cohomology, the first two ranges of \cref{prop:truncation-kernel}
vanish.  Thus $I_r\in\D^{[c,0]}$, and the third range says that
$H^i(b_r)$ is an isomorphism for $i\geq c$.  Hence
\[
 \tau_{\geq c}I\xrightarrow[\tau_{\geq c}b_r]{\sim}
 \tau_{\geq c}I_r\simeq I_r
       \quad\text{in }\D(A^\e),
\]
which proves \textup{(1)}.
For \textup{(2)}, the case $r=2$ gives
$I_2\simeq H^0(I_2)\simeq H^0(I)=Ae\otimes_BeA$.
To identify its map to $A$, apply $H^0$ to $p_2b_2=\mu$:
\[
\begin{tikzcd}[column sep=large,row sep=large]
 Ae\otimes_BeA\arrow[r,"H^0(b_2)","\sim"']
   \arrow[dr,"H^0(\mu)"']
   &H^0(I_2)\arrow[d,"H^0(p_2)"]\\
   &A.
\end{tikzcd}
\]
Both $I_2$ and $A$ have cohomology only in degree zero, so this
identifies $p_2$ with multiplication in $\D(A^\e)$.
Taking its cone gives the two-term complex for $L_2$.
Under these identifications, $p_1$ is the inclusion $AeA\hookrightarrow A$.
Thus $p_1g_1=p_2$ identifies the map $g_1$ of
\cref{prop:adjacent-truncations} with multiplication
$Ae\otimes_BeA\to AeA$.
The left-hand column of that proposition for $n=1$ gives the
asserted short exact sequence by taking cohomology.
\end{proof}

The case $n=1$ of \cref{prop:adjacent-truncations} also gives
\begin{equation}\label{eq:ordinary-two-term-comparison}
 g_1\colon I_2\xrightarrow{\sim}I_1
 \quad\Longleftrightarrow\quad H^{-1}(Q)=0
 \quad\Longleftrightarrow\quad
 f_1\colon L_2\xrightarrow{\sim}L_1,
\end{equation}
with the isomorphisms in $\D(A^\e)$ and $\D(Q^\e)$,
respectively.

In the complete-local threefold flopping setting, mutation of all
the summands corresponding to the contracted curves, followed by
mutation back, is $\RHom_A(I_1,-)=\RHom_A(AeA,-)$; see
\cite[Propositions~4.3 and~4.6]{DonovanWemyssTwists}.
In Booth's isolated hypersurface setting, the corresponding kernel
is $I_2$ and the source is $L_2$
\cite[Theorem~6.6.8 and Remark~6.6.9]{BoothContraction}.
The short exact sequence in
\cref{cor:ordinary-truncation-kernels}(2) recovers
\cite[Proposition~6.6.12]{BoothContraction} in that setting;
the comparison between the maps $I_2\to I_1$ and $L_2\to L_1$
also appears in \cite[Corollary~6.6.13]{BoothContraction}.

The two-periodic construction of
\cref{prop:threefold-finite-sources} uses $(L_2,I_2)$ in both
isolated and non-isolated examples.
For the node in \cref{subsec:example-node},
$H^{-1}(Q)=0$ and $L_2\simeq L_1$, so the two-periodic source
recovers the classical contraction algebra.
For the outer resolution in \cref{subsec:example-outer},
$H^{-1}(Q)\ne0$, but
$F_2\colon\D(L_2)\to\D(A)$ is still spherical.

\subsection{Products of truncation kernels and twist powers}
\label{subsec:truncation-kernel-products}

Return to the nonpositive dg setting of
\cref{subsec:truncation-functors}.
Under the following one-sided Tor-amplitude bounds, the tensor
product $I_r\Lotimes_AI_s$ is identified with $I_{r+s}$.
Thus the specified truncation $L_{r+s}$ is a source for the
composition $\Tw_r^A\Tw_s^A$.
For a related composition result for periodic twists, obtained by
splicing bimodule resolutions, see
\cite[Section~4]{GrantPeriodicTwists}.

\begin{theorem}[Truncation kernels and twist powers]
\label{thm:truncation-kernel-products}
Assume \cref{setup:finite-truncations}.
\begin{enumerate}[label=\textup{(\arabic*)}]
\item Let $r,s\geq1$.  If
\[
 \Toramp_A(I_r)\subseteq[-r,0]
 \quad\text{or}\quad
 \Toramp_{A^{\op}}(I_s)\subseteq[-s,0],
\]
then
\[
 I_r\Lotimes_AI_s\simeq I_{r+s}
       \quad\text{in }\D(A^\e),\qquad
 \Tw_{r+s}^A\simeq\Tw_r^A\Tw_s^A.
\]
\item Fix $n\geq1$.  If
\[
 \Toramp_A(I_n)\subseteq[-n,0]
 \quad\text{or}\quad
 \Toramp_{A^{\op}}(I_n)\subseteq[-n,0],
\]
then, for every $\ell\geq1$,
\[
 I_n^{\otimes_A^{\mathbf L}\ell}\simeq I_{\ell n}
       \quad\text{in }\D(A^\e),\qquad
 \Tw_{\ell n}^A\simeq(\Tw_n^A)^\ell,
\]
and
\[
 F_{\ell n}\text{ is spherical}
 \quad\Longleftrightarrow\quad
 F_n\text{ is spherical}.
\]
\end{enumerate}
\end{theorem}

\begin{proof}
For \textup{(1)}, suppose first that
$\Toramp_A(I_r)\subseteq[-r,0]$.
We work in $\D(A^\e)$, restricting $Q$-actions along $q$
where necessary.  Put
\[
 K=I_r\Lotimes_AI_s,\qquad
 V=\Cone\bigl(K\xrightarrow{p_r\Lotimes p_s}
                   A\Lotimes_AA\xrightarrow{\sim}A\bigr)
       \quad\text{in }\D(A^\e).
\]
Apply the octahedral axiom to
\[
 K\xrightarrow{1\Lotimes p_s}I_r\xrightarrow{p_r}A.
\]
The cones of the two factors are $I_r\Lotimes_AL_s$ and $L_r$,
so the resulting triangle is
\[
 I_r\Lotimes_AL_s\longrightarrow V\longrightarrow L_r
       \longrightarrow.
\]
Since $L_s\in\D^{[1-s,0]}$, the tensor bound of
\cref{subsec:truncations-tor-amplitude} gives
\[
 I_r\Lotimes_AL_s\in\D^{[1-r-s,0]}.
\]
The preceding triangle therefore gives $V\in\D^{\geq1-r-s}$.
Moreover, both outside terms are annihilated by $-\Lotimes_AAe$:
\[
 (I_r\Lotimes_AL_s)e
       \simeq I_r\Lotimes_A(L_se)\simeq0,\qquad L_re\simeq0.
\]
Thus $Ve\simeq0$, and the first recollement triangle of
\cref{prop:RSC-recollement}(2), retaining the left $A$-action,
becomes
\[
 0\simeq(Ve)\Lotimes_BeA\longrightarrow V
   \xrightarrow{\eta_V}V\Lotimes_AQ\longrightarrow.
\]
Hence the localisation unit $\eta_V$ is an isomorphism.
Tensoring $K\to A\to V\to$ with $Q$ gives
\[
 K\Lotimes_AQ\longrightarrow Q\longrightarrow V\Lotimes_AQ
       \longrightarrow.
\]
The base-change isomorphisms of
\cref{lem:composite-fibre-comparison}(2) identify its first term:
\[
\begin{aligned}
 K\Lotimes_AQ
 &\simeq I_r\Lotimes_AJ_s\\
 &\simeq(I_r\Lotimes_AQ)\Lotimes_QJ_s\\
 &\simeq J_r\Lotimes_QJ_s
       \in\D^{\leq-r-s}.
\end{aligned}
\]
Its third term lies in $\D^{\geq1-r-s}$, so this is the
canonical truncation triangle of $Q$ at $-r-s$.  Consequently,
$V\Lotimes_AQ\simeq L_{r+s}$, with the map from $Q$ identified
with $\pi_{r+s}$.  Naturality of the localisation unit now gives
the commutative diagram in $\D(A^\e)$
\[
\begin{tikzcd}[column sep=large,row sep=large]
 A\arrow[r]\arrow[d,"q"']
   &V\arrow[d,"\sim"]\\
 Q\arrow[r,"\pi_{r+s}"']&L_{r+s}.
\end{tikzcd}
\]
Thus $A\to V$ identifies with $\pi_{r+s}q$, and taking fibres
gives $K\simeq I_{r+s}$ in $\D(A^\e)$.
Applying the same argument to $A^{\op}$ proves the assertion
under the left Tor bound on $I_s$.
Finally, \cref{prop:ring-morphism-formulas} and tensor--Hom
adjunction give
\[
 \Tw_{r+s}^A\simeq\RHom_A(I_r\Lotimes_AI_s,-)
       \simeq\Tw_r^A\Tw_s^A.
\]

For \textup{(2)}, the case $\ell=1$ is immediate.
Let $\ell\geq2$ and suppose inductively that
$I_n^{\otimes_A^{\mathbf L}(\ell-1)}\simeq I_{(\ell-1)n}$.
Under the right Tor bound, part~\textup{(1)} with
$r=n$ and $s=(\ell-1)n$ gives
\[
 I_n^{\otimes_A^{\mathbf L}\ell}
 \simeq I_n\Lotimes_AI_{(\ell-1)n}
 \simeq I_{\ell n}.
\]
Under the left Tor bound, use $r=(\ell-1)n$ and $s=n$ instead:
\[
 I_n^{\otimes_A^{\mathbf L}\ell}
 \simeq I_{(\ell-1)n}\Lotimes_AI_n
 \simeq I_{\ell n}.
\]
Tensor--Hom adjunction gives the twist-power isomorphism.
An object of a monoidal category is invertible if and only if
a positive tensor power is invertible.  Hence
\[
 I_{\ell n}\text{ is invertible}
 \quad\Longleftrightarrow\quad
 I_n\text{ is invertible},
\]
and \cref{thm:spherical-restriction-criterion} gives the
equivalence of sphericality.
\end{proof}

Suppose that $F_n\colon\D(L_n)\to\D(A)$ is spherical
under the normal-period assumptions of \cref{sec:periodicity}.
Then $\Toramp_{A^{\op}}(I_n)\subseteq[-n,0]$ by
\cref{cor:normal-finite-sources}(3).
Part~\textup{(2)} then gives finite spherical sources for all
positive twist powers, as recorded in
\cref{cor:normal-period-multiples}.
For the Du Val examples of \cref{cor:Du-Val-sources}, the
classical tilting ideal $I_1=AeA$ gives the Tor bound directly;
part~\textup{(2)} applies with $n=1$.

\section{Normal Koszul extensions and spherical sources}
\label{sec:periodicity}

A normal datum defines a dg algebra map $j\colon Q\to C$ with
invertible fibre
\[
 \fib(Q\xrightarrow{j}C)\simeq{}_\sigma Q[n]
       \quad\text{in }\D(Q^{\e}).
\]
Thus restriction $G_C\colon\D(C)\to\D(Q)$ is spherical.
The kernel calculations in
\cref{prop:normal-Koszul-kernels} give its twist and cotwist,
including the automorphism actions.
Comparison along a homological epimorphism $A\to Q$ then gives
the kernel formulas for the composite restriction
$F_C=i_*G_C\colon\D(C)\to\D(A)$ and,
when $F_C$ is spherical, its duality formula
(\cref{prop:ambient-normal-kernels}).

The additional tail-period condition identifies $C$ with the
specified finite source $L_n$, and powers of the datum give
normal presentations of $L_{\ell n}$
(\cref{prop:strict-two-sided-Koszul-realization}).
In the derived-idempotent-quotient setting,
\cref{cor:normal-finite-sources} gives the criterion for
sphericality into $\D(A)$ and its numerical Tor consequences.
When $F_n$ is spherical, the resulting Tor bound and
\cref{thm:truncation-kernel-products}(2) give
\[
 I_n^{\otimes_A^{\mathbf L}\ell}\simeq I_{\ell n},\qquad
 \Tw_{\ell n}^A\simeq(\Tw_n^A)^\ell
       \qquad(\ell\geq1).
\]
In particular, $L_{\ell n}$ supplies a finite spherical source
for each positive power of $\Tw_n^A$
(\cref{cor:normal-period-multiples}).
The examples of \cref{subsec:threefold-models} use the standard
hypersurface two-period; \cref{subsec:example-one-period,subsec:example-middle}
construct their one-periodic normal data explicitly.

\subsection{Normal Koszul extensions}\label{subsec:strict-Koszul}

Fix a nonpositive dg $k$-algebra $Q$ and an integer $n\geq1$.

\begin{definition}[Normal Koszul extension]
\label{def:twisted-square-zero-Koszul-extension}
A \emph{normal datum of degree $-n$} on $Q$ is a pair
$(\sigma,\eta)$, where $\sigma$ is a dg $k$-algebra automorphism
of $Q$ and $\eta\in Z^{-n}(Q)$ satisfies
\begin{equation}\label{eq:normal-datum}
 b\eta=(-1)^{n|b|}\eta\sigma(b)
 \quad(b\in Q\text{ homogeneous}),
 \qquad \sigma(\eta)=(-1)^n\eta.
\end{equation}
The first identity is the \emph{normality relation}; the second
makes the relation $u^2=0$ compatible with the differential
of the extension below.
The associated normal Koszul extension has graded right $Q$-module
\[
 C=C(Q,\sigma,\eta)=Q\oplus uQ,\qquad |u|=-n-1,
\]
with the multiplication of $Q$ and the relations
\begin{equation}\label{eq:normal-Koszul-multiplication}
 u^2=0,\qquad bu=(-1)^{(n+1)|b|}u\sigma(b).
\end{equation}
Its differential and structure map are
\[
 d_C(b+uc)=db+\eta c+(-1)^{n+1}u\,dc,
 \qquad j\colon Q\longrightarrow C,\quad j(b)=b.
\]
Thus $du=\eta$.  We also write $\sigma$ for its extension to
$C$, determined by $\sigma(u)=(-1)^nu$; thus $\sigma j=j\sigma$.
\end{definition}

The one-periodic examples explain the role of $\sigma$.
For $uv=x^2$, it acts nontrivially on the dg algebra $Q$ but
trivially on $H^0(Q)$ (\cref{subsec:example-one-period}).
For the middle resolution of $uv=x^2y$, it also exchanges the
two vertex idempotents and the corresponding curve sheaves
(\cref{subsec:example-middle}).

Adjoining $u$ makes $\eta$ a boundary.  The defining conditions
ensure that the prescribed differential respects the multiplication
relations \eqref{eq:normal-Koszul-multiplication}, as checked in
\eqref{eq:normal-Koszul-relations}.  The following lemma also
identifies the underlying bimodule cone.

Recall the shift convention of \cref{subsec:perfect-bimodules}.
For homogeneous $b\in{}_\sigma Q$, write $s^{-r}b$ for its copy in
${}_\sigma Q[r]$, of degree $|b|-r$.  The shifted left action
and differential are
\[
 a\cdot s^{-r}b=(-1)^{r|a|}s^{-r}(\sigma(a)b),\qquad
 d(s^{-r}b)=(-1)^rs^{-r}(db).
\]

\begin{lemma}
\label{lem:twisted-Koszul-dg-algebra}
These formulas define a nonpositive dg $k$-algebra $C$, its
inclusion $j\colon Q\to C$, and the dg automorphism of $C$ extending
$\sigma$ by $\sigma(u)=(-1)^nu$.
Moreover:
\begin{enumerate}[label=\textup{(\arabic*)}]
\item Multiplication defines a morphism of dg $Q$-bimodules
\[
 m_\eta\colon {}_\sigma Q[n]\longrightarrow Q,
 \qquad s^{-n}b\longmapsto\eta b.
\]
It factors through $J_n=\tau_{\leq-n}Q$; we denote this
factorisation by $m_\eta$ as well.
\item There is an isomorphism of dg $Q$-bimodules
\[
 C\cong\Cone\bigl({}_\sigma Q[n]\xrightarrow{m_\eta}Q\bigr)
\]
under which the cone triangle is
\[
 {}_\sigma Q[n]\xrightarrow{m_\eta}Q
   \xrightarrow{j}C\longrightarrow{}_\sigma Q[n+1].
\]
On each $Q$-module side, $C$ has a two-step finite
semi-free filtration, hence is perfect and $K$-flat.
\end{enumerate}
\end{lemma}

\Needspace{12\baselineskip}
\begin{proof}
As a graded algebra, $C$ is the square-zero extension of $Q$
by ${}_\sigma Q[n+1]$, so its multiplication is associative.
On the free graded algebra $Q\langle u\rangle$, extend $d_Q$
to a degree-one derivation with $du=\eta$.  Modulo
\eqref{eq:normal-Koszul-multiplication}, closedness of $\eta$
and \eqref{eq:normal-datum} give
\begin{equation}\label{eq:normal-Koszul-relations}
\begin{aligned}
 d^2u&=d\eta=0,\\
 d\bigl(bu-(-1)^{(n+1)|b|}u\sigma(b)\bigr)
 &\equiv(-1)^{|b|}
   \bigl(b\eta-(-1)^{n|b|}\eta\sigma(b)\bigr)=0,\\
 d(u^2)&\equiv u\bigl(\sigma(\eta)-(-1)^n\eta\bigr)=0.
\end{aligned}
\end{equation}
In the second line, the terms involving $db$ cancel modulo
the commutation relation for $db$.  By
\eqref{eq:normal-Koszul-relations}, the derivation preserves
the defining relations and descends to the displayed $d_C$.
Since $d_C^2$ is a degree-two derivation vanishing on $Q$ and
$u$, it vanishes on $C$.  The algebra is nonpositive since $Q$ is
nonpositive and $|u|=-n-1$.

The extension of $\sigma$ to $C$ is the graded linear map
\[
 \sigma(b+uc)=\sigma(b)+(-1)^nu\sigma(c).
\]
To verify that it preserves multiplication, first note that
$\sigma(u)^2=(-1)^{2n}u^2=0$.  Applying
\eqref{eq:normal-Koszul-multiplication} to $\sigma(b)$ gives
\[
\begin{aligned}
 \sigma(b)\sigma(u)
 &=(-1)^n\sigma(b)u\\
 &=(-1)^{n+(n+1)|b|}u\sigma^2(b)\\
 &=(-1)^{(n+1)|b|}\sigma(u)\sigma^2(b)\\
 &=\sigma\bigl((-1)^{(n+1)|b|}u\sigma(b)\bigr)
   =\sigma(bu).
\end{aligned}
\]
Together with multiplicativity on $Q$ and the formula on $uQ$,
these identities show that $\sigma$ preserves multiplication on
$C$.  Its inverse is given by $\sigma^{-1}$ on $Q$ and by
$u\mapsto(-1)^nu$.  It commutes with the differential on $Q$,
and on the remaining generator we have
\[
 d_C\sigma(u)=(-1)^n\eta=\sigma(\eta)=\sigma d_C(u).
\]
Thus it is a dg automorphism of $C$.

For \textup{(1)}, we check that $m_\eta$ is a morphism of dg
$Q$-bimodules.  Closedness of $\eta$ gives
\[
\begin{aligned}
 d\,m_\eta(s^{-n}b)
 &=d(\eta b)=(-1)^n\eta\,db\\
 &=m_\eta\bigl((-1)^ns^{-n}db\bigr)
   =m_\eta d(s^{-n}b).
\end{aligned}
\]
Right $Q$-linearity is immediate.  The shifted left action and
normality give, for homogeneous $a\in Q$,
\[
\begin{aligned}
 m_\eta(a\cdot s^{-n}b)
 &=m_\eta\bigl((-1)^{n|a|}s^{-n}(\sigma(a)b)\bigr)\\
 &=(-1)^{n|a|}\eta\sigma(a)b\\
 &=a\eta b=a\,m_\eta(s^{-n}b).
\end{aligned}
\]
The image lies in degrees at most $-n$.  In degree $-n$ the
input lies in $Q^0=Z^0(Q)$, so its image consists of cycles.
This proves the factorisation through the canonical truncation.

For \textup{(2)}, the cone has graded bimodule
$Q\oplus{}_\sigma Q[n+1]$.  Define the graded bijection
\[
 \psi\colon\Cone(m_\eta)\longrightarrow C,
 \qquad b+s^{-n-1}c\longmapsto b+uc.
\]
It is right $Q$-linear.  For homogeneous $a\in Q$, the shifted
left action and \eqref{eq:normal-Koszul-multiplication} give
\[
\begin{aligned}
 \psi(a\cdot s^{-n-1}c)
 &=(-1)^{(n+1)|a|}u\sigma(a)c\\
 &=auc=a\,\psi(s^{-n-1}c).
\end{aligned}
\]
The cone differential gives
\[
\begin{aligned}
 \psi d_{\Cone}(b+s^{-n-1}c)
 &=\psi\bigl(db+\eta c+(-1)^{n+1}s^{-n-1}dc\bigr)\\
 &=db+\eta c+(-1)^{n+1}u\,dc\\
 &=d_C(b+uc)=d_C\psi(b+s^{-n-1}c).
\end{aligned}
\]
Thus $\psi$ is an isomorphism of dg bimodules.  It identifies
the inclusions of $Q$ and the projections onto ${}_\sigma Q[n+1]$,
giving the isomorphism of triangles
\[
\begin{tikzcd}[column sep=normal,row sep=large]
 {}_\sigma Q[n]\arrow[r,"m_\eta"]\arrow[d,equal]
   &Q\arrow[r]\arrow[d,equal]
   &\Cone(m_\eta)\arrow[r]\arrow[d,"\psi","\sim"']
   &{}_\sigma Q[n+1]\arrow[d,equal]\\
 {}_\sigma Q[n]\arrow[r,"m_\eta"']
   &Q\arrow[r,"j"']&C\arrow[r]&{}_\sigma Q[n+1].
\end{tikzcd}
\]
Finally, the dg bimodule filtration
\[
 0\subset Q\subset C,\qquad C/Q\cong{}_\sigma Q[n+1]
\]
has quotients which are shifts of free rank-one modules on
either $Q$-side: twisting the left regular module by an
automorphism preserves freeness.  This is a two-step finite
semi-free filtration on both sides.\qedhere
\end{proof}

Taking $b=\eta$ in \eqref{eq:normal-Koszul-multiplication} gives
\[
 \eta u=(-1)^{n(n+1)}u\sigma(\eta)
       =u\sigma(\eta)=(-1)^nu\eta,
\]
since $n(n+1)$ is even.
Thus $\eta$ and $u$ commute for even $n$ and anticommute for
odd $n$.

\begin{remark}
\label{rem:Koszul-zero-fibre-conormal}
Suppose that $n$ is even and $(\id,\eta)$ is a normal datum on
$Q$, with associated extension $C$.  Normality gives
$b\eta=\eta b$, so $t\mapsto\eta$ defines a dg algebra map
$k[t]\to Q$ with central image, where $|t|=-n$ and $dt=0$.
The Koszul resolution of the dg $k[t]$-module $k=k[t]/(t)$ is
\[
 \mathcal K_t=k[t]\oplus uk[t],\qquad
 |u|=-n-1,\quad du=t,\quad u^2=0.
\]
Here $\mathcal K_t=C(k[t],\id,t)$.  Multiplication by $t$ is
injective with cokernel $k$, so the cone description in
\cref{lem:twisted-Koszul-dg-algebra}(2) shows that the augmentation
$\mathcal K_t\to k$, sending $t$ and $u$ to zero, is a
quasi-isomorphism.  The same lemma gives $K$-flatness over $k[t]$.
Consequently,
\[
 C\cong Q\otimes_{k[t]}\mathcal K_t
      \simeq Q\Lotimes_{k[t]}k.
\]
This derived base change is recorded by the diagram
\[
\begin{tikzcd}[column sep=large,row sep=large]
 C&Q\arrow[l,"j"']\\
 k\arrow[u]&k[t]\arrow[l,"t\mapsto0"]
   \arrow[u,"t\mapsto\eta"'].
\end{tikzcd}
\]
The square commutes up to homotopy, with the homotopy specified
by $d_Cu=\eta$.  Thus $C$ is the derived zero fibre of the
central parameter; compare the Koszul and derived-zero-locus
constructions in \cite[Examples~3.1 and~3.5]{SegalSpherical}.
\end{remark}

\begin{remark}
\label{rem:compatible-sections}
Put $P={}_\sigma Q[n]$, which is invertible by
\cref{subsec:perfect-bimodules}.
As a graded $Q$-bimodule, $C=Q\oplus P[1]$.
The Leibniz condition on products in the square-zero graded
summand $P[1]$ is expressed by the commutativity of
\[
\begin{tikzcd}[column sep=large,row sep=large]
 P\otimes_QP\arrow[r,"{m_\eta\otimes1_P}"]
   \arrow[d,"{1_P\otimes m_\eta}"']
   &Q\otimes_QP\arrow[d,"\sim"]\\
 P\otimes_QQ\arrow[r,"\sim"']&P,
\end{tikzcd}
\]
where the two isomorphisms are the left and right actions.
Put $p=s^{-n}1\in P$.  Since $P\otimes_QP$ is a free graded
right $Q$-module on $p\otimes p$, commutativity can be checked
on this generator.  The two paths give
\[
 m_\eta(p)\cdot p=(-1)^np\sigma(\eta),
 \qquad p\,m_\eta(p)=p\eta.
\]
Thus the square commutes if and only if
$\sigma(\eta)=(-1)^n\eta$, precisely the condition making
$u^2=0$ compatible with the differential in
\eqref{eq:normal-Koszul-relations}.

This is the graded dg version of Segal's square-zero
construction \cite[Example~3.3]{SegalSpherical}.
In our presentation, the two identities in
\eqref{eq:normal-datum} express its bimodule and multiplicative
compatibility conditions: the first makes $m_\eta$ left
$Q$-linear, while the second makes the square commute.
With the inclusion $Q\subset C$ and the identification
$C/Q\cong P[1]$, the algebra $C$ is also a dg instance of
Seidel's noncommutative divisor, with associated section
$m_\eta\colon P\to Q$
\cite[Definition~2.9]{SeidelDivisors}.
\end{remark}

\subsection{Relative cotangent complexes and cotwists}
\label{subsec:relative-cotangent}

Retain the normal Koszul extension $j\colon Q\to C$ of
\cref{def:twisted-square-zero-Koszul-extension}, and continue
to write $\sigma$ for the automorphism of $C$ extending that
of $Q$.
The fibre computed in \cref{lem:twisted-Koszul-dg-algebra}(2)
determines the twist of restriction along $j$.
We now compute the multiplication fibre as a $C$-bimodule.
This determines the cotwist and supplies the multiplication
triangle used in the subsequent comparisons.

\Needspace{8\baselineskip}
\begin{definition}
\label{def:associative-differentials}
For a dg $k$-algebra morphism $S\to T$, put
\[
 \Omega^1_{T/S}=\ker(T\otimes_ST\xrightarrow{\mu}T).
\]
The kernel inherits a dg $T$-bimodule structure from the outer
actions on $T\otimes_ST$.  The universal relative derivation is
\[
 \partial\colon T\longrightarrow\Omega^1_{T/S},
 \qquad \partial t=t\otimes1-1\otimes t.
\]
It is a degree-zero map of complexes satisfying
\[
 \partial(xy)=(\partial x)y+x(\partial y),\qquad
 \partial|_S=0,\qquad d_\Omega\partial=\partial d_T.
\]
The relative associative cotangent complex is
\[
 \Lcot_{T/S}
 =\fib\bigl(T\Lotimes_ST\xrightarrow{\mu}T\bigr)
       \quad\text{in }\D(T^{\e}).
\]
These are the conventions of
\cite[Definition~1.9 and Remark~1.10]{PridhamNCStacks},
written in cohomological grading.
\end{definition}

For the normal extension, the $K$-flatness of
\cref{lem:twisted-Koszul-dg-algebra}(2) and the degreewise
surjectivity of multiplication give
\[
\begin{aligned}
 \Lcot_{C/Q}
 &\simeq\fib\bigl(C\otimes_QC\xrightarrow{\mu}C\bigr)\\
 &\simeq\ker\bigl(C\otimes_QC\xrightarrow{\mu}C\bigr)
       =\Omega^1_{C/Q}.
\end{aligned}
\]
We use this kernel as a dg $C$-bimodule model for $\Lcot_{C/Q}$
below.

\Needspace{12\baselineskip}
\begin{proposition}
\label{prop:normal-Koszul-kernels}
Put $\xi=\partial u=u\otimes1-1\otimes u\in\Lcot_{C/Q}$.
\begin{enumerate}[label=\textup{(\arabic*)}]
\item There is an isomorphism of dg $C$-bimodules
\[
 \theta\colon {}_\sigma C[n+1]\xrightarrow{\cong}\Lcot_{C/Q},
 \qquad \theta(s^{-n-1}c)=\xi c.
\]
Multiplication fits into the distinguished triangle
\[
 {}_\sigma C[n+1]\longrightarrow C\Lotimes_QC
   \xrightarrow{\mu}C\longrightarrow{}_\sigma C[n+2]
       \quad\text{in }\D(C^{\e}).
\]
\item Restriction $G_C=\Res_j\colon\D(C)\to\D(Q)$
is spherical, with
\[
 \Tw_{G_C}\simeq\sigma^*[-n],\qquad
 \Cotw_{G_C}\simeq\sigma^*[-n-2].
\]
\end{enumerate}
\end{proposition}

\begin{proof}
For \textup{(1)}, we first show that $\theta$ is an isomorphism
of graded right $C$-modules.  The graded right $Q$-module
decomposition $C=Q\oplus uQ$ gives
\[
 C\otimes_QC\cong(1\otimes C)\oplus(u\otimes C)
       \quad\text{as graded right $C$-modules}.
\]
Thus every element is uniquely $1\otimes a+u\otimes c$, with
$a,c\in C$, and
\[
 \mu(1\otimes a+u\otimes c)=a+uc.
\]
Every element of the kernel therefore has the unique form
\[
 1\otimes(-uc)+u\otimes c
       =\xi c=\theta(s^{-n-1}c).
\]
This proves surjectivity.  If $\xi c=0$, the unique decomposition
forces $c=0$, proving injectivity.  The formula for $\theta$
is right $C$-linear and has degree zero because $|\xi|=-n-1$.

We next verify left $C$-linearity by applying $\partial$ to
the defining relations of $C$.  For homogeneous $a\in Q$,
we have $\partial a=\partial\sigma(a)=0$, so
\eqref{eq:normal-Koszul-multiplication} gives
\[
\begin{aligned}
 a\xi
 &=\partial(au)\\
 &=(-1)^{(n+1)|a|}\partial\bigl(u\sigma(a)\bigr)\\
 &=(-1)^{(n+1)|a|}\xi\sigma(a).
\end{aligned}
\]
Since $\partial$ has degree zero, applying it to $u^2=0$ gives
\[
 0=\partial(u^2)=\xi u+u\xi.
\]
Hence
\[
 u\xi=-\xi u=(-1)^{(n+1)|u|}\xi\sigma(u),
\]
where the last equality uses $|u|=-n-1$ and
$\sigma(u)=(-1)^nu$.  Since $Q$ and $u$ generate $C$, we obtain
$a\xi=(-1)^{(n+1)|a|}\xi\sigma(a)$ for every homogeneous
$a\in C$.  The shifted left action therefore satisfies
\[
\begin{aligned}
 \theta(a\cdot s^{-n-1}c)
 &=(-1)^{(n+1)|a|}\xi\sigma(a)c\\
 &=a\xi c=a\,\theta(s^{-n-1}c).
\end{aligned}
\]

Finally, we check that $\theta$ commutes with the differential.
Since $\eta\in Q$,
\[
 d\xi=d\partial u=\partial du=\partial\eta=0.
\]
It follows that
\[
\begin{aligned}
 d\,\theta(s^{-n-1}c)
 &=d(\xi c)=(-1)^{n+1}\xi\,dc\\
 &=\theta\bigl((-1)^{n+1}s^{-n-1}dc\bigr)
   =\theta d(s^{-n-1}c).
\end{aligned}
\]
Thus $\theta$ is an isomorphism of dg $C$-bimodules, and
multiplication gives the short exact sequence
\[
 0\longrightarrow{}_\sigma C[n+1]\longrightarrow C\otimes_QC
   \xrightarrow{\mu}C\longrightarrow0.
\]
The $K$-flatness of \cref{lem:twisted-Koszul-dg-algebra}(2)
then gives the stated triangle.

For \textup{(2)}, \cref{lem:twisted-Koszul-dg-algebra}(2) gives
\[
 \fib(Q\xrightarrow{j}C)\simeq{}_\sigma Q[n].
\]
This bimodule is invertible, so
\cref{thm:spherical-restriction-criterion} proves that $G_C$
is spherical.  Part~\textup{(1)} identifies its source kernel:
\[
 U_C=\Cone(C\Lotimes_QC\xrightarrow{\mu}C)
     \simeq{}_\sigma C[n+2].
\]
By \cref{prop:ring-morphism-formulas} and
\eqref{eq:twisted-regular-Hom},
\begin{align*}
 \Tw_{G_C}
 &\simeq\RHom_Q({}_\sigma Q[n],-)\simeq\sigma^*[-n],\\
 \Cotw_{G_C}
 &\simeq\RHom_C({}_\sigma C[n+2],-)
   \simeq\sigma^*[-n-2].\qedhere
\end{align*}
\end{proof}

\subsection{Restriction and equivariant transport}
\label{subsec:ambient-normal-sources}

The restriction $G_C=\Res_j$ of the normal Koszul
extension $j\colon Q\to C$ is spherical by
\cref{prop:normal-Koszul-kernels}.
The next corollary computes $\Cotw_{F_C}$ and $\Tw_{F_C}i_*$
for the composite restriction defined below.  If $F_C$ is
spherical, it also identifies $\RHom_A(C,A)$.

\begin{corollary}
\label{prop:ambient-normal-kernels}
Let $q\colon A\to Q$ be a homological epimorphism, and put
$F_C=i_*G_C$ for the composite
\[
 \D(C)\xrightarrow{G_C}\D(Q)
       \xrightarrow{i_*=\Res_q}\D(A).
\]
\begin{enumerate}[label=\textup{(\arabic*)}]
\item Multiplication fits into the distinguished triangle
\[
 {}_\sigma C[n+1]\longrightarrow C\Lotimes_AC
   \xrightarrow{\mu}C\longrightarrow{}_\sigma C[n+2]
       \quad\text{in }\D(C^{\e}),
\]
and the associated functors satisfy
\[
\begin{aligned}
 \Cotw_{G_C}&\simeq\Cotw_{F_C}\simeq\sigma^*[-n-2],\\
 \Tw_{F_C}i_*&\simeq i_*\Tw_{G_C}\simeq i_*\sigma^*[-n].
\end{aligned}
\]
\item If $F_C$ is spherical, then
\[
 \RHom_A(C,A)\simeq C_\sigma[-n-1]
       \quad\text{in }\D(A^{\op}\otimes_k C).
\]
\end{enumerate}
\end{corollary}

\begin{proof}
For \textup{(1)}, \cref{prop:homological-epimorphism-comparison}(1)
gives the commutative multiplication diagram
\[
\begin{tikzcd}[column sep=1.5em,row sep=large]
 C\Lotimes_AC\arrow[rr,"\sim"]\arrow[dr,"\mu_{C/A}"']
   &&C\Lotimes_QC\arrow[dl,"\mu_{C/Q}"]\\
   &C.&
\end{tikzcd}
\]
Taking fibres and using \cref{prop:normal-Koszul-kernels}(1),
we obtain
\[
 \Lcot_{C/A}\xrightarrow{\sim}\Lcot_{C/Q}
       \simeq{}_\sigma C[n+1]
       \quad\text{in }\D(C^{\e}).
\]
The multiplication diagram identifies the fibre triangles,
giving the asserted triangle.
The cotwist and twist formulas follow from
\cref{prop:homological-epimorphism-comparison}(1),(2) and
\cref{prop:normal-Koszul-kernels}(2).

For \textup{(2)}, evaluate the spherical adjoint comparison of
\cref{thm:AL-two-out-of-four}(4) at $A$ and use \textup{(1)}:
\[
\begin{aligned}
 \RHom_A(C,A)
 &\xrightarrow[\alpha_{F_C}(A)]{\sim}
       \Cotw_{F_C}\bigl(F_C^L(A)\bigr)[1]\\
 &\simeq(A\Lotimes_AC)_\sigma[-n-1]\\
 &\simeq{}_A C_\sigma[-n-1].
\end{aligned}
\]
Here $F_C^L=-\Lotimes_AC$, and
\cref{prop:twisted-regular-Hom} identifies the cotwist while
retaining the left $A$-action.
The unit and the cotwist connecting map defining
$\alpha_{F_C}(A)$ also retain this action by
\cref{prop:ring-morphism-formulas}.
Thus the displayed maps lie in $\D(A^{\op}\otimes_k C)$;
they are isomorphisms there because forgetting the left
$A$-action reflects isomorphisms.
\end{proof}

\begin{remark}
The comparison in \cref{prop:ambient-normal-kernels}(1) is also
an instance of cotangent transitivity.  For $A\to Q\to C$,
\cite[Lemma~1.11]{PridhamNCStacks} gives the distinguished triangle
\[
 C\Lotimes_Q\Lcot_{Q/A}\Lotimes_QC
   \longrightarrow\Lcot_{C/A}\longrightarrow\Lcot_{C/Q}
   \longrightarrow
       \quad\text{in }\D(C^\e).
\]
Since $q$ is a homological epimorphism, $\Lcot_{Q/A}\simeq0$,
so the second map identifies $\Lcot_{C/A}$ with $\Lcot_{C/Q}$.
\end{remark}

We next compare $C$ with a quasi-isomorphic source $L$ under $Q$.
\Cref{subsec:normal-finite-sources} applies this comparison to $L=L_n$.
For the same $q\colon A\to Q$, consider a commutative diagram of
dg $k$-algebras
\[
\begin{tikzcd}[column sep=large,row sep=large]
 A\arrow[r,"q"]&Q\arrow[r,"j"]\arrow[dr]
   &C\arrow[d,"\phi","\sim"']\\
 &&L,
\end{tikzcd}
\]
where $\phi$ is a quasi-isomorphism.
Write $\sigma_C$ for the automorphism of $C$ constructed in
\cref{lem:twisted-Koszul-dg-algebra}, and suppose that $L$
has a dg $k$-algebra automorphism $\sigma_L$ satisfying
\[
 \phi\sigma_C=\sigma_L\phi.
\]
Put $G_L=\Res_{Q\to L}$ and $F_L=i_*G_L$.
As recalled in \cref{subsec:source-comparisons}, $\phi$ and
$\phi^{\e}$ induce restriction equivalences
\[
\begin{aligned}
 \Phi\coloneqq \Res_\phi&\colon
       \D(L)\xrightarrow{\sim}\D(C),\\
 \Psi\coloneqq \Res_{\phi^{\e}}&\colon
       \D(L^{\e})\xrightarrow{\sim}\D(C^{\e}),
\end{aligned}
\qquad \phi^{\e}=\phi^{\op}\otimes_k\phi.
\]
We also write $\phi$ for the induced bimodule maps.

\Needspace{12\baselineskip}
\begin{corollary}
\label{prop:normal-source-transport}
Let $\phi\colon C\to L$ be the equivariant quasi-isomorphism
under $Q$ above.
\begin{enumerate}[label=\textup{(\arabic*)}]
\item For $S=A,Q$, there is an isomorphism of distinguished
triangles in $\D(C^{\e})$:
\[
\begin{tikzcd}[column sep=large,row sep=large]
 {}_{\sigma_C}C[n+1]\arrow[r]\arrow[d,"{\phi[n+1]}"',"\sim"]
   &C\Lotimes_S C\arrow[r,"\mu_{C/S}"]
     \arrow[d,"\phi\Lotimes_S\phi"',"\sim"]
   &C\arrow[r]\arrow[d,"\phi"',"\sim"]&{}\\
 \Psi({}_{\sigma_L}L[n+1])\arrow[r]
   &\Psi(L\Lotimes_S L)\arrow[r,"\Psi(\mu_{L/S})"']
   &\Psi(L)\arrow[r]&{}.
\end{tikzcd}
\]
\item For $H=F,G$,
\[
 \Tw_{H_L}\simeq\Tw_{H_C},\qquad
 \Phi\Cotw_{H_L}\simeq\Cotw_{H_C}\Phi.
\]
Restriction $G_L$ is spherical, and
\[
 F_L\text{ is spherical}\quad\Longleftrightarrow\quad
 F_C\text{ is spherical}.
\]
\end{enumerate}
\end{corollary}

\begin{proof}
For \textup{(1)}, $\phi$ is a quasi-isomorphism under $S$,
so derived tensor gives the isomorphism
\[
 \phi\Lotimes_S\phi\colon
 C\Lotimes_S C\xrightarrow{\sim}\Psi(L\Lotimes_S L).
\]
Since $\phi$ is an algebra map, the multiplication square
commutes:
\[
 \Psi(\mu_{L/S})\circ(\phi\Lotimes_S\phi)
   =\phi\circ\mu_{C/S}.
\]
The identity $\phi\sigma_C=\sigma_L\phi$ gives a dg
$C$-bimodule map
\[
 \phi\colon {}_{\sigma_C}C\xrightarrow{\sim}
   \Psi({}_{\sigma_L}L),
\]
since, for homogeneous $a,b,c\in C$,
\begin{align*}
 \phi\bigl(\sigma_C(a)cb\bigr)
 &=\phi\bigl(\sigma_C(a)\bigr)\phi(c)\phi(b)\\
 &=\sigma_L\bigl(\phi(a)\bigr)\phi(c)\phi(b).
   \tag{by $\phi\sigma_C=\sigma_L\phi$}
\end{align*}
Its underlying map of complexes is the quasi-isomorphism $\phi$.
Taking fibres of the multiplication square, and using
\cref{prop:normal-Koszul-kernels}(1) for $S=Q$ or
\cref{prop:ambient-normal-kernels}(1) for $S=A$, identifies
the restriction of the fibre of $\mu_{L/S}$ with
${}_{\sigma_C}C[n+1]$.
Using the twisted-bimodule isomorphism and the equivalence
$\Psi$, choose the identification of the fibre of $\mu_{L/S}$
with ${}_{\sigma_L}L[n+1]$ so that its induced comparison,
after restriction, is $\phi[n+1]$.
This gives the displayed isomorphism of triangles;
the lower row is the restriction of the fibre triangle of
$\mu_{L/S}$.

For \textup{(2)}, $H_L=H_C\Phi$ for $H=F,G$.
Apply \cref{lem:spherical-equivalence-transport} with source
equivalence $\Phi$ and identity target equivalence.
This gives the stated comparisons and preserves sphericality.
In particular, $G_L$ is spherical because $G_C$ is spherical by
\cref{prop:normal-Koszul-kernels}(2).
\end{proof}

\subsection{Normal presentations of finite truncations}
\label{subsec:normal-finite-sources}

\begin{setup}\label{setup:normal-period}
Throughout this subsection, retain \cref{setup:finite-truncations}
and the restriction functors of \cref{subsec:truncation-functors}.
Fix a normal datum $(\sigma,\eta)$ of degree $-n$ as in
\cref{def:twisted-square-zero-Koszul-extension}, with $n\geq1$,
and let $C=C(Q,\sigma,\eta)$ be its normal Koszul extension.
Recall the truncation triangle
\[
 J_n=\tau_{\leq-n}Q\xrightarrow{j_n}Q
   \xrightarrow{\pi_n}L_n=\tau_{\geq1-n}Q
   \longrightarrow.
\]
Assume that left multiplication by $\eta$, as in
\cref{lem:twisted-Koszul-dg-algebra}(1), identifies the tail:
\begin{equation}\label{eq:strict-normal-period-map}
 m_\eta\colon {}_\sigma Q[n]\xrightarrow{\sim}J_n
       \quad\text{in }\D(Q^{\e}).
\end{equation}
We call such a datum a \emph{normal period of length $n$}.
\end{setup}

By functoriality of truncation, the dg algebra automorphism
$\sigma$ of $Q$ induces automorphisms of $L_{\ell n}$ for all
$\ell\geq1$, again denoted by $\sigma$, with
\[
 \pi_{\ell n}\sigma=\sigma\pi_{\ell n}.
\]
We construct normal Koszul presentations of the truncations
$L_{\ell n}$ by quasi-isomorphisms under $Q$.
These presentations compute $\Cotw_{\ell n}$ and $\Tw_{\ell n}^Q$.  When
$F_n\colon\D(L_n)\to\D(A)$ is spherical, the resulting
duality gives the Tor bound needed for the twist-power formula
of \cref{thm:truncation-kernel-products}.

\begin{proposition}
\label{prop:strict-two-sided-Koszul-realization}
For every $\ell\geq1$, the pair $(\sigma^\ell,\eta^\ell)$ is a
normal datum of degree $-\ell n$, and multiplication gives
\[
 m_{\eta^\ell}\colon {}_{\sigma^\ell}Q[\ell n]
       \xrightarrow{\sim}J_{\ell n}
       \quad\text{in }\D(Q^{\e}).
\]
The truncation map extends to an equivariant quasi-isomorphism
of dg $k$-algebras under $Q$,
\[
\begin{gathered}
 \phi_\ell\colon C_\ell=C(Q,\sigma^\ell,\eta^\ell)
       \xrightarrow{\sim}L_{\ell n},\\
 \phi_\ell(a+u_\ell b)=\pi_{\ell n}(a).
\end{gathered}
\]
Here $|u_\ell|=-\ell n-1$ and $du_\ell=\eta^\ell$.
Equivariance uses the automorphisms induced by $\sigma^\ell$
on $L_{\ell n}$ by truncation and on $C_\ell$ by
\textnormal{\cref{lem:twisted-Koszul-dg-algebra}}.
For $\ell=1$, write $C_1=C$ and
$\phi_1=\phi_\eta$.
\end{proposition}

\begin{proof}
First take $\ell=1$.  Since $\pi_n(\eta)=0$, the assignments
$a\mapsto\pi_n(a)$ for $a\in Q$ and $u\mapsto0$ preserve
the relations \eqref{eq:normal-Koszul-multiplication} and satisfy
\[
 \phi_\eta(du)=\pi_n(\eta)=0=d\phi_\eta(u).
\]
They therefore define a dg $k$-algebra map under $Q$.
It is equivariant because $\pi_n\sigma=\sigma\pi_n$ on $Q$
and both $\phi_\eta\sigma$ and $\sigma\phi_\eta$ kill $u$.

The cone description of \cref{lem:twisted-Koszul-dg-algebra}(2)
and the truncation triangle \eqref{eq:quotient-tail-notation}
give a comparison
\[
\begin{gathered}
 C\cong\Cone(j_nm_\eta)\longrightarrow\Cone(j_n)
       \xrightarrow{\sim}L_n,\\
 a+ub\longmapsto a+s^{-1}(\eta b)\longmapsto\pi_n(a).
\end{gathered}
\]
Thus its composite is the specified map $\phi_\eta$, and we
obtain the following morphism of distinguished triangles in
$\D(Q^{\e})$:
\[
\begin{tikzcd}[column sep=large,row sep=large]
 {}_\sigma Q[n]\arrow[r,"{j_nm_\eta}"]
   \arrow[d,"m_\eta"',"\sim"]
   &Q\arrow[r,"j"]\arrow[d,equal]
   &C\arrow[r]\arrow[d,"\phi_\eta"]&{}\\
 J_n\arrow[r,"j_n"']&Q\arrow[r,"\pi_n"']&L_n\arrow[r]&{}.
\end{tikzcd}
\]
The first two vertical maps are isomorphisms, so $\phi_\eta$
is a quasi-isomorphism.

For general $\ell$, the powers $\eta^\ell$ are closed, and
\eqref{eq:normal-datum} gives, for homogeneous $a\in Q$,
\[
 a\eta^\ell=(-1)^{\ell n|a|}\eta^\ell\sigma^\ell(a),\qquad
 \sigma^\ell(\eta^\ell)=(-1)^{\ell^2n}\eta^\ell
       =(-1)^{\ell n}\eta^\ell.
\]
Thus $(\sigma^\ell,\eta^\ell)$ is a normal datum of degree
$-\ell n$.  By \cref{lem:twisted-Koszul-dg-algebra}(1),
multiplication therefore defines
\[
 m_{\eta^\ell}\colon {}_{\sigma^\ell}Q[\ell n]
       \longrightarrow J_{\ell n}.
\]
The cohomology map of $m_{\eta^\ell}$ in degree $j-\ell n$,
for $j\leq0$, is the composite
\[
 H^j(Q)\xrightarrow{[\eta]\cdot-}H^{j-n}(Q)
   \longrightarrow\cdots
   \xrightarrow{[\eta]\cdot-}H^{j-\ell n}(Q).
\]
Taking cohomology in \eqref{eq:strict-normal-period-map}
shows that each arrow is an isomorphism.
Both sides of $m_{\eta^\ell}$ have zero cohomology above
degree $-\ell n$, so $m_{\eta^\ell}$ is a quasi-isomorphism.
Applying the preceding cone argument to
$(\sigma^\ell,\eta^\ell)$ gives $\phi_\ell$ and its equivariance.
\end{proof}

Recall the restriction functors of \cref{subsec:truncation-functors},
\[
\begin{aligned}
 G_n&=\Res_{\pi_n}\colon
       \D(L_n)\longrightarrow\D(Q),\\
 F_n&=i_*G_n=\Res_{\pi_nq}\colon
       \D(L_n)\longrightarrow\D(A),
\end{aligned}
\]
and the notation
\[
 \Tw_n^Q=\Tw_{G_n},\qquad
 \Tw_n^A=\Tw_{F_n},\qquad
 \Cotw_n=\Cotw_{G_n}\simeq\Cotw_{F_n}.
\]

\Needspace{10\baselineskip}
\begin{corollary}[Finite sources from normal periods]
\label{cor:normal-finite-sources}
Assume \cref{setup:normal-period}.
\begin{enumerate}[label=\textup{(\arabic*)}]
\item The restriction $G_n$ is spherical, and
its source kernel is
\[
 U_n\coloneqq \Cone(L_n\Lotimes_Q L_n\xrightarrow{\mu}L_n)
       \simeq{}_\sigma L_n[n+2]
       \quad\text{in }\D(L_n^{\e}).
\]
The common cotwist and the twists satisfy
\[
 \Cotw_n\simeq\sigma^*[-n-2],\qquad
 \Tw_n^Q\simeq\sigma^*[-n],\qquad
 \Tw_n^Ai_*\simeq i_*\sigma^*[-n].
\]
\item The restriction $F_n\colon\D(L_n)\to\D(A)$ satisfies
\[
 F_n\text{ is spherical}
 \quad\Longleftrightarrow\quad
 (L_n)_A\in\per(A)\ \text{and}\ \RHom_A(L_n,eA)\simeq0.
\]
\item Under the equivalent conditions in \textup{(2)},
\[
 \Toramp_{A^{\op}}(L_n)\subseteq[-n-1,0],\qquad
 \Toramp_{A^{\op}}(I_n)\subseteq[-n,0].
\]
\end{enumerate}
\end{corollary}

\begin{proof}
For \textup{(1)}, the equivariant quasi-isomorphism
$\phi_\eta\colon C\to L_n$ of
\cref{prop:strict-two-sided-Koszul-realization} gives
\[
 G_n=G_C\Res_{\phi_\eta}.
\]
By \cref{prop:normal-source-transport}, it transfers
sphericality from $G_C$ to $G_n$ and gives
\[
 U_n\simeq{}_\sigma L_n[n+2],\qquad
 \Tw_n^Q\simeq\Tw_{G_C}\simeq\sigma^*[-n].
\]
The common-cotwist comparison of
\cref{prop:homological-epimorphism-comparison}, together with
\cref{prop:ring-morphism-formulas} and
\eqref{eq:twisted-regular-Hom}, gives
\[
 \Cotw_n\simeq\RHom_{L_n}(U_n,-)
       \simeq\sigma^*[-n-2].
\]
The twist comparison of
\cref{prop:homological-epimorphism-comparison} gives
$\Tw_n^Ai_*\simeq i_*\Tw_n^Q\simeq i_*\sigma^*[-n]$.

For \textup{(2)}, apply
\cref{thm:quotient-spherical-criterion} to $A\to L_n$,
using the sphericality of $G_n$ just proved.

For \textup{(3)}, evaluate the spherical comparison
$\alpha_{F_n}$ of \cref{thm:AL-two-out-of-four}(4)
at $A$, as in the proof of \cref{prop:ambient-normal-kernels}(2).
The common cotwist, part~\textup{(1)},
\cref{prop:ring-morphism-formulas} and
\cref{prop:twisted-regular-Hom} give
\[
\begin{aligned}
 L_n^\vee\coloneqq \RHom_A(L_n,A)
 &\xrightarrow[\alpha_{F_n}(A)]{\sim}
       \RHom_{L_n}(U_n,{}_A L_n)[1]\\
 &\simeq{}_A(L_n)_\sigma[-n-1]
       \quad\text{in }\D(A^{\op}\otimes_kL_n).
\end{aligned}
\]
The comparison retains the left $A$-action by the extra-action
statement of \cref{prop:ring-morphism-formulas}.
The left $A$-action on $L_n$ is induced by $\pi_nq$; only its
right $L_n$-action is twisted by $\sigma$.
Forgetting the right $L_n$-action therefore gives
\[
 L_n^\vee\simeq{}_A L_n[-n-1]
       \quad\text{in }\D(A^{\op}).
\]

Let $M$ be a right $H^0(A)$-module in degree zero.
Since $(L_n)_A\in\per(A)$ by \textup{(2)},
\cref{lem:perfect-bimodule-duality}, applied with $E=L_n$, gives
\[
\begin{aligned}
 M\Lotimes_AL_n
 &\simeq(M\Lotimes_AL_n^\vee)[n+1]\\
 &\simeq\RHom_A(L_n,M)[n+1]
       \quad\text{in }\D(k).
\end{aligned}
\]
For $j<0$, orthogonality for the standard $t$-structure gives
\[
 H^j\RHom_A(L_n,M)
   \simeq\Hom_{\D(A)}(L_n,M[j])=0,
\]
since $L_n\in\D^{\leq0}(A)$ and $M[j]\in\D^{\geq1}(A)$.
Thus $M\Lotimes_AL_n\in\D^{\geq-n-1}(k)$.
The tensor upper bound of
\cref{subsec:truncations-tor-amplitude} gives
$M\Lotimes_AL_n\in\D^{\leq0}(k)$, proving the first Tor bound.
Tensoring the fibre triangle on the left with $M$ gives
\[
 M\Lotimes_AI_n\longrightarrow M\longrightarrow
 M\Lotimes_AL_n\longrightarrow.
\]
Its cohomology sequence contains
\[
 H^{i-1}(M)\longrightarrow H^{i-1}(M\Lotimes_AL_n)
 \longrightarrow H^i(M\Lotimes_AI_n)\longrightarrow H^i(M).
\]
Both outside terms vanish for $i<-n$, so the first Tor bound gives
\[
 H^i(M\Lotimes_AI_n)\simeq H^{i-1}(M\Lotimes_AL_n)=0
       \qquad(i<-n).
\]
Since $I_n\in\D^{\leq0}$ by \cref{prop:truncation-kernel},
the same upper bound gives $M\Lotimes_AI_n\in\D^{\leq0}(k)$.
This proves the second Tor bound.
\end{proof}

\begin{remark}
\label{rem:normal-period-multiple-actions}
Apply \cref{cor:normal-finite-sources}(1) to the normal datum
$(\sigma^\ell,\eta^\ell)$ supplied by
\cref{prop:strict-two-sided-Koszul-realization}.
For every $\ell\geq1$, the restriction $G_{\ell n}$ is
spherical, and
\[
\begin{gathered}
 \Tw_{\ell n}^Q\simeq(\sigma^\ell)^*[-\ell n],\qquad
 \Cotw_{\ell n}\simeq(\sigma^\ell)^*[-\ell n-2],\\
 \Tw_{\ell n}^Ai_*\simeq i_*(\sigma^\ell)^*[-\ell n].
\end{gathered}
\]
\end{remark}

For fixed dg algebra maps
\[
 A\xrightarrow{q}Q\xrightarrow{\pi_n}L_n,
\]
the restriction functors $G_n$ and $F_n$, and hence their
twists and cotwists, are fixed.
By \cref{prop:normal-source-transport}(2), the normal presentations
of \cref{prop:strict-two-sided-Koszul-realization} identify the
twists and cotwists of the normal models with
$\Tw_n^Q,\Tw_n^A$ and $\Cotw_n$.
In particular, \cref{cor:normal-finite-sources}(1) gives
\[
\begin{aligned}
 \sigma^*&\simeq\Tw_n^Q[n]
       &&\text{on }\D(Q),\\
 \sigma^*&\simeq\Cotw_n[n+2]
       &&\text{on }\D(L_n).
\end{aligned}
\]
Thus the restriction autoequivalences $\sigma^*$ on $\D(Q)$ and
$\D(L_n)$ are independent, up to natural isomorphism, of the
chosen normal presentation.

\Needspace{8\baselineskip}
The Tor bound in \cref{cor:normal-finite-sources}(3) now
identifies the finite sources for all positive powers of a
spherical twist.

\begin{corollary}
\label{cor:normal-period-multiples}
Suppose that $F_n$ is spherical.  Then $F_{\ell n}$ is
spherical for every $\ell\geq1$, and
\[
 I_n^{\otimes_A^{\mathbf L}\ell}\simeq I_{\ell n}
       \quad\text{in }\D(A^\e),\qquad
 \Tw_{\ell n}^A\simeq(\Tw_n^A)^\ell.
\]
\end{corollary}

\begin{proof}
By \cref{cor:normal-finite-sources}(3),
\[
 \Toramp_{A^{\op}}(I_n)\subseteq[-n,0].
\]
Applying \cref{thm:truncation-kernel-products}(2) gives the
kernel and twist powers and the sphericality of every
$F_{\ell n}$.
\end{proof}

\section{Examples from surface and threefold contractions}
\label{sec:formal-models}
\label{sec:geometric-examples}

We apply the finite-source criteria to surface and threefold
contractions.  For Du Val NCCRs, the tilting ideal $AeA$ supplies
the Tor bound that makes $L_r$ a spherical source for the $r$-th
power of the ordinary twist (\cref{cor:Du-Val-sources}).
For threefolds, the hypersurface two-period gives the sources
$L_{2r}$ (\cref{prop:threefold-finite-sources}).
The explicit one-periods of $uv=x^2$ and the middle resolution
of $uv=x^2y$ also give every $L_r$; their normal automorphisms
determine the cotwists and the twist action on the vertex simples
(\cref{subsec:example-one-period,subsec:example-middle}).
The outer resolution illustrates a finite derived source $L_2$
with nonzero negative cohomology (\cref{subsec:example-outer}).

\subsection{Common setup and geometric interpretation}
\label{subsec:examples-common}

\begin{setup}\label{setup:contraction-examples}
For the contraction examples in this section, let $k=\mathbb C$
and let $R$ be a complete local noetherian normal Gorenstein
$k$-algebra of dimension two or three, with maximal ideal
$\mathfrak m$ and residue field $k$.  Suppose that
\[
 V=R\oplus M_1\oplus\cdots\oplus M_m,\qquad
 A=\End_R(V)
\]
is an NCCR, where $V$ is basic and maximal Cohen--Macaulay and
the $M_i$ are its nonfree indecomposable summands.
Let $e$ select $R$, and retain the derived quotient and finite
sources of \cref{setup:finite-truncations},
\[
 eAe=R,\qquad q\colon A\longrightarrow Q=A/^{\mathbf L}AeA,
 \qquad L_r=\tau_{\geq1-r}Q.
\]
We transport the structure maps and restriction functors along
changes of dg model as in \cref{subsec:source-comparisons}.
\end{setup}

The McKay correspondence and the constructions of maximal
modifying modules cited below verify these hypotheses in the
concrete examples.  Recall the restriction
functors and notation of \cref{subsec:truncation-functors},
\[
\begin{aligned}
 G_r&=\Res_{\pi_r}\colon\D(L_r)\longrightarrow\D(Q),\\
 F_r&=i_*G_r=\Res_{\pi_rq}\colon
       \D(L_r)\longrightarrow\D(A),\\
 \Tw_r^Q&=\Tw_{G_r},\qquad
 \Tw_r^A=\Tw_{F_r},\qquad
 \Cotw_r=\Cotw_{G_r}\simeq\Cotw_{F_r}.
\end{aligned}
\]
We first verify the two conditions needed to apply
\cref{cor:normal-finite-sources}(2) under
\cref{setup:contraction-examples}.
Put $I=Ae\Lotimes_ReA$.  Since $R$ is noetherian and $Ae,eA$
are finitely generated over $R$, the modules
\[
 H^{-j}(I)\simeq\Tor_j^R(Ae,eA)\qquad(j\geq0)
\]
are finitely generated over $R$, hence over $A$.
By \cref{cor:ordinary-truncation-kernels},
\[
 I_1=AeA,\qquad I_r\simeq\tau_{\geq2-r}I\quad(r\geq2).
\]
Thus each $I_r$ has bounded, finitely generated $A$-cohomology.
The algebra $A$ is noetherian and has finite global dimension,
so $I_r\in\per(A)$.  The fibre triangle
\[
 I_r\longrightarrow A\longrightarrow L_r\longrightarrow
\]
then gives $(L_r)_A\in\per(A)$ for every $r\geq1$.

Since $R$ is Gorenstein and $V$ is maximal Cohen--Macaulay,
$\Ext_R^j(V,R)=0$ for $j>0$, as in
\cite[proof of Lemma~2.16]{IyamaWemyssAR}.  Therefore
\[
 eA=\Hom_R(V,R)\xrightarrow{\sim}\RHom_R(V,R)
       =\RHom_R(Ae,R)
       \quad\text{in }\D(R^{\op}\otimes_k A).
\]
The corner duality of \cref{lem:corner-duality} gives
\[
 \RHom_A(L_r,eA)\simeq0\qquad(r\geq1).
\]
Consequently, if $(\sigma,\eta)$ is a normal datum of degree
$-n$ in the sense of
\cref{def:twisted-square-zero-Koszul-extension}, and its multiplication
map is the tail isomorphism of \eqref{eq:strict-normal-period-map},
then $F_n$ is spherical by
\cref{cor:normal-finite-sources}(2).
The cotwist $\Cotw_n$, the composite $\Tw_n^Ai_*$ and
all powers $(\Tw_n^A)^\ell$ are described in
\cref{rem:normal-period-multiple-actions,cor:normal-period-multiples}.

Write
\[
 \Lambda=A/AeA=H^0(Q)=L_1
\]
for the classical contraction algebra, and let $S_i$ be the simple
right $A$-module corresponding to $M_i$.
Since $S_ie=0$, the ideal $AeA$ annihilates $S_i$, so it is naturally
a $\Lambda$-module.  Restriction along
\[
 Q\longrightarrow L_r\longrightarrow\Lambda
\]
also regards $S_i$ as a module over $Q$ and over every $L_r$.
A dg automorphism $\sigma$ of $Q$ induces automorphisms of $L_r$
and $\Lambda$ by truncation.  Algebra automorphisms preserve the
Jacobson radical, so it also induces an automorphism of
$\Lambda/\operatorname{rad}\Lambda$.
We denote these induced automorphisms by $\sigma$ as well.
Let $e_i\in A$ be the idempotent projecting $V$ onto $M_i$.
We use the same notation for its images in $\Lambda$ and
$\Lambda/\operatorname{rad}\Lambda$.
Let $\tau$ be the vertex permutation determined by
\[
 \sigma(e_i)=e_{\tau(i)}
       \quad\text{in }\Lambda/\operatorname{rad}\Lambda.
\]
The $\Lambda$-action on $S_i$ factors through
$\Lambda/\operatorname{rad}\Lambda$, since
$S_i\operatorname{rad}\Lambda=0$.  Restriction along $\sigma$
therefore gives
\[
 (\sigma^*S_i)e_j=S_i\sigma(e_j)=S_ie_{\tau(j)}
 =\begin{cases}
 S_i,&j=\tau^{-1}(i),\\
 0,&j\ne\tau^{-1}(i).
 \end{cases}
\]
Hence $\sigma^*S_i\simeq S_{\tau^{-1}(i)}$.
For a normal datum satisfying \eqref{eq:strict-normal-period-map},
\cref{cor:normal-finite-sources}(1) therefore gives
\[
 \Tw_n^Ai_*\simeq i_*\sigma^*[-n],\qquad
 \Tw_n^A(S_i)\simeq S_{\tau^{-1}(i)}[-n].
\]
For ordinary contraction sources, Godinho relates periodic
suspension to permutations of indecomposable summands
\cite[Sections~4.3--4.4]{GodinhoTwist}.
Her sphericality theorem and cotwist formula
\cite[Theorem~5.13]{GodinhoTwist}, together with
\eqref{eq:twist-cotwist-image}, give the corresponding shifted
action on vertex simples under those hypotheses.
Here the normal datum also determines the twist action on the
whole category $\D(Q)$.

In the examples below, let $f\colon\scrX\to\Spec R$ denote
the specified crepant resolution.  Its fibres have dimension at most
one; in the Du Val case, $f$ is the minimal resolution.
Choose the compatible tilting bundle $\mathcal T_{\scrX}$ as in
\cref{subsec:geometric-realization}, with
\[
 f_*\mathcal T_{\scrX}\simeq V,\qquad
 \End_{\scrX}(\mathcal T_{\scrX})\simeq A,
 \qquad
 \Phi_{\scrX}=\RHom_{\scrX}(\mathcal T_{\scrX},-).
\]
For the tilting construction see
\cite[Theorem~A and Section~3.5]{VanDenBerghFlops}, and for its
relation to the modifying modules in dimension three see
\cite[Theorem~4.10 and Corollary~4.14]{IyamaWemyssHMMP}.
The exceptional curves $C_i$ over the closed point $\mathfrak m$
correspond to the summands $M_i$ and their vertex
simples $S_i$; see \cite{ArtinVerdier} in the surface case and
\cite[Section~3.5]{VanDenBerghFlops} for the tilting-bundle description.
We choose the tilting convention of
\cite[Section~3.2 and proof of Proposition~3.6]{DonovanWemyssEnhancements},
for which
\[
 \mathcal S_i\coloneqq \mathcal O_{C_i}(-1),\qquad
 \Phi_{\scrX}(\mathcal S_i)\simeq S_i.
\]
For the corresponding simple objects, see also
\cite[3.5.8]{VanDenBerghFlops}.

Retain $\mathcal N=\ker\Rf_*$ and
$\iota\colon\mathcal N\hookrightarrow\D(\scrX)$ from
\cref{prop:geometric-recollement}, and put
\[
 \mathcal F_r=\Phi_{\scrX}^{-1}F_r,\qquad
 \mathcal G_r=\Phi_{\mathcal N}^{-1}G_r,
 \qquad\mathcal F_r\simeq\iota\mathcal G_r.
\]
By \cref{lem:spherical-equivalence-transport,prop:geometric-recollement},
\[
 \Phi_{\scrX}\Tw_{\mathcal F_r}\simeq\Tw_r^A\Phi_{\scrX},\qquad
 \Cotw_{\mathcal F_r}\simeq\Cotw_r,\qquad
 \Tw_{\mathcal F_r}\iota\simeq\iota\Tw_{\mathcal G_r}.
\]
The remaining recollement comparisons are those of
\cref{prop:geometric-recollement}.
Sphericality and twist-power statements therefore transport to
$\D(\scrX)$, with the same source $\D(L_r)$.
For a normal datum satisfying \eqref{eq:strict-normal-period-map}, the
action of $\Tw_{\mathcal G_n}$ on $\mathcal N$ and the action of
$\Tw_{\mathcal F_n}$ on the curve sheaves are given by
\[
 \Phi_{\mathcal N}\Tw_{\mathcal G_n}
       \simeq\sigma^*[-n]\Phi_{\mathcal N},\qquad
 \Tw_{\mathcal F_n}(\mathcal S_i)
       \simeq\mathcal S_{\tau^{-1}(i)}[-n].
\]

\begin{remark}
\label{rem:one-step-mutation-comparison}
Put $M=\bigoplus_iM_i$ and suppose that its minimal syzygy satisfies
$\Omega_RM\simeq M$.  Its minimal free presentation then has the form
\[
 0\longrightarrow M\longrightarrow R^{\oplus t}
   \longrightarrow M\longrightarrow0.
\]
The approximation description of mutation
\cite[Proposition~A.1]{IyamaWemyssHMMP} shows that mutating all
nonfree summands of $V$ returns $V$, with the free summand fixed.
The tilting module defining this mutation equivalence is
$I_1=AeA$, which is tilting on both sides with projective
dimension at most one
\cite[Theorem~2.21, Lemma~2.20 and proof of
Corollary~A.5]{IyamaWemyssHMMP}.
The endomorphism-ring comparison is induced by natural left
multiplication, so the resulting bimodule is $I_1$ with its natural
$A$-actions
\cite[Lemma~6.1]{DonovanWemyssNCDef}.
In particular,
\[
 A\xrightarrow{\sim}\RHom_A(I_1,I_1),\qquad
 I_1\text{ is invertible in }\D(A^{\e}).
\]
After identifying the returned generator with $V$, the mutation
equivalence of \cite[equation~\textup{(2.L)}]{IyamaWemyssHMMP} is
\[
 \RHom_A(I_1,-)\simeq\Tw_1^A
\]
by \cref{prop:ring-morphism-formulas,cor:ordinary-truncation-kernels}.
These mutation results apply in dimension $d\geq2$, including
the Du Val surfaces below.
\end{remark}

Quiver presentations in this section use completed path algebras.
We compose paths as functions, so for $a\colon1\to2$ and
$b\colon2\to1$, the product $ba$ is the oriented $2$-cycle
starting at vertex~$1$.

\subsection{Du Val singularities and powers of surface twists}
\label{subsec:example-Du-Val}

Let $R$ in \cref{setup:contraction-examples} be a Du Val singularity
of Dynkin type $\Delta$, and take
\[
 V=R\oplus M_1\oplus\cdots\oplus M_m,\qquad A=\End_R(V),
\]
where the $M_i$ represent all nonfree indecomposable
Cohen--Macaulay $R$-modules.  They correspond to the exceptional
curves of the minimal resolution \cite{ArtinVerdier}.
The McKay presentation identifies $A$ with the arrow-ideal
completion of the preprojective algebra of the extended Dynkin
diagram $\widetilde\Delta$.  Its extending vertex corresponds
to the summand $R$.  In particular, $\operatorname{gl.dim}A=2$
\cite{ReitenVanDenBerghOrders}, and
\[
 \Lambda=L_1=A/AeA\simeq\Pi(\Delta),
\]
the Dynkin preprojective algebra
\cite{GelfandPonomarev,ReitenVanDenBerghOrders}.

The higher sources are described by the derived preprojective
algebra; see \cite{GinzburgCalabiYau} for the construction and
\cite[Section~7.2]{KalckYangI} for its
identification with the dg Auslander model.
Choose an orientation of $\Delta$.  Its graded-completed derived
preprojective algebra $\Pi_{\mathrm{dg}}(\Delta)$ is obtained by
adjoining a reverse arrow $a^*$ to every arrow $a$, and a loop
$t_i$ at every vertex, with
\[
\begin{gathered}
 |a|=|a^*|=0,\qquad |t_i|=-1,\\
 d(a)=d(a^*)=0,\qquad
 d(t_i)=e_i\sum_a(aa^*-a^*a)e_i.
\end{gathered}
\]
With the graded completion convention of
\cite[Section~2.6]{KalckYangI}, the dg Auslander calculation
\cite[Definition~5.3, proof of Theorem~5.5 and Appendix~A.7]{KalckYangI}
gives
\[
 Q\simeq\Pi_{\mathrm{dg}}(\Delta),\qquad
 L_r\simeq\tau_{\geq1-r}\Pi_{\mathrm{dg}}(\Delta)
       \quad(r\geq1).
\]

With the source maps transported along these comparisons, the
truncations provide spherical sources for all positive powers of
the ordinary twist.

\begin{corollary}
\label{cor:Du-Val-sources}
The ordinary fibre is $I_1=AeA$.
For every $r\geq1$, restriction
$F_r\colon\D(L_r)\to\D(A)$ is spherical and
\[
 I_r\simeq I_1^{\otimes_A^{\mathbf L}r}
       \text{ in }\D(A^\e),\qquad
 \Tw_r^A\simeq(\Tw_1^A)^r.
\]
Here $\Tw_r^A\simeq\RHom_A(I_r,-)$, and $\Tw_1^A$ is the
mutation equivalence at the full nonfree summand described in
\textnormal{\cref{rem:one-step-mutation-comparison}}.
\end{corollary}

\begin{proof}
We have $I_1=AeA$ by \cref{cor:ordinary-truncation-kernels}.
For a Du Val singularity, minimal syzygy permutes its nonfree
indecomposable Cohen--Macaulay modules.  Hence
$\Omega_RM\simeq M$ for $M=\bigoplus_iM_i$.
By \cref{rem:one-step-mutation-comparison}, $I_1$ is a two-sided
tilting ideal with its natural bimodule structure, and
\[
 I_1\text{ is invertible in }\D(A^\e),\qquad
 \Toramp_A(I_1)\subseteq[-1,0].
\]
The first property makes $F_1$ spherical by
\cref{thm:spherical-restriction-criterion}.
The Tor bound allows us to apply
\cref{thm:truncation-kernel-products}(2) with $n=1$, giving
the kernel powers, twist powers and sphericality of every
$F_r$.  The formula for $\Tw_r^A$ is
\cref{prop:ring-morphism-formulas}(1).
\end{proof}

For $\Delta=A_1$, the dg preprojective model specialises to
\[
 Q\simeq\mathbb C[\eta],\qquad
 L_r\simeq\mathbb C[\eta]/(\eta^r),\qquad
 |\eta|=-1,\quad d\eta=0.
\]
Here $\mathbb C[\eta]$ is the graded associative algebra on the
single generator $\eta$.
The degree $-1$ normal-datum condition requires
$\sigma(\eta)=-\eta$, which determines a dg algebra automorphism
of this model.  For a homogeneous $b=c\eta^j$,
\[
 (-1)^{|b|}\eta\sigma(b)=(-1)^{2j}c\eta^{j+1}=b\eta.
\]
Thus $(\sigma,\eta)$ is a normal datum.
By \cref{lem:twisted-Koszul-dg-algebra}(1), multiplication defines
a morphism of dg $Q$-bimodules
\[
 m_\eta\colon{}_{\sigma}Q[1]\longrightarrow J_1=\eta Q,
 \qquad s^{-1}\eta^j\longmapsto\eta^{j+1}.
\]
Its underlying graded map is bijective, so $m_\eta$ is a dg
bimodule isomorphism.  The formulas of
\cref{cor:normal-finite-sources,rem:normal-period-multiple-actions}
give
\[
 \Cotw_r\simeq(\sigma^r)^*[-r-2]\qquad(r\geq1),
\]
where $\sigma$ also denotes the induced automorphism of $L_r$.

Here $L_1=\mathbb C$.  Write
$\mathcal S_1=\mathcal O_C(-1)$ for the sheaf on the exceptional
curve $C$ corresponding to the vertex simple $S_1$.
Then $F_1(\mathbb C)=S_1$ and
$\Phi_{\scrX}(\mathcal S_1)\simeq S_1$.
The object $\mathcal S_1$ is $2$-spherical, and
$\Tw_{\mathcal F_1}\simeq T_{\mathcal S_1}$ is its Seidel--Thomas
twist on the minimal resolution \cite{SeidelThomas}.
The preceding corollary and the trivial action of
$\sigma$ on $L_1=\mathbb C$ give
\[
 \Tw_{\mathcal F_r}\simeq(\Tw_{\mathcal F_1})^r,\qquad
 \Tw_r^A(S_1)\simeq S_1[-r],\qquad
 \Tw_{\mathcal F_r}(\mathcal S_1)\simeq\mathcal S_1[-r].
\]
Thus the finite sources $L_r\simeq\mathbb C[\eta]/(\eta^r)$
realise every positive power of this classical twist as the
twist of the spherical restriction $\mathcal F_r$.

\subsection{Hypersurface periods and finite sources}
\label{subsec:threefold-models}

We first work under the following local hypersurface hypotheses.
Let $S$ be a complete regular local
$\mathbb C$-algebra with residue field $\mathbb C$, let $w\in S$
be a nonzero nonunit, and suppose that $R=S/(w)$ is normal of
dimension two or three.  Let $M$ be a finitely generated maximal
Cohen--Macaulay $R$-module, and put
\[
 A=\End_R(R\oplus M),\qquad e=\id_R,\qquad
 Q=A/^{\mathbf L}AeA,\qquad L_r=\tau_{\geq1-r}Q.
\]
The NCCR hypothesis will enter in
\cref{prop:threefold-finite-sources}(2).

Choose a matrix factorisation $W$ representing $M$, with finitely
generated free $S$-modules and structure maps
\[
 W_0\xrightarrow{\delta_0}W_1\xrightarrow{\delta_1}W_0,
 \qquad
 \delta_1\delta_0=w\id_{W_0},\qquad
 \delta_0\delta_1=w\id_{W_1},
\]
such that $M\simeq\Coker\delta_1$, as in \cite{Eisenbud}.
We also use $W$ for the underlying $\mathbb Z/2$-graded module
$W_0\oplus W_1$.  Relative to this parity decomposition, its
odd $S$-linear structure map is
\[
 \delta_W=\begin{pmatrix}0&\delta_1\\\delta_0&0\end{pmatrix},
 \qquad \delta_W^2=w\id_W.
\]
Reduction modulo $w$ gives a two-periodic complex of free
$R$-modules.

We use the $\mathbb Z$-graded periodic unfolding of the
matrix-factorisation category of
\cite[Construction~2.7 and Notation~2.9]{BlancRobaloToenVezzosi}:
even and odd maps occur in every integer degree of the
corresponding parity.  Let $E$ be the resulting endomorphism
dg algebra of $W$,
\[
 E=\End_{\mathrm{MF}^{\mathrm{dg}}(S,w)}(W).
\]
Its homogeneous components consist of all $S$-linear maps of the
appropriate parity.  Relative to $W_0\oplus W_1$, they are
\[
\begin{aligned}
 E^{2j}
 &=\left\{\begin{pmatrix}a_0&0\\0&a_1\end{pmatrix}
       \,\middle|\,a_i\in\End_S(W_i)\right\},\\
 E^{2j+1}
 &=\left\{\begin{pmatrix}0&b_1\\b_0&0\end{pmatrix}
       \,\middle|\,b_i\in\Hom_S(W_i,W_{1-i})\right\}
       \qquad(j\in\mathbb Z).
\end{aligned}
\]
The integer degree is part of the data: the same matrix placed
in different degrees represents different homogeneous elements
of $E$.  Multiplication is composition, and the differential is
\[
 d_E(a)=\delta_Wa-(-1)^{|a|}a\delta_W.
\]
In particular, degree-zero closed maps commute with the structure
maps.  Since $\delta_W^2=w\id_W$ and $w$ is central,
\[
 d_E^2(a)=\delta_W^2a-a\delta_W^2=wa-aw=0.
\]

Write
\[
 \D_{\mathrm{sg}}(R)
   \coloneqq\D^b(\operatorname{mod}R)/\per(R)
\]
for the singularity category, where $\operatorname{mod}R$ denotes
the category of finitely generated right $R$-modules, and let
$\D_{\mathrm{sg}}^{\mathrm{dg}}(R)$ denote its dg quotient enhancement.
The enhanced matrix-factorisation comparison
\cite[Theorem~2.49]{BlancRobaloToenVezzosi} identifies $W$ with
$M=\Coker\delta_1$ in the dg singularity category.
Taking endomorphisms of these corresponding objects, and then
applying Booth's connective comparison
\cite[Theorem~6.4.6]{BoothSingularity}, gives
\begin{equation}\label{eq:threefold-periodic-model}
 E=\End_{\mathrm{MF}^{\mathrm{dg}}(S,w)}(W)
 \simeq\REnd_{\D_{\mathrm{sg}}^{\mathrm{dg}}(R)}(M),
 \qquad
 Q\simeq\tau_{\leq0}E.
\end{equation}
We compute in the model $Q=\tau_{\leq0}E$, transporting the source
structure and restriction functors along this comparison as in
\cref{subsec:source-comparisons}.
Booth's periodic construction
\cite[Definition~7.1.9 and Proposition~7.1.10]{BoothSingularity}
applies under the present hypersurface and maximal Cohen--Macaulay
hypotheses.

We now construct finite sources from a closed isomorphism of
matrix factorisations
\[
 \eta\colon W[n]\xrightarrow{\sim}W\qquad(n\geq1).
\]
In $E$, this is a closed homogeneous unit
$\eta\in Z^{-n}(E)$; its inverse is closed of degree $n$.
The following lemma converts this unit into a normal period.

\begin{lemma}
\label{lem:periodic-unit-tail}
The formula
\begin{equation}\label{eq:periodic-unit-automorphism}
 \sigma(a)=(-1)^{n|a|}\eta^{-1}a\eta
       \qquad(a\in E\text{ homogeneous})
\end{equation}
defines a dg automorphism of $E$ restricting to $Q$.
The pair $(\sigma,\eta)$ is a normal datum on $Q$, and multiplication
induces an isomorphism
\[
 m_\eta\colon{}_{\sigma}Q[n]\xrightarrow{\sim}J_n
       \quad\text{in }\D(Q^\e).
\]
\end{lemma}

\begin{proof}
The formula defines a graded algebra automorphism, and closedness
of $\eta$ and $\eta^{-1}$ gives
\[
\begin{aligned}
 d_E\sigma(a)
   &=(-1)^{n(|a|+1)}\eta^{-1}(d_Ea)\eta
     =\sigma(d_Ea),\\
 a\eta&=(-1)^{n|a|}\eta\sigma(a),\qquad
 \sigma(\eta)=(-1)^n\eta.
\end{aligned}
\]
Thus $\sigma$ restricts to a dg automorphism of $Q$, and
$(\sigma,\eta)$ satisfies
\cref{def:twisted-square-zero-Koszul-extension}.
Multiplication defines a dg $E$-bimodule isomorphism
\[
 m_\eta\colon{}_{\sigma}E[n]\xrightarrow{\sim}E,
 \qquad s^{-n}b\longmapsto\eta b.
\]
Right $E$-linearity is immediate.  As in the proof of
\cref{lem:twisted-Koszul-dg-algebra}(1), the shifted left action
and closedness of $\eta$ give, for homogeneous $a,b\in E$,
\[
\begin{aligned}
 m_\eta(a\cdot s^{-n}b)
   &=m_\eta\bigl((-1)^{n|a|}s^{-n}(\sigma(a)b)\bigr)\\
   &=(-1)^{n|a|}\eta\sigma(a)b
     =a\eta b=a\,m_\eta(s^{-n}b),\\
 d_E m_\eta(s^{-n}b)
   &=d_E(\eta b)=(-1)^n\eta\,d_Eb\\
   &=m_\eta\bigl((-1)^n s^{-n}(d_Eb)\bigr)
     =m_\eta d(s^{-n}b).
\end{aligned}
\]
Its inverse sends $c$ to $s^{-n}(\eta^{-1}c)$.
Restrict both actions to $Q$ and take canonical truncation to obtain
\begin{equation}\label{eq:periodic-unit-tail}
 {}_\sigma Q[n]
 =\tau_{\leq-n}({}_\sigma E[n])
 \xrightarrow[\tau_{\leq-n}(m_\eta)]{\sim}
 \tau_{\leq-n}E=J_n
 \quad\text{in }\D(Q^{\e}).
\end{equation}
Here the truncation boundary moves from $0$ to $-n$ under
$[n]$, according to \cref{subsec:perfect-bimodules}.
\end{proof}

For a general normal datum on $Q$, normality gives the morphism
$m_\eta$ and the tail isomorphism is an additional hypothesis.
In this model it follows automatically from the closed unit in
$E$, even though $\eta^{-1}\in E^n$ does not belong to $Q$.

For the standard two-period, take $n=2$.  The isomorphism
$\eta\colon W[2]\xrightarrow{\sim}W$ is the identity on the
repeated components and is represented by
\[
\begin{tikzcd}[column sep=large,row sep=large]
 W[2]\colon
   &W_0\arrow[r,"\delta_0"]\arrow[d,"\id"']
   &W_1\arrow[r,"\delta_1"]\arrow[d,"\id"']
   &W_0\arrow[d,"\id"]\\
 W\colon
   &W_0\arrow[r,"\delta_0"']
   &W_1\arrow[r,"\delta_1"']&W_0.
\end{tikzcd}
\]
It defines a homogeneous unit $\eta\in E^{-2}$ with inverse
in $E^2$.  The periodicity of the maps in $E$ gives
\[
 d_E\eta=0,\qquad \eta a=a\eta\quad(a\in E),\qquad
 \eta\eta^{-1}=\eta^{-1}\eta=1.
\]
Thus the standard two-period gives the case $n=2$ and
$\sigma=\id$ of the normal datum above.
The composite $Q[2]\xrightarrow{m_\eta}J_2\to Q$ represents the
Hochschild class of the bimodule period.  The construction and
bimodule interpretation follow
\cite[proof of Proposition~7.2.5 and Remark~7.2.13]{BoothSingularity};
these arguments use the hypersurface and maximal Cohen--Macaulay
hypotheses, without requiring isolatedness.
The standard two-period yields the following corollary.

\begin{corollary}
\label{prop:threefold-finite-sources}
Retain the preceding hypersurface assumptions.
\begin{enumerate}[label=\textup{(\arabic*)}]
\item The model
$Q=\tau_{\leq0}E$ has a normal datum $(\id_Q,\eta)$ with
\[
 m_\eta\colon Q[2]\xrightarrow{\sim}J_2
       \quad\text{in }\D(Q^{\e}).
\]
For every $r\geq1$, the restriction
$G_{2r}\colon\D(L_{2r})\to\D(Q)$ is spherical, and
\[
 \Cotw_{2r}\simeq[-2r-2],\qquad
 \Tw_{2r}^Q\simeq[-2r],\qquad
 \Tw_{2r}^Ai_*\simeq i_*[-2r].
\]
\item If $A$ is an NCCR, then every restriction
$F_{2r}\colon\D(L_{2r})\to\D(A)$ is spherical, and
\[
 I_{2r}\simeq I_2^{\otimes_A^{\mathbf L}r}
       \text{ in }\D(A^\e),\qquad
 \Tw_{2r}^A\simeq(\Tw_2^A)^r\qquad(r\geq1).
\]
\end{enumerate}
\end{corollary}

\begin{proof}
The standard two-period is central and closed, so
\eqref{eq:periodic-unit-tail} gives the stated normal datum and
bimodule isomorphism for $n=2$.
The normal presentations of
\cref{prop:strict-two-sided-Koszul-realization}, together with
\cref{cor:normal-finite-sources}(1) and
\cref{rem:normal-period-multiple-actions}, give \textup{(1)}.

If $A$ is an NCCR, the perfectness and corner-duality calculations
of \cref{subsec:examples-common} apply and give
\[
 (L_2)_A\in\per(A),\qquad \RHom_A(L_2,eA)\simeq0.
\]
Hence \cref{cor:normal-finite-sources}(2) makes $F_2$
spherical, and \cref{cor:normal-period-multiples} gives
\textup{(2)}.
\end{proof}

For the threefold examples below, take
\[
 S=\mathbb C[[u,v,x,y]],\qquad w=uv-h,\qquad R=S/(w),
 \qquad h=xy,\ x^2\ \text{or}\ x^2y.
\]
The cases $h=xy$ and $h=x^2$ have type $\mathrm{cA}_1$,
whereas $h=x^2y$ has type $\mathrm{cA}_2$.
For a complete local $\mathrm{cA}_n$ singularity
$uv=f_1\cdots f_m$ with irreducible factors,
\[
 R\text{ is isolated}
 \quad\Longleftrightarrow\quad
 (f_i)\ne(f_j)\text{ in }\mathbb C[[x,y]]
       \quad\text{for all }i\ne j
\]
by \cite[Theorem~5.15]{IyamaWemyssReduction}.
For $h=xy$, the singularity is the isolated node.  For
$h=x^2$ and $h=x^2y$, the reduced singular locus is
$V(u,v,x)\simeq\Spec\mathbb C[[y]]$ and has dimension one.
For each factor ordering below, the displayed module $V=R\oplus M$
gives an NCCR $A=\End_R(V)$: every factor satisfies
$f_i\notin(x,y)^2$.
The associated morphism $f\colon\scrX\to\Spec R$ is a crepant
resolution, and its tilting equivalence with $A$ is the one
used in \cref{subsec:examples-common}; see
\cite[Theorem~5.2 and Corollaries~5.3--5.4]{IyamaWemyssQFactorial}.
Thus \cref{prop:threefold-finite-sources}(2) gives sphericality
of every $F_{2r}$.
Part~\textup{(1)} and the geometric interpretation in
\cref{subsec:examples-common} give the action on the vertex simples
and the corresponding curve sheaves:
\[
 \Tw_{2r}^A(S_i)\simeq S_i[-2r],\qquad
 \Tw_{\mathcal F_{2r}}(\mathcal S_i)\simeq\mathcal S_i[-2r].
\]

For the threefold resolutions considered below, the first two sources
satisfy
\begin{equation}\label{eq:threefold-isolated-criterion}
\begin{aligned}
 L_2\longrightarrow L_1\text{ is a quasi-isomorphism}
 &\quad\Longleftrightarrow\quad H^{-1}(Q)=0\\
 &\quad\Longleftrightarrow\quad R\text{ is isolated}.
\end{aligned}
\end{equation}
The first equivalence is \eqref{eq:ordinary-two-term-comparison}, and
\cite[Theorem~6.4.6 and Corollary~7.1.8]{BoothSingularity} gives
$H^{-1}(Q)\simeq\Ext_R^1(M,M)$.
Here $\dim R=3$, $\dim\operatorname{Sing}R\leq1$, and
$\End_R(M)$ is maximal Cohen--Macaulay.
The Ext-vanishing criterion and dimension-one Auslander--Reiten
duality in \cite[Lemma~2.7 and Corollary~3.7\textup{(1)}]{IyamaWemyssAR}
identify the vanishing of $\Ext_R^1(M,M)$ with finite-dimensionality
of $\Lambda=H^0(Q)$.
The contraction-support theorem
\cite[Theorem~4.7 and Corollary~4.8]{DonovanWemyssContractions}
and smoothness of $\scrX$ identify this with isolatedness of $R$.
See also \cite[Theorem~2.8]{ZhangGV}.

\subsection{The Atiyah flop \texorpdfstring{$uv=xy$}{uv=xy}}
\label{subsec:example-node}
\label{example:formal-even-period}

Take
\[
 R=\mathbb C[[u,v,x,y]]/(uv-xy),\qquad
 V=R\oplus(u,x),\qquad A=\End_R(V).
\]
The derived quotient has the formal dg model
\[
 Q\simeq\mathbb C[\eta],\qquad |\eta|=-2,\qquad d\eta=0,
\]
computed in \cite[Section~4.2]{BoothContraction}; see also
\cite[Example~6.6]{EvansLekili}.
Its even finite truncations are
\[
 L_{2r}\simeq\mathbb C[\eta]/(\eta^r)\qquad(r\geq1).
\]
Since $H^{-1}(Q)=0$, \cref{eq:ordinary-two-term-comparison} gives
\[
 L_2\xrightarrow{\sim}L_1=\mathbb C,\qquad
 I_2\simeq I_1=AeA.
\]

Let $S_1$ be the simple right $A$-module at the nonfree vertex.
Under the displayed source comparison, restriction is
\[
 F_2\colon\D(L_2)\simeq\D(\mathbb C)
       \longrightarrow\D(A),\qquad
 F_2(\mathbb C)\simeq S_1.
\]
It is spherical by \cref{prop:threefold-finite-sources}(2), and
its twist is
\[
 \Tw_2^A\simeq\RHom_A(I_2,-)
       \simeq\RHom_A(AeA,-).
\]
This is the double-mutation functor of
\cite[Theorem~5.10\textup{(1)}]{DonovanWemyssNCDef}.

Let $f\colon\scrX\to\Spec R$ be the crepant resolution
associated to $V$, with exceptional curve $C\simeq\mathbb P^1$,
and put $\mathcal S_1=\mathcal O_C(-1)$.
The tilting convention of \cref{subsec:examples-common} gives
\[
 \Phi_{\scrX}(\mathcal S_1)\simeq S_1.
\]
Thus the corresponding source functor is
\[
 \mathcal F_2\colon\D(\mathbb C)\longrightarrow\D(\scrX),
 \qquad \mathcal F_2\simeq-\Lotimes_{\mathbb C}\mathcal S_1,
\]
and its twist on $\D(\scrX)$ is the Seidel--Thomas twist
\cite{SeidelThomas}:
\[
 \Tw_{\mathcal F_2}\simeq T_{\mathcal S_1}.
\]
If $f^+\colon\scrX^+\to\Spec R$ is the flop of $f$ and
$\mathrm{FF}$ denotes the composite of the standard
Bridgeland--Chen flop equivalences to $\scrX^+$ and back
\cite{BridgelandFlops,ChenFlops}, then
$T_{\mathcal S_1}\simeq\mathrm{FF}^{-1}$ on
$\D^b(\operatorname{coh}\scrX)$ by
\cite[Proposition~7.18]{DonovanWemyssNCDef}.

By \cref{prop:threefold-finite-sources}(1),(2), every restriction
$F_{2r}\colon\D(L_{2r})\to\D(A)$ is spherical.  The twist-power formula and the
Seidel--Thomas identification give, for every $r\geq1$,
\[
 \Tw_{\mathcal F_{2r}}\simeq T_{\mathcal S_1}^{\,r},\qquad
 \Cotw_{2r}\simeq[-2r-2],\qquad
 \Tw_{\mathcal F_{2r}}(\mathcal S_1)
       \simeq\mathcal S_1[-2r].
\]
Thus every positive power $T_{\mathcal S_1}^{\,r}$ is realised as
the twist of the spherical functor
$\mathcal F_{2r}\colon\D(L_{2r})\to\D(\scrX)$.

\subsection{The one-periodic family \texorpdfstring{$uv=x^2$}{uv=x2}}
\label{subsec:example-one-period}

Take
\[
 \begin{gathered}
 R=\mathbb C[[u,v,x,y]]/(uv-x^2),\qquad M=(u,x),\\
 V=R\oplus M,\qquad A=\End_R(V).
 \end{gathered}
\]
The classical contraction algebra is
\[
 \Lambda=L_1\simeq\mathbb C[[y]],
\]
the completed quiver algebra with one vertex, one loop $y$,
and no relations.
We construct a normal one-period of $Q$ with $\sigma|_{L_1}=\id$
and show that $\Tw_2^A\simeq(\Tw_1^A)^2$.

Put $S=\mathbb C[[u,v,x,y]]$ and $w=uv-x^2$.
Consider the $S$-linear map
\[
 T=\begin{pmatrix}x&u\\-v&-x\end{pmatrix}
 \colon S^{\oplus2}\longrightarrow S^{\oplus2},
 \qquad T^2=-w\id_{S^{\oplus2}}.
\]
Thus the free modules $W_0=W_1=S^{\oplus2}$, with structure maps
\[
 W_0\xrightarrow{\delta_0=T}W_1
       \xrightarrow{\delta_1=-T}W_0,
\]
form a matrix factorisation $W$ of $w$.
Regard $M$ as an $S$-module via the quotient $S\twoheadrightarrow R$.
The exact sequence of $S$-modules
\[
 W_1\xrightarrow{\delta_1=-T}W_0
       \xrightarrow{(x\ \ u)}M\longrightarrow0
\]
identifies $\Coker\delta_1$ with $M$.
We use the endomorphism model $E$ of $W$ and $Q=\tau_{\leq0}E$
from \eqref{eq:threefold-periodic-model}.

The shifted matrix factorisation $W[1]$ represents $M[1]$ in
$\D_{\mathrm{sg}}(R)$.  Its even and odd modules are $W_1$ and
$W_0$, respectively, with structure maps $-\delta_1=T$ and
$-\delta_0=-T$.  Since $W_0=W_1=S^{\oplus2}$, the identity
maps give the commutative diagram
\[
\begin{tikzcd}[column sep=large,row sep=large]
 W[1]\colon
   &W_1\arrow[r,"-\delta_1=T"]\arrow[d,"\id"']
   &W_0\arrow[r,"-\delta_0=-T"]\arrow[d,"\id"']
   &W_1\arrow[d,"\id"]\\
 W\colon
   &W_0\arrow[r,"\delta_0=T"']
   &W_1\arrow[r,"\delta_1=-T"']&W_0.
\end{tikzcd}
\]
Thus they define a closed isomorphism of matrix factorisations
\[
 \eta\colon W[1]\xrightarrow{\sim}W.
\]
Relative to the parity decomposition $W_0\oplus W_1$, its
representative in $E^{-1}$ and the structure map are
\[
 \eta=\begin{pmatrix}0&\id\\\id&0\end{pmatrix},\qquad
 \delta_W=\begin{pmatrix}0&-T\\T&0\end{pmatrix}.
\]
They satisfy $d_E\eta=\delta_W\eta+\eta\delta_W=0$.
The same exchange matrix in degree $1$ is its inverse, and
$\eta^2\in E^{-2}$ is the standard central two-period of $W$.

Apply \eqref{eq:periodic-unit-automorphism} with $n=1$ to obtain
the normal datum
\[
 \sigma(a)=(-1)^{|a|}\eta^{-1}a\eta,
 \qquad \sigma(\eta)=-\eta,\qquad \sigma^2=\id_Q.
\]
By \cref{lem:periodic-unit-tail,prop:strict-two-sided-Koszul-realization},
\[
 m_\eta\colon{}_{\sigma}Q[1]\xrightarrow{\sim}J_1,
 \qquad C(Q,\sigma,\eta)\xrightarrow{\sim}L_1=\Lambda
       \quad\text{under }Q.
\]

The perfectness and corner duality of
\cref{subsec:examples-common} now allow us to apply
\cref{cor:normal-finite-sources}(2).
Together with
\cref{cor:normal-period-multiples,rem:normal-period-multiple-actions},
this gives, for every $r\geq1$,
\[
\begin{gathered}
 F_r\text{ is spherical},\qquad
 \Tw_r^A\simeq(\Tw_1^A)^r,\\
 \Cotw_r\simeq(\sigma^r)^*[-r-2],\qquad
 \Tw_r^Ai_*\simeq i_*(\sigma^r)^*[-r].
\end{gathered}
\]
Here $\sigma$ also denotes the induced automorphism on each
$L_r$.  The identification $L_1\simeq\mathbb C[[y]]$ is induced
by scalar multiplication.  These scalars commute with $\eta$, so
\eqref{eq:periodic-unit-automorphism} gives
\[
 \sigma|_{L_1}=\id,\qquad \Cotw_1\simeq[-3].
\]
The identity $\sigma^2=\id_Q$ recovers the even-index formulas
of \cref{prop:threefold-finite-sources}.
The one-period also gives
\[
 H^{-1}(Q)\simeq H^0(Q)\simeq\mathbb C[[y]]\ne0,
\]
so $L_2\not\simeq L_1$, whereas the twist-power formula gives
\[
 \Tw_2^A\simeq(\Tw_1^A)^2.
\]
Thus the classical source $L_1$ realises a square root of the
twist associated with $L_2$.

The same matrix factorisation gives $\Omega_RM\simeq M$.
Thus \cref{rem:one-step-mutation-comparison} identifies
$\Tw_1^A\simeq\RHom_A(I_1,-)$ with the single mutation
equivalence at $M$.
The automorphism acts trivially on the vertex simple $S_1=L_1/(y)$.
Thus, for $S_1$ and its corresponding curve sheaf $\mathcal S_1$,
\[
 \Tw_r^A(S_1)\simeq S_1[-r],\qquad
 \Tw_{\mathcal F_r}(\mathcal S_1)\simeq\mathcal S_1[-r]
       \qquad(r\geq1).
\]
The twist $\Tw_{\mathcal F_1}$ recovers the ordinary contraction
twist for this divisor-to-curve contraction, defined in
\cite[Definition~5.2]{DonovanWemyssEnhancements}, whose
autoequivalence on $\D^b(\operatorname{coh}\scrX)$ is established
in \cite[Theorem~6.5]{DonovanWemyssEnhancements}.
Sphericality of the ordinary restriction $F_1$ and its cotwist
also follow from \cite[Theorems~4.29 and~5.13]{GodinhoTwist}.
The normal presentation above computes the action on $\D(Q)$
and identifies the specified truncations $L_r$ as sources for
all positive twist powers.  Under the geometric equivalence,
the functors $\mathcal F_r\colon\D(L_r)\to\D(\scrX)$ are
spherical, with $\Tw_{\mathcal F_r}\simeq(\Tw_{\mathcal F_1})^r$
and the cotwists $\Cotw_r$ computed above.

\subsection{Two resolutions of \texorpdfstring{$uv=x^2y$}{uv=x2y}}

Let
\[
 R=\mathbb C[[u,v,x,y]]/(uv-x^2y).
\]
For an ordered factorisation $x^2y=f_1f_2f_3$, the construction of
\cite[Theorem~5.1 and Section~5.4]{IyamaWemyssReduction}
gives the maximal modifying module
$V=R\oplus(u,f_1)\oplus(u,f_1f_2)$.
We consider the two orders
\[
\begin{aligned}
 (x,y,x)&\qquad V=R\oplus(u,x)\oplus(u,xy),\\
 (y,x,x)&\qquad V=R\oplus(u,y)\oplus(u,xy).
\end{aligned}
\]
Following the terminology of
\cite[Example~6.4]{DonovanWemyssEnhancements}, we call their
crepant resolutions the middle resolution and an outer
resolution, respectively.  Their contraction algebras are
computed in \cite[Section~4.2.3]{ZhangThesis}.
In each case, $A,Q,\Lambda,L_r$ are associated to the displayed
module $V$.
Both resolutions admit the two-periodic sources of
\cref{prop:threefold-finite-sources}.
For the middle resolution, a one-period also exchanges the two
nonfree summands.

\subsubsection{The middle resolution}
\label{subsec:example-middle}

Put
\[
 M_1=(u,x),\qquad M_2=(u,xy),\qquad M=M_1\oplus M_2,
 \qquad A=\End_R(R\oplus M).
\]
The classical contraction algebra $\Lambda=L_1=H^0(Q)$ is the
completed path algebra of the quiver
\[
 \begin{tikzcd}[ampersand replacement=\&,column sep=large]
  1\arrow[r,bend left=22,"a"]
   \&2\arrow[l,bend left=22,"b"]
 \end{tikzcd}
\]
with no relations.
We construct a normal one-period of $Q$ whose automorphism exchanges
the two vertices, and use it to describe the spherical sources $L_r$
and the action of their twists.

Put $S=\mathbb C[[u,v,x,y]]$ and $w=uv-x^2y$.
The matrix factorisations in the proof of
\cite[Lemma~5.3]{IyamaWemyssReduction} give
\[
 \Omega_RM_1\simeq M_2,\qquad \Omega_RM_2\simeq M_1.
\]
Choose the matrix factorisation $P$ of $w$ representing $M_1$
from that construction, with structure maps $\delta_{P,0}$ and
$\delta_{P,1}$.  Its shift $P[1]$ represents $M_2$ and
interchanges the even and odd modules while negating the maps:
\[
\begin{array}{rccccc}
 P\colon
   &P_0&\xrightarrow{\delta_{P,0}}&P_1&\xrightarrow{\delta_{P,1}}&P_0,\\[3pt]
 P[1]\colon
   &P_1&\xrightarrow{-\delta_{P,1}}&P_0&\xrightarrow{-\delta_{P,0}}&P_1.
\end{array}
\]
Thus $\Coker\delta_{P,1}\simeq M_1$ and
$\Coker(-\delta_{P,0})\simeq M_2$.
Their direct sum $W=P\oplus P[1]$ represents the full nonfree
summand $M$.  Using the standard identification $P[2]=P$, consider
the graded exchange map
\[
 \eta\colon W[1]=P[1]\oplus P[2]
       \longrightarrow P\oplus P[1]=W,
 \qquad
 \eta=\begin{pmatrix}0&\id_P\\\id_{P[1]}&0\end{pmatrix}.
\]
We verify directly that this map is a closed unit in the periodic
endomorphism dg algebra of $W$.
Taking direct sums column by column gives
\[
 W_0=P_0\oplus P_1,\qquad W_1=P_1\oplus P_0.
\]
With respect to these decompositions, the structure maps are
\[
 \delta_{W,0}=
 \begin{pmatrix}\delta_{P,0}&0\\0&-\delta_{P,1}\end{pmatrix}
 \colon W_0\longrightarrow W_1,\quad
 \delta_{W,1}=
 \begin{pmatrix}\delta_{P,1}&0\\0&-\delta_{P,0}\end{pmatrix}
 \colon W_1\longrightarrow W_0.
\]
In particular,
\[
 \Coker\delta_{W,1}\simeq M_1\oplus M_2,\qquad
 \Coker\delta_{W,0}\simeq M_2\oplus M_1.
\]
The even and odd components of the exchange map $\eta\colon W[1]\to W$
are
\[
 \eta_0=\begin{pmatrix}0&\id_{P_0}\\\id_{P_1}&0\end{pmatrix}
       \colon W_1\longrightarrow W_0,\qquad
 \eta_1=\begin{pmatrix}0&\id_{P_1}\\\id_{P_0}&0\end{pmatrix}
       \colon W_0\longrightarrow W_1.
\]
For $Q=\tau_{\leq0}E$ as in \eqref{eq:threefold-periodic-model},
the parity decomposition $W_0\oplus W_1$ gives
\[
 \delta_W=
 \begin{pmatrix}0&\delta_{W,1}\\\delta_{W,0}&0\end{pmatrix},
 \qquad
 \eta=\begin{pmatrix}0&\eta_0\\\eta_1&0\end{pmatrix}\in E^{-1}.
\]
The displayed structure maps give
\[
 d_E\eta=\delta_W\eta+\eta\delta_W
 =\begin{pmatrix}
 \delta_{W,1}\eta_1+\eta_0\delta_{W,0}&0\\
 0&\delta_{W,0}\eta_0+\eta_1\delta_{W,1}
 \end{pmatrix}=0.
\]
Moreover, $\eta_0\eta_1=\id_{W_0}$ and
$\eta_1\eta_0=\id_{W_1}$.  Hence the same exchange matrix placed
in degree $1$ is a closed inverse of $\eta$, and
\[
 \eta^2=
 \begin{pmatrix}\id_{W_0}&0\\0&\id_{W_1}\end{pmatrix}\in E^{-2}.
\]
This identity matrix in degree $-2$ is the standard central two-period
of $W$.

Apply \eqref{eq:periodic-unit-automorphism} with $n=1$.
The resulting dg automorphism of $E$ restricts to $Q$ and satisfies
\[
 \sigma(z)=(-1)^{|z|}\eta^{-1}z\eta
       \quad(z\in E\text{ homogeneous}),\qquad
 \sigma(\eta)=-\eta.
\]
Since $\eta^2$ is central,
$\sigma^2(z)=\eta^{-2}z\eta^2=z$, so $\sigma^2=\id_Q$.
The pair $(\sigma,\eta)$ is a normal datum of degree $-1$.
Returning to the decomposition $W=P\oplus P[1]$ by
matrix-factorisation summands, its projections are the closed
degree-zero elements
\[
 e_1=\begin{pmatrix}\id_P&0\\0&0\end{pmatrix},\qquad
 e_2=\begin{pmatrix}0&0\\0&\id_{P[1]}\end{pmatrix}
       \quad\text{of }E.
\]
Under the comparison with the singularity category, they are
the projections onto $M_1$ and $M_2$; their images in
$\Lambda=H^0(Q)$ retain the notation $e_i$.
The exchange map therefore gives
\[
 \sigma(e_i)=e_{3-i}\qquad(i=1,2).
\]
By \cref{lem:periodic-unit-tail}, multiplication induces
\[
 m_\eta\colon{}_{\sigma}Q[1]\xrightarrow{\sim}J_1
       \quad\text{in }\D(Q^{\e}).
\]
Thus \cref{prop:strict-two-sided-Koszul-realization} gives an
equivariant quasi-isomorphism of dg algebras under $Q$,
\[
 C(Q,\sigma,\eta)\xrightarrow{\sim}L_1=\Lambda.
\]

The perfectness and corner duality of
\cref{subsec:examples-common} allow us to apply
\cref{cor:normal-finite-sources}(2), so $F_1$ is spherical.
Together with
\cref{cor:normal-period-multiples,rem:normal-period-multiple-actions},
this shows that $F_r$ is spherical for every $r\geq1$, with
\[
\begin{gathered}
 \Tw_r^A\simeq(\Tw_1^A)^r,\qquad
 \Cotw_r\simeq(\sigma^r)^*[-r-2],\\
 \Tw_r^Q\simeq(\sigma^r)^*[-r],\qquad
 \Tw_r^Ai_*\simeq i_*(\sigma^r)^*[-r].
\end{gathered}
\]
Here $\sigma$ also denotes the induced automorphism on each $L_r$.
In particular,
\[
 \Cotw_1\simeq\sigma^*[-3],\qquad
 \Tw_2^A\simeq(\Tw_1^A)^2.
\]
Thus the ordinary source $L_1$ realises a spherical square root of
$\Tw_2^A$.  The even cotwists agree with
\cref{prop:threefold-finite-sources}(1), since $\sigma^2=\id_Q$.

Under the geometric equivalence of \cref{subsec:examples-common},
every $\mathcal F_r\colon\D(L_r)\to\D(\scrX)$ is spherical, and
\[
 \Tw_{\mathcal F_r}\simeq(\Tw_{\mathcal F_1})^r,\qquad
 \Cotw_{\mathcal F_r}\simeq\Cotw_r\qquad(r\geq1).
\]
Let $\tau=(1\ 2)$ be the vertex transposition, and retain
$\mathcal S_i=\mathcal O_{C_i}(-1)$ from
\cref{subsec:examples-common}.  For $i=1,2$ and every $r\geq1$,
\[
 \Tw_r^A(S_i)\simeq S_{\tau^r(i)}[-r],\qquad
 \Tw_{\mathcal F_r}(\mathcal S_i)
       \simeq\mathcal S_{\tau^r(i)}[-r].
\]
Thus odd powers exchange the two vertex simples and the two curve
sheaves, while even powers preserve their indices; in both cases
the shift is $[-r]$.

The displayed syzygies give $\Omega_RM\simeq M$.
Mutation at the full nonfree summand $M$ reverses the factor order
$(x,y,x)$ and returns a module isomorphic to $V$
\cite[Theorem~5.31]{IyamaWemyssReduction}.
Thus $\Tw_1^A$ is the equivalence for this single simultaneous
mutation at $M$ described in
\cref{rem:one-step-mutation-comparison}.
The ordinary middle contraction twist is an autoequivalence by
\cite[Example~6.4]{DonovanWemyssEnhancements}.
Sphericality of $F_1\colon\D(L_1)\to\D(A)$ and its cotwist
also follow from \cite[Theorems~4.29 and~5.13]{GodinhoTwist};
the vertex exchange at $r=1$ then follows from
\eqref{eq:twist-cotwist-image}.
The normal presentation above computes the twist action on the whole
category $\D(Q)$ and identifies the specified truncations $L_r$ as
spherical sources for every positive power of $\Tw_1^A$.

\subsubsection{The outer resolution}
\label{subsec:example-outer}

Take
\[
 M_1=(u,y),\qquad M_2=(u,xy),\qquad
 V=R\oplus M_1\oplus M_2,\qquad A=\End_R(V).
\]
Its classical contraction algebra $\Lambda=H^0(Q)=L_1$ has
the completed quiver presentation
\[
 \Lambda\colon\qquad
 \begin{tikzcd}[ampersand replacement=\&,column sep=large]
  1\arrow[r,bend left=22,"a"]
   \&2\arrow[l,bend left=22,"b"]\arrow[loop,out=35,in=325,distance=2.2em,"l"]
 \end{tikzcd}
 \qquad ab=la=bl=0
\]
by \cite[Section~4.2.3]{ZhangThesis}.
The exceptional locus contains a curve attached to an exceptional
surface.  This is the completed local outer configuration of
\cite[Example~6.4]{DonovanWemyssEnhancements}, where the classical
contraction algebra fails the relative-sphericity condition
at the origin.

The first two finite sources fit into the truncation triangle
in $\D(Q^\e)$,
\[
 H^{-1}(Q)[1]\longrightarrow L_2\longrightarrow L_1=\Lambda
       \longrightarrow H^{-1}(Q)[2].
\]
In particular,
\[
 H^0(L_2)=\Lambda,\qquad H^{-1}(L_2)=H^{-1}(Q)\ne0,
 \qquad L_2\not\simeq L_1.
\]
Here nonvanishing follows from
\eqref{eq:threefold-isolated-criterion}, since $R$ is non-isolated
and $A$ is an NCCR.
By \cref{prop:threefold-finite-sources}(2), restriction
\[
 F_2\colon\D(L_2)\longrightarrow\D(A)
\]
is spherical.  Part~\textup{(1)} of the same corollary and the
geometric interpretation in \cref{subsec:examples-common} give
\[
\begin{gathered}
 \Cotw_2\simeq[-4],\qquad
 \Tw_{\mathcal F_2}\iota\simeq\iota[-2],\\
 \Tw_2^A(S_i)\simeq S_i[-2],\qquad
 \Tw_{\mathcal F_2}(\mathcal S_i)\simeq\mathcal S_i[-2]
       \quad(i=1,2).
\end{gathered}
\]
Thus the geometric twist acts by $[-2]$ on the whole null category.
For every $r\geq1$, \cref{prop:threefold-finite-sources}(2)
also gives
\[
 F_{2r}\text{ is spherical},\qquad
 \Tw_{2r}^A\simeq(\Tw_2^A)^r.
\]
Thus $L_2$ supplies a spherical restriction with a computed
cotwist and null-category action in this outer configuration,
and the specified higher truncations realise all positive powers
of its twist.

\raggedbottom


\begin{thebibliography}{BRTV18}

\bibitem[AL17]{AnnoLogvinenko}
R.~Anno and T.~Logvinenko,
\emph{Spherical DG-functors},
J. Eur. Math. Soc. \textbf{19} (2017), no.~9, 2577--2656.

\bibitem[AV85]{ArtinVerdier}
M.~Artin and J.-L.~Verdier,
\emph{Reflexive modules over rational double points},
Math. Ann. \textbf{270} (1985), no.~1, 79--82.

\bibitem[BDS16]{BalmerDellAmbrogioSanders}
P.~Balmer, I.~Dell'Ambrogio and B.~Sanders,
\emph{Grothendieck--Neeman duality and the Wirthm\"uller isomorphism},
Compos. Math. \textbf{152} (2016), no.~8, 1740--1776.

\bibitem[BRTV18]{BlancRobaloToenVezzosi}
A.~Blanc, M.~Robalo, B.~To\"en and G.~Vezzosi,
\emph{Motivic realizations of singularity categories and vanishing cycles},
J. \'{E}c. polytech. Math. \textbf{5} (2018), 651--747.

\bibitem[BB22]{BodzentaBondal}
A.~Bodzenta and A.~Bondal,
\emph{Flops and spherical functors},
Compos. Math. \textbf{158} (2022), no.~5, 1125--1187.

\bibitem[Bon90]{BondalRepresentations}
A.~I. Bondal,
\emph{Representation of associative algebras and coherent sheaves},
Math. USSR-Izv. \textbf{34} (1990), no.~1, 23--42.

\bibitem[BVdB03]{BondalVanDenBergh}
A.~Bondal and M.~Van den Bergh,
\emph{Generators and representability of functors in commutative and
noncommutative geometry},
Mosc. Math. J. \textbf{3} (2003), no.~1, 1--36.

\bibitem[Boo19]{BoothContraction}
M.~Booth,
\emph{The derived contraction algebra},
\href{https://arxiv.org/abs/1903.12156}{arXiv:1903.12156}, 2019.

\bibitem[Boo21]{BoothSingularity}
M.~Booth,
\emph{Singularity categories via the derived quotient},
Adv. Math. \textbf{381} (2021), Paper No.~107631, 56~pp.
Corrected version: \href{https://arxiv.org/abs/2003.05439v3}{arXiv:2003.05439v3}.

\bibitem[BCL18]{BraunChuangLazarev}
C.~Braun, J.~Chuang and A.~Lazarev,
\emph{Derived localisation of algebras and modules},
Adv. Math. \textbf{328} (2018), 555--622.

\bibitem[Bri02]{BridgelandFlops}
T.~Bridgeland,
\emph{Flops and derived categories},
Invent. Math. \textbf{147} (2002), no.~3, 613--632.

\bibitem[Che02]{ChenFlops}
J.-C.~Chen,
\emph{Flops and equivalences of derived categories for threefolds with
only terminal Gorenstein singularities},
J. Differential Geom. \textbf{61} (2002), no.~2, 227--261.

\bibitem[DW16]{DonovanWemyssNCDef}
W.~Donovan and M.~Wemyss,
\emph{Noncommutative deformations and flops},
Duke Math. J. \textbf{165} (2016), no.~8, 1397--1474.

\bibitem[DW19a]{DonovanWemyssEnhancements}
W.~Donovan and M.~Wemyss,
\emph{Noncommutative enhancements of contractions},
Adv. Math. \textbf{344} (2019), 99--136.

\bibitem[DW19b]{DonovanWemyssTwists}
W.~Donovan and M.~Wemyss,
\emph{Twists and braids for general $3$-fold flops},
J. Eur. Math. Soc. \textbf{21} (2019), no.~6, 1641--1701.

\bibitem[DW19c]{DonovanWemyssContractions}
W.~Donovan and M.~Wemyss,
\emph{Contractions and deformations},
Amer. J. Math. \textbf{141} (2019), no.~3, 563--592.

\bibitem[Dri04]{DrinfeldDGQuotients}
V.~Drinfeld,
\emph{DG quotients of DG categories},
J. Algebra \textbf{272} (2004), no.~2, 643--691.

\bibitem[DG02]{DwyerGreenlees}
W.~G. Dwyer and J.~P.~C. Greenlees,
\emph{Complete modules and torsion modules},
Amer. J. Math. \textbf{124} (2002), no.~1, 199--220.

\bibitem[Eis80]{Eisenbud}
D.~Eisenbud,
\emph{Homological algebra on a complete intersection, with an application to
group representations},
Trans. Amer. Math. Soc. \textbf{260} (1980), no.~1, 35--64.

\bibitem[EL26]{EvansLekili}
J.~Evans and Y.~Lekili,
\emph{Non-commutative crepant resolutions of $cA_n$ singularities via Fukaya
categories},
Doc. Math. \textbf{31} (2026), no.~1, 1--26.

\bibitem[FHM03]{FauskHuMay}
H.~Fausk, P.~Hu and J.~P.~May,
\emph{Isomorphisms between left and right adjoints},
Theory Appl. Categ. \textbf{11} (2003), no.~4, 107--131.

\bibitem[GP79]{GelfandPonomarev}
I.~M.~Gel'fand and V.~A.~Ponomarev,
\emph{Model algebras and representations of graphs},
Funct. Anal. Appl. \textbf{13} (1979), no.~3, 157--166.

\bibitem[Gin06]{GinzburgCalabiYau}
V.~Ginzburg,
\emph{Calabi--Yau algebras},
\href{https://arxiv.org/abs/math/0612139}{arXiv:math/0612139}, 2006.

\bibitem[God26]{GodinhoTwist}
M.~Godinho,
\emph{A twist on ring morphisms and crepant contractions},\newline
\href{https://arxiv.org/abs/2410.24030v2}{\mbox{arXiv:2410.24030v2}}, 2026.

\bibitem[Gra13]{GrantPeriodicTwists}
J.~Grant,
\emph{Derived autoequivalences from periodic algebras},
Proc. Lond. Math. Soc. (3) \textbf{106} (2013), no.~2, 375--409.

\bibitem[HM20]{HocheneggerMeachan}
A.~Hochenegger and C.~Meachan,
\emph{Frobenius and spherical codomains and neighbourhoods},
Doc. Math. \textbf{25} (2020), 483--525.

\bibitem[HK24]{HuaKeller}
Z.~Hua and B.~Keller,
\emph{Cluster categories and rational curves},
Geom. Topol. \textbf{28} (2024), no.~6, 2569--2634.

\bibitem[HT18]{HuaToda}
Z.~Hua and Y.~Toda,
\emph{Contraction algebra and invariants of singularities},
Int. Math. Res. Not. IMRN (2018), no.~10, 3173--3198.

\bibitem[IW14a]{IyamaWemyssAR}
O.~Iyama and M.~Wemyss,
\emph{Maximal modifications and Auslander--Reiten duality for non-isolated
singularities},
Invent. Math. \textbf{197} (2014), no.~3, 521--586.

\bibitem[IW14b]{IyamaWemyssQFactorial}
O.~Iyama and M.~Wemyss,
\emph{Singular derived categories of $\mathbb Q$-factorial terminalizations
and maximal modification algebras},
Adv. Math. \textbf{261} (2014), 85--121.

\bibitem[IW18]{IyamaWemyssReduction}
O.~Iyama and M.~Wemyss,
\emph{Reduction of triangulated categories and maximal modification
algebras for $cA_n$ singularities},
J. Reine Angew. Math. \textbf{738} (2018), 149--202.

\bibitem[KY16]{KalckYangI}
M.~Kalck and D.~Yang,
\emph{Relative singularity categories I: Auslander resolutions},
Adv. Math. \textbf{301} (2016), 973--1021.

\bibitem[KY18]{KalckYangII}
M.~Kalck and D.~Yang,
\emph{Relative singularity categories II: DG models},
\href{https://arxiv.org/abs/1803.08192v1}{\mbox{arXiv:1803.08192v1}}, 2018.

\bibitem[Kel94]{KellerDerivingDG}
B.~Keller,
\emph{Deriving DG categories},
Ann. Sci. \'Ecole Norm. Sup. (4) \textbf{27} (1994), no.~1, 63--102.

\bibitem[Kel06]{KellerDGCategories}
B.~Keller,
\emph{On differential graded categories},
in \emph{International Congress of Mathematicians}, vol.~II,
Eur. Math. Soc., Z\"urich, 2006, 151--190.

\bibitem[KL15]{KuznetsovLuntsResolutions}
A.~Kuznetsov and V.~A.~Lunts,
\emph{Categorical resolutions of irrational singularities},
Int. Math. Res. Not. IMRN (2015), no.~13, 4536--4625.

\bibitem[Lip09]{LipmanDuality}
J.~Lipman,
\emph{Notes on derived functors and Grothendieck duality},
in \emph{Foundations of Grothendieck Duality for Diagrams of Schemes},
Lecture Notes in Mathematics, vol.~1960, Springer, 2009, 1--259.

\bibitem[Mea21]{Meachan}
C.~Meachan,
\emph{A note on spherical functors},
Bull. Lond. Math. Soc. \textbf{53} (2021), no.~3, 956--962.

\bibitem[Min21]{MinamotoResolutions}
H.~Minamoto,
\emph{Resolutions and homological dimensions of DG-modules},
Israel J. Math. \textbf{245} (2021), no.~1, 409--454.

\bibitem[NS09]{NicolasSaorinRecollement}
P.~Nicol\'as and M.~Saor\'in,
\emph{Parametrizing recollement data for triangulated categories},
J. Algebra \textbf{322} (2009), no.~4, 1220--1250.

\bibitem[Pri23]{PridhamNCStacks}
J.~P. Pridham,
\emph{Non-commutative derived moduli prestacks},
Adv. Math. \textbf{433} (2023), Paper No.~109300.

\bibitem[RV89]{ReitenVanDenBerghOrders}
I.~Reiten and M.~Van den Bergh,
\emph{Two-dimensional tame and maximal orders of finite
representation type},
Mem. Amer. Math. Soc. \textbf{80} (1989), no.~408, viii+72 pp.

\bibitem[Seg18]{SegalSpherical}
E.~Segal,
\emph{All autoequivalences are spherical twists},
Int. Math. Res. Not. IMRN (2018), no.~10, 3137--3154.

\bibitem[Sei17]{SeidelDivisors}
P.~Seidel,
\emph{Fukaya $A_\infty$-structures associated to Lefschetz
fibrations. II},
in \emph{Algebra, Geometry and Physics in the 21st Century},
Progress in Mathematics, vol.~324, Birkh\"auser, 2017, 295--364.

\bibitem[ST01]{SeidelThomas}
P.~Seidel and R.~Thomas,
\emph{Braid group actions on derived categories of coherent sheaves},
Duke Math. J. \textbf{108} (2001), no.~1, 37--108.

\bibitem[Tod07]{TodaSpherical}
Y.~Toda,
\emph{On a certain generalization of spherical twists},
Bull. Soc. Math. France \textbf{135} (2007), no.~1, 119--134.

\bibitem[VdB04]{VanDenBerghFlops}
M.~Van den Bergh,
\emph{Three-dimensional flops and non-commutative rings},
Duke Math. J. \textbf{122} (2004), no.~3, 423--455.

\bibitem[Wem18]{IyamaWemyssHMMP}
M.~Wemyss,
\emph{Flops and clusters in the homological minimal model programme},
Invent. Math. \textbf{211} (2018), no.~2, 435--521.

\bibitem[Yek16]{YekutieliDGTilting}
A.~Yekutieli,
\emph{Duality and tilting for commutative DG rings},
\href{https://arxiv.org/abs/1312.6411v4}{arXiv:1312.6411v4}, 2016.

\bibitem[Zha25a]{ZhangGV}
H.~Zhang,
\emph{Gopakumar--Vafa invariants associated to $cA_n$ singularities},
J. Algebraic Geom., to appear;
\href{https://arxiv.org/abs/2504.03139}{arXiv:2504.03139}.

\bibitem[Zha25b]{ZhangThesis}
H.~Zhang,
\emph{Local forms for the double $A_n$ quiver and Gopakuma--Vafa
invariants},
Ph.D. thesis, University of Glasgow, 2025.
\href{https://doi.org/10.5525/gla.thesis.85553}{doi:10.5525/gla.thesis.85553}.

\end{thebibliography}
\end{document}